\documentclass[final,3p,times,numbers,10pt,nopreprintline]{elsarticle}

\usepackage{amsmath,amssymb,amsfonts,amsthm,mathtools}
\usepackage{bm}
\usepackage{graphicx}
\usepackage{longtable}
\usepackage{xcolor}
\usepackage{float}
\usepackage{algorithm}
\usepackage{algorithmic}
\usepackage{caption}
\usepackage{enumitem}
\usepackage[hidelinks]{hyperref}
\usepackage{tikz}
\usetikzlibrary{arrows.meta,backgrounds,calc,positioning}
\usepackage{adjustbox}
\usepackage{pdflscape}
\usepackage{makecell}
\usepackage{setspace}
\usepackage{tabularx}
\usepackage{array}
\usepackage{booktabs}

\definecolor{grpifblue}{HTML}{0F4D92}
\definecolor{grpifteal}{HTML}{42949E}
\definecolor{grpifviolet}{HTML}{87518F}
\definecolor{grpifgold}{HTML}{C58A1B}
\definecolor{grpifink}{HTML}{2B2B2B}

\hypersetup{
	colorlinks = true,
	linkcolor = blue,
	citecolor = blue,
	urlcolor = blue
}

\newcolumntype{Y}{>{\centering\arraybackslash}X}

\allowdisplaybreaks
\biboptions{sort&compress}

\theoremstyle{definition}
\newtheorem{theorem}{Theorem}

\newtheorem{lemma}{Lemma}
\newtheorem{proposition}{Proposition}
\newtheorem{corollary}{Corollary}
\newtheorem{definition}{Definition}
\newtheorem{example}{Example}
\newtheorem{remark}{Remark}
\newtheorem{assumption}{Assumption}

\renewenvironment{proof}{\par \noindent \textbf{Proof.}\;}{\qed\par}

\begin{document}

\begin{frontmatter}
	\title{Joint First--Order Sensitivity Analysis of Two--Stage Wasserstein Distributionally Robust Optimization with Conic Recourse}

	\date{}

	\author[aff1]{Haoyu Lei}

	\author[aff1]{Qianyu Shu\corref{cor1}}
	\ead{shuqy@sicnu.edu.cn}

	\author[aff2]{Hailin Sun}

	\cortext[cor1]{Corresponding author.}

	\address[aff1]{College of Mathematical Sciences, Sichuan Normal University, Chengdu 610066, China}

	\address[aff2]{School of Mathematical Sciences, Nanjing Normal University, Nanjing 210023, Jiangsu, China}

	\begin{abstract}
		A fixed Wasserstein ambiguity level does not reveal how optimal values and decisions respond to small departures from the nominal distribution. We develop a joint first--order sensitivity framework for first--stage decision and uncertainty perturbations in Wasserstein--penalized two--stage distributionally robust optimization (TSDRO) as the penalty scale vanishes, covering Wasserstein orders $ r \in [ 1, \infty ] $ and allowing nonsmooth conic recourse and positive boundary mass. Changing the penalty scale $ h $ perturbs the risk functional and can thereby change the first--stage optimal decision. This decision change and scenario transport jointly affect the first--order response of optimal recourse policies. Interestingly, $ r $ shapes the sensitivity results, with optimal value sensitivity governed by joint directional derivatives over tangent cones for $ r > 1 $ and by a Lipschitz modulus of the recourse function for $ r = 1 $. For computation, we derive a dual representation for $ 1 < r < \infty $ and, as an application, obtain an exact convex reformulation of optimal value sensitivity for empirical Wasserstein balls, both under additional conditions.
	\end{abstract}

\end{frontmatter}

\section{Introduction}\label{sec:intro}

Two--stage stochastic optimization models sequential decision--making under uncertainty, with a here--and--now decision before uncertainty is realized and a wait--and--see recourse decision afterward. Given a reference distribution $ \mathbb{ P } $, the nominal problem is
\begin{equation}\label{eq:nominal-problem}
	\inf_{ \bm{ x } \in \mathcal{ X } } \int_{ \Xi } Z ( \bm{ x }, \bm{ \xi } ) \mathbb{ P } ( \text{d} \bm{ \xi } ),
\end{equation}
where $ \bm{ x } \in \mathcal{ X } \subseteq \mathbb{ R }^{ n_{ x } } $ is the first--stage decision, $ \bm{ \xi } \in \Xi \subseteq \mathcal{ H } $ is the uncertainty, and $ Z ( \bm{ x }, \bm{ \xi } ) $ is the recourse function. The sets $ \mathcal{ X } $ and $ \Xi $ are nonempty, closed, and convex, and $ \mathcal{ H } $ is a separable real Hilbert space equipped with a transport norm $ \| \cdot \| $. For each $ \bm{ x } \in \mathbb{ R }^{ n_{ x } } $ and $ \bm{ \xi } \in \mathcal{ H } $, the recourse function for a standard class of conic models with uncertainty in the constraint right--hand side \cite{ByeonFangKim2025} is given by
\begin{equation}\label{eq:primal}
	Z ( \bm{ x }, \bm{ \xi } ) = \inf_{ \bm{ y } \in \mathcal{ K }_{ y } } \{ \bm{ q }^{ \top } \bm{ y } : W \bm{ y } \geqslant R ( \bm{ x } ) + T ( \bm{ x } ) \bm{ \xi } \} = \inf_{ \bm{ y } \in \mathcal{ K }_{ y } } \{ \bm{ q }^{ \top } \bm{ y } : W \bm{ y } \geqslant \bm{ b } ( \bm{ x }, \bm{ \xi } ) \},
\end{equation}
where $ \bm{ b } ( \bm{ x }, \bm{ \xi } ) := R ( \bm{ x } ) + T ( \bm{ x } ) \bm{ \xi } $ abbreviates the right--hand side of the recourse constraints. Here $ \bm{ y } $ is the second--stage decision, $ \bm{ q } \in \mathbb{ R }^{ n_{ y } } $, $ W \in \mathbb{ R }^{ n_{ b } \times n_{ y } } $, and $ \mathcal{ K }_{ y } \subseteq \mathbb{ R }^{ n_{ y } } $ is a closed convex cone. The right--hand side mapping $ R : \mathbb{ R }^{ n_{ x } } \to \mathbb{ R }^{ n_{ b } } $ and the technology mapping $ T : \mathbb{ R }^{ n_{ x } } \to \mathcal{ L } ( \mathcal{ H }, \mathbb{ R }^{ n_{ b } } ) $ are affine, with $ \mathcal{ L } ( \mathcal{ H }, \mathbb{ R }^{ n_{ b } } ) $ denoting the space of bounded linear operators.

The true distribution may differ from the nominal distribution $ \mathbb{ P } $, motivating Wasserstein--based two--stage distributionally robust optimization (TSDRO), a non--parametric approach to modeling distributional uncertainty and robustifying the nominal problem \eqref{eq:nominal-problem}.
\begin{definition}[Wasserstein distance]\label{def:wasserstein-distance}
	The set $ \mathcal{ P }_{ r } ( \Xi ) $ consists of Borel probability measures with finite $ r $--th moments with respect to the transport norm $ \| \cdot \| $ for $ 1 \leqslant r < \infty $ and bounded support for $ r = \infty $. For $ \mathbb{ P } $, $ \mathbb{ Q } \in \mathcal{ P }_{ r } ( \Xi ) $, $ \Gamma ( \mathbb{ P }, \mathbb{ Q } ) $ is the set of couplings with marginals $ \mathbb{ P } $ and $ \mathbb{ Q } $. The $ r $--Wasserstein distance, $ 1 \leqslant r \leqslant \infty $, is
	\begin{equation*}
		d_{ r } ( \mathbb{ P }, \mathbb{ Q } ) = \inf_{ \tilde{ \gamma } \in \Gamma ( \mathbb{ P }, \mathbb{ Q } ) } \| \bm{ \eta } - \bm{ \xi } \|_{ L^{ r } ( \tilde{ \gamma } ) } =
		\begin{cases}
			\bigg( \displaystyle \inf_{ \tilde{ \gamma } \in \Gamma ( \mathbb{ P }, \mathbb{ Q } ) } \int_{ \Xi^{ 2 } } \| \bm{ \eta } - \bm{ \xi } \|^{ r } \tilde{ \gamma } ( \text{d} \bm{ \xi }, \text{d} \bm{ \eta } ) \bigg)^{ \frac{ 1 }{ r } }, & r \in [ 1, \infty ), \\
			\displaystyle \inf_{ \tilde{ \gamma } \in \Gamma ( \mathbb{ P }, \mathbb{ Q } ) } \operatorname*{ess\,sup}_{ ( \bm{ \xi }, \bm{ \eta } ) \sim \tilde{ \gamma } } \| \bm{ \eta } - \bm{ \xi } \|, & r = \infty.
		\end{cases}
	\end{equation*}
\end{definition}

For $ \varepsilon \geqslant 0 $, the Wasserstein TSDRO problem is
\begin{equation}\label{eq:wasserstein-ball-problem}
	\inf_{ \bm{ x } \in \mathcal{ X } } \sup_{ \substack{ \mathbb{ Q } \in \mathcal{ P }_{ r } ( \Xi ) \\ d_{ r } ( \mathbb{ P }, \mathbb{ Q } ) \leqslant \varepsilon } } \int_{ \Xi } Z ( \bm{ x }, \bm{ \xi } ) \mathbb{ Q } ( \text{d} \bm{ \xi } ).
\end{equation}
Existing studies have developed dual reformulations and solution algorithms for Wasserstein DRO models \cite{zhao2018data,EsfahaniKuhn2018,HanasusantoKuhn2018,xie2020tractable,GaoKleywegt2023,duque2022distributionally,ByeonFangKim2025,YuBasciftci2026} related to \eqref{eq:wasserstein-ball-problem}. In applications of these models, decision--makers must account for the operational consequences of uncertainty when making initial plans, as small travel--time disturbances may propagate through railway timetables \cite[Section I]{liu2024railway}, while wind and solar forecast errors require real--time adjustments in energy scheduling \cite[Section 4.3]{li2026windsolar}. The optimal initial plans themselves can also change with the Wasserstein radius, although their sensitivity may vary across models and instances \cite[Table 1]{xie2020tractable} and \cite[Table 6]{xin2025truckdrone}.

Motivated by these observations, we study how introducing distributional robustness into the nominal stochastic program affects the optimal value, first--stage optimal solutions, and optimal recourse policies at first order. Although first--stage decision and scenario perturbations interact only at second order in $ \bm{ b } ( \bm{ x }, \bm{ \xi } ) $, their effects on the recourse value need not be additive even at first order when $ Z $ is nonsmooth, motivating a joint sensitivity analysis. Specifically, we trace how the initial Wasserstein perturbation affects the optimal value and first--stage optimal solutions, and how the resulting decision changes and scenario transport jointly affect optimal recourse policies. To put these questions in context, we first review some prior studies.

Early study on DRO perturbations focused on qualitative and quantitative stability of optimal values and solution sets, including upper bounds on their changes when ambiguity sets vary \cite{sun2016convergence,chen2021decomposition,PichlerXu2022,JiangSunChen2024}. These results do not generally characterize first--order behavior as the ambiguity radius vanishes. For $ 1 < r < \infty $, Bartl et al. \cite{Bartl2021} pioneered a general first--order sensitivity framework for optimal values and solutions in single--stage Wasserstein DRO under suitable assumptions including differentiability in uncertainty and zero boundary mass. Their optimal--solution sensitivity result further requires twice continuous differentiability and an invertible Hessian of the nominal objective. Their supplement extends the optimal--value sensitivity result to weakly differentiable losses under absolute continuity of the reference distribution and suitable regularity of the weak derivative \cite[Remark 7.3]{Bartl2021Appendix}. Nendel and Sgarabottolo \cite{NendelSgarabottolo2026} studied Wasserstein--penalized risk functionals for fixed losses on the entire Hilbert space, allowing positive probability mass at nondifferentiability points through measurable directions of steepest ascent, but without an outer minimization over first--stage decisions. Two--stage DRO may involve nonsmooth recourse and positive boundary mass, which can arise when the bounds of $ \Xi $ are set using demand samples \cite[Section 5.1]{duque2022distributionally}. These features motivate relaxing the differentiability and zero boundary mass assumptions to extend sensitivity analysis to such two--stage models.

For multistage problems, Bartl and Wiesel \cite{BartlWiesel2023} studied $ \sup_{ \mathbb{ Q } } \inf_{ a } \mathbb{ E }_{ \mathbb{ Q } } [ f ( X, a ( X ) ) ] $, where $ \mathbb{ Q } $ lies in an adapted Wasserstein ball and $ a $ is a predictable policy, whereas Jiang and Obłój \cite{JiangObloj2026} considered fixed losses without an outer minimization over first--stage decisions. Neither formulation directly yields first--order sensitivity results for \eqref{eq:wasserstein-ball-problem} as a two--stage special case, nor does it explain how the effects of a Wasserstein perturbation propagate from the first stage to the second.

Interestingly, Gao et al. \cite{GaoChenKleywegt2024} studied variation regularization under an empirical reference distribution, revealing different behavior for $ r = 1 $ and $ r > 1 $. For $ r = 1 $, Gotoh et al. \cite[Sections 3.1 and 4.4]{GotohKimLim2026} connected regularization to worst--case sensitivity and used sensitivity to inform ambiguity--set selection and the tradeoff between nominal performance and robustness. An intriguing question is whether this distinction extends to first--order sensitivity in two--stage Wasserstein DRO. We therefore study $ r = 1 $ and $ 1 < r \leqslant \infty $ separately.

Related Wasserstein sensitivity studies address regret optimization \cite{FiechtnerBlanchet2026}, higher--order expansions under Wasserstein and adapted Wasserstein distances with higher--order regularity \cite{Sauldubois2026HigherOrder}, and martingale constraints on transport couplings \cite[Section 2.3]{NendelSgarabottolo2026} and candidate models \cite{SaulduboisTouzi2026}. Applications include portfolio optimization \cite{OblojWiesel2021} and neural network robustness \cite{bai2023neuralrobustness,bai2025adversarialtraining}. Sensitivity analysis also extends to other ambiguity sets, with results and methods depending on their formulation \cite{GotohKimLim2026}. These include $ \phi $--divergence--based models \cite{Lam2016,GotohKimLim2018,GotohKimLim2021,GotohKimLim2025,HeLam2026}, Bayesian ambiguity sets \cite{GotohKimLim2026Bayesian}, and moment information \cite{ZhaoLiWang2026,LiuSaldanhaWangMao2022}. For example, under suitable conditions, a Kullback--Leibler divergence ball of radius $ \varepsilon $ can yield a worst--case expected cost increase of order $ \sqrt{ \varepsilon } $ \cite{Lam2016}, unlike the $ O ( \varepsilon ) $ scaling in first--order Wasserstein sensitivity results \cite{Bartl2021}. Unlike the above ambiguity sets, Wasserstein balls quantify distributional perturbations through the transport of scenarios, naturally connecting distributional sensitivity with the joint effects of first--stage decision and scenario perturbations on second--stage recourse.

To develop a unified sensitivity framework for Wasserstein balls and penalties, we use the following convex risk functional with the penalty scaling from \cite{NendelSgarabottolo2026}.
\begin{equation}\label{eq:model}
	\begin{aligned}
		I ( h ) Z ( \bm{ x }, \cdot ) & = \sup_{ \mathbb{ Q } \in \mathcal{ P }_{ r } ( \Xi ) } \bigg\{ \int_{ \Xi } Z ( \bm{ x }, \bm{ \xi } ) \mathbb{ Q } ( \text{d} \bm{ \xi } ) - \phi_{ h } ( d_{ r } ( \mathbb{ P }, \mathbb{ Q } ) ) \bigg\}, \ \phi_{ h } ( a ) = h \phi ( \dfrac{ a }{ h } ), \ h > 0.\\
		I ( 0 ) Z ( \bm{ x }, \cdot ) & = \int_{ \Xi } Z ( \bm{ x }, \bm{ \xi } ) \mathbb{ P } ( \text{d} \bm{ \xi } ).
	\end{aligned}
\end{equation}
Here the parameter $ h $ controls the penalty scale, and we study the Wasserstein--penalized TSDRO problem $ \inf_{ \bm{ x } \in \mathcal{ X } } I ( h ) Z ( \bm{ x }, \cdot ) $ as $ h \downarrow 0 $. The penalty framework generalizes the Wasserstein ball constraint $ d_{ r } ( \mathbb{ P }, \mathbb{ Q } ) \leqslant \varepsilon $ by allowing deviations from $ \mathbb{ P } $ to be penalized rather than excluded. $ \phi = \iota_{ [ 0, 1 ] } $ recovers the Wasserstein DRO formulation with radius $ h $, where $ \iota_{ [ 0, 1 ] } ( a ) = 0 $ for $ a \in [ 0, 1 ] $ and $ +\infty $ otherwise.

When the first--stage minima are attained, we aim to characterize the optimal value sensitivity
\begin{equation*}
	\lim_{ h \downarrow 0 } \dfrac{ \displaystyle \min_{ \bm{ x } \in \mathcal{ X } } I ( h ) Z ( \bm{ x }, \cdot ) - \min_{ \bm{ x } \in \mathcal{ X } } I ( 0 ) Z ( \bm{ x }, \cdot ) }{ h }.
\end{equation*}
For $ h \geqslant 0 $, let $ \bm{ x }^{ h } \in \operatorname*{argmin}_{ \bm{ x } \in \mathcal{ X } } I ( h ) Z ( \bm{ x }, \cdot ) $ and take $ \bm{ \xi }^{ h } \in \Xi $ with $ \bm{ \xi }^{ h } \to \bm{ \xi }^{ 0 } $ as $ h \downarrow 0 $. When the recourse minimum at $ ( \bm{ x }^{ h }, \bm{ \xi }^{ h } ) $ is attained, let $ \bm{ y }^{ h } $ be a corresponding second--stage optimal solution. Under suitable perturbation and regularity conditions, we study the sensitivity of these solutions as $ h \downarrow 0 $ through the difference quotients
\begin{equation*}
	\bm{ u }^{ h } := \dfrac{ \bm{ x }^{ h } - \bm{ x }^{ 0 } }{ h }, \quad \bm{ w }^{ h } := \dfrac{ \bm{ y }^{ h } - \bm{ y }^{ 0 } }{ h }.
\end{equation*}
We also trace how the first--stage response to a change in $ h $ combines with scenario transport to shape the first--order sensitivity of optimal recourse policies. The main contributions of this paper are as follows:

\textbullet \textbf{Joint sensitivity framework.} We establish a joint first--order sensitivity framework for Wasserstein--penalized TSDRO. Under simultaneous first--stage decision and uncertainty perturbations, we trace how first--order sensitivity to changes in $ h $ propagates from the recourse value through the risk functional to the first--stage optimal value and solutions, and ultimately to optimal recourse policies. For $ r > 1 $, our optimal--value sensitivity formula captures the interaction between first--stage and transport directions through an infimum over first--stage directions (absent from \cite[Theorem 2.2]{Bartl2021}) and, for each direction, a supremum over transport couplings. To derive this formula without assuming boundedness of $ \bm{ u }^{ h } $, we establish a lower bound valid for every first--stage direction. Under additional conditions, we also construct asymptotically worst--case distributions from couplings attaining this supremum.

\textbullet \textbf{Relaxed conditions.} Under assumptions different from those in \cite{Bartl2021,Bartl2021Appendix,FiechtnerBlanchet2026,NendelSgarabottolo2026}, our results allow nonsmooth recourse in \eqref{eq:primal} and $ \mathbb{ P } ( \operatorname{bd} \Xi ) > 0 $ ($ \operatorname{bd} $ for boundary), as we construct measurable feasible approximations of tangent directions, including those at boundary points, rather than truncating perturbations \cite[Section 7.2]{Bartl2021Appendix} and \cite[Appendix B.1]{FiechtnerBlanchet2026}.

\textbullet \textbf{Dual representation and reformulation.} Extending smooth single--stage sensitivity analysis to two--stage DRO with nonsmooth recourse brings a supremum over transport couplings into the first--order sensitivity formula. For computation in $ 1 < r < \infty $, we derive a dual representation and obtain an exact convex reformulation for empirical Wasserstein balls. For $ r = 1 $, we obtain the exact formula without a separate reformulation.

\textbullet \textbf{Distinct sensitivity mechanisms across Wasserstein orders.} We establish unified sensitivity results for $ r \in ( 1, \infty ] $, where sensitivity depends on joint directional derivatives over tangent cones. However, for $ r = 1 $, sensitivity to distributional perturbations depends on a Lipschitz modulus of the recourse function. This distinction echoes the phenomenon observed by Gao et al. \cite{GaoChenKleywegt2024}.

Section \ref{subsec:preparation} presents recourse--value sensitivity and stability. Section \ref{sec:joint-sensitivity} develops joint first--order sensitivity results for $ 1 < r \leqslant \infty $, and Section \ref{sec:duality-computation} gives a dual representation and an exact reformulation. Section \ref{sec:r1} treats sensitivity for $ r = 1 $. Section \ref{sec:conclusion} concludes.

\section{Sensitivity of the recourse value and stability results}\label{subsec:preparation}

\textbf{Notation.} On $ \mathcal{ H } $, $ \langle \cdot, \cdot \rangle_{ \mathcal{ H } } $ and $ | \cdot |_{ \mathcal{ H } } $ denote the inner product and its norm, and the transport norm $ \| \cdot \| $ is assumed equivalent to $ | \cdot |_{ \mathcal{ H } } $. The Euclidean norm $ \| \cdot \|_{ 2 } $ induces the point--to--set distance $ \operatorname{dist}_{ 2 } $. For $ \bm{ \xi } \in \Xi $, the tangent cone is $ \mathcal{ T }_{ \Xi } ( \bm{ \xi } ) = \operatorname{cl} \bigcup_{ t > 0 } ( \Xi - \bm{ \xi } ) / t $, where $ \operatorname{cl} $ denotes norm closure. The tangent cone is defined analogously for other closed convex sets. The indicator $ \iota $ is $ 0 $ on the set in its subscript and $ +\infty $ elsewhere, and $ ( t )_{ + } = \max \{ t, 0 \} $ for $ t \in \mathbb{ R } $. The symbols $ \# $ and $ \delta_{ \bm{ \xi } } $ denote pushforwards under measurable maps and the Dirac measure at $ \bm{ \xi } $, respectively. The conjugate exponent is $ r^{ * } = r / ( r - 1 ) $ for $ 1 < r < \infty $, with $ r^{ * } = 1 $ for $ r = \infty $, and the conjugate of $ \phi $ is $ \phi^{ * } ( a ) = \sup_{ b \geqslant 0 } \{ a b - \phi ( b ) \} $ for $ a \in \mathbb{ R } $. For $ h \geqslant 0 $, $ \mathcal{ X }_{ h }^{ * } := \operatorname*{argmin}_{ \bm{ x } \in \mathcal{ X } } I ( h ) Z ( \bm{ x }, \cdot ) $.

The results in this section hold for all Wasserstein orders $ 1 \leqslant r \leqslant \infty $. We use the dual of \eqref{eq:primal} to obtain Lipschitz estimates and directional derivatives of $ Z $.

\begin{assumption}\label{ass:base}
	The dual feasible set $ \Pi = \{ \bm{ \pi } \in \mathbb{ R }^{ n_{ b } } : \bm{ \pi } \geqslant \bm{ 0 }, \ \bm{ q } - W^{ \top } \bm{ \pi } \in \mathcal{ K }_{ y }^{ * } \} $ is nonempty and compact, where $ \mathcal{ K }_{ y }^{ * } $ is the dual cone of $ \mathcal{ K }_{ y } $.
\end{assumption}
\begin{remark}
	Under Assumption \ref{ass:base}, strong duality holds for \eqref{eq:primal} on $ \mathbb{ R }^{ n_{ x } } \times \mathcal{ H } $ \cite[Theorem 2]{Duffin1978}. Since $ \Pi $ is compact, the dual maximum is attained and
	\begin{equation}\label{eq:recourse}
		Z ( \bm{ x }, \bm{ \xi } ) = \max_{ \bm{ \pi } \in \Pi } \bm{ \pi }^{ \top } \bm{ b } ( \bm{ x }, \bm{ \xi } ).
	\end{equation}
	Moreover, Assumption \ref{ass:base} implies complete recourse without requiring the dual strict feasibility condition in \cite[Assumption 2.1]{ByeonFangKim2025}. Here, complete recourse means that for every $ \bm{ x } \in \mathbb{ R }^{ n_{ x } } $ and $ \bm{ \xi } \in \mathcal{ H } $, there exists $ \bm{ y } \in \mathcal{ K }_{ y } $ such that $ W \bm{ y } \geqslant R ( \bm{ x } ) + T ( \bm{ x } ) \bm{ \xi } = \bm{ b } ( \bm{ x }, \bm{ \xi } ) $.
\end{remark}

Throughout this paper, $ L > 0 $ denotes a sufficiently large generic constant. Since $ R $ and $ T $ are affine, their Fr\'echet derivatives $ R' $ and $ T' $ are bounded and independent of the base point $ \bm{ x } $. The dual representation \eqref{eq:recourse} and compactness of $ \Pi $ yield the following three Lipschitz estimates.
\begin{align}
	\begin{split}
		| Z ( \bm{ x }^{ 1 }, \bm{ \xi }^{ 1 } ) - Z ( \bm{ x }^{ 2 }, \bm{ \xi }^{ 2 } ) | & \leqslant \max_{ \bm{ \pi } \in \Pi } | \bm{ \pi }^{ \top } [ \bm{ b } ( \bm{ x }^{ 1 }, \bm{ \xi }^{ 1 } ) - \bm{ b } ( \bm{ x }^{ 2 }, \bm{ \xi }^{ 2 } ) ] | \\
		& \overset{\text{Hölder}}{\leqslant} L \| \bm{ b } ( \bm{ x }^{ 1 }, \bm{ \xi }^{ 1 } ) - \bm{ b } ( \bm{ x }^{ 2 }, \bm{ \xi }^{ 2 } ) \|_{ 2 }, \ \forall \bm{ x }^{ 1 }, \bm{ x }^{ 2 } \in \mathbb{ R }^{ n_{ x } }, \ \bm{ \xi }^{ 1 }, \bm{ \xi }^{ 2 } \in \mathcal{ H }.
	\end{split}\label{eq:recourse-global-lipschitz}\\
	\begin{split}
		| Z ( \bm{ x }, \bm{ \xi }^{ 1 } ) - Z ( \bm{ x }, \bm{ \xi }^{ 2 } ) | & \overset{\eqref{eq:recourse-global-lipschitz}}{\leqslant} L \| T ( \bm{ x } ) ( \bm{ \xi }^{ 1 } - \bm{ \xi }^{ 2 } ) \|_{ 2 } \\
		& \leqslant L \big[ \| T ( \bm{ 0 } ) ( \bm{ \xi }^{ 1 } - \bm{ \xi }^{ 2 } ) \|_{ 2 } + \| T' ( \bm{ 0 } ) [ \bm{ x } ] ( \bm{ \xi }^{ 1 } - \bm{ \xi }^{ 2 } ) \|_{ 2 } \big] \\
		& \leqslant L ( 1 + \| \bm{ x } \|_{ 2 } ) \| \bm{ \xi }^{ 1 } - \bm{ \xi }^{ 2 } \|, \ \forall \bm{ x } \in \mathbb{ R }^{ n_{ x } }, \ \bm{ \xi }^{ 1 }, \bm{ \xi }^{ 2 } \in \mathcal{ H }.
	\end{split}\label{eq:scenario-lipschitz}\\
	\begin{split}
		| Z ( \bm{ x }^{ 1 }, \bm{ \xi } ) - Z ( \bm{ x }^{ 2 }, \bm{ \xi } ) | & \overset{\eqref{eq:recourse-global-lipschitz}}{\leqslant} L \| R ( \bm{ x }^{ 1 } ) - R ( \bm{ x }^{ 2 } ) + ( T ( \bm{ x }^{ 1 } ) - T ( \bm{ x }^{ 2 } ) ) \bm{ \xi } \|_{ 2 } \\
		& \leqslant L ( \| R' ( \bm{ x }^{ 1 } ) ( \bm{ x }^{ 1 } - \bm{ x }^{ 2 } ) \|_{ 2 } + \| T' ( \bm{ x }^{ 1 } ) [ \bm{ x }^{ 1 } - \bm{ x }^{ 2 } ] \bm{ \xi } \|_{ 2 } ) \\
		& \leqslant L ( 1 + \| \bm{ \xi } \| ) \| \bm{ x }^{ 1 } - \bm{ x }^{ 2 } \|_{ 2 }, \ \forall \bm{ x }^{ 1 }, \bm{ x }^{ 2 } \in \mathbb{ R }^{ n_{ x } }, \ \bm{ \xi } \in \mathcal{ H }.
	\end{split}\label{eq:decision-lipschitz}
\end{align}

We first characterize the joint sensitivity of the recourse function (the second--stage optimal value) with respect to perturbations of the first--stage decision $ \bm{ x } $ and uncertainty $ \bm{ \xi } $ along directions $ \bm{ u } \in \mathbb{ R }^{ n_{ x } } $ and $ \bm{ v } \in \mathcal{ H } $, respectively.

\begin{theorem}\label{thm:recourse-derivative}
	Under Assumption \ref{ass:base}, fix $ \bm{ x }^{ 0 } \in \mathbb{ R }^{ n_{ x } } $ and $ \bm{ \xi }^{ 0 } \in \mathcal{ H } $. Then,
	\begin{enumerate}
		\item [\textbf{(i)}] Pointwise convergence. For any $ \bm{ u } \in \mathbb{ R }^{ n_{ x } } $ and $ \bm{ v } \in \mathcal{ H } $, the following limit exists:
		\begin{equation*}
			\begin{aligned}
				Z' ( \bm{ x }^{ 0 }, \bm{ \xi }^{ 0 }; \bm{ u }, \bm{ v } ) : & = \lim_{ h \downarrow 0 } \dfrac{ Z ( \bm{ x }^{ 0 } + h \bm{ u }, \bm{ \xi }^{ 0 } + h \bm{ v } ) - Z ( \bm{ x }^{ 0 }, \bm{ \xi }^{ 0 } ) }{ h } \\
				& = \max_{ \bm{ \pi } \in \Pi ( \bm{ x }^{ 0 }, \bm{ \xi }^{ 0 } ) } \bm{ \pi }^{ \top } [ R' ( \bm{ x }^{ 0 } ) \bm{ u } + T' ( \bm{ x }^{ 0 } ) [ \bm{ u } ] \bm{ \xi }^{ 0 } + T ( \bm{ x }^{ 0 } ) \bm{ v } ],
			\end{aligned}
		\end{equation*}
		where $ \Pi ( \bm{ x }, \bm{ \xi } ) := \operatorname*{argmax}_{ \bm{ \pi } \in \Pi } \bm{ \pi }^{ \top } \bm{ b } ( \bm{ x }, \bm{ \xi } ) $ for $ ( \bm{ x }, \bm{ \xi } ) \in \mathbb{ R }^{ n_{ x } } \times \mathcal{ H } $.

		\item [\textbf{(ii)}] Uniform convergence. For any $ 0 \leqslant M_{ \bm{ u } } < \infty $ and $ 0 \leqslant M_{ \bm{ v } } < \infty $,
		\begin{equation*}
			\lim_{ h \downarrow 0 } \sup_{ \substack{ \| \bm{ u } \|_{ 2 } \leqslant M_{ \bm{ u } } \\ \| \bm{ v } \| \leqslant M_{ \bm{ v } } } } \bigg| \dfrac{ Z ( \bm{ x }^{ 0 } + h \bm{ u }, \bm{ \xi }^{ 0 } + h \bm{ v } ) - Z ( \bm{ x }^{ 0 }, \bm{ \xi }^{ 0 } ) }{ h } - Z' ( \bm{ x }^{ 0 }, \bm{ \xi }^{ 0 }; \bm{ u }, \bm{ v } ) \bigg| = 0.
		\end{equation*}
	\end{enumerate}
\end{theorem}

\begin{proof}
	Let $ \bm{ b }^{ 0 } = \bm{ b } ( \bm{ x }^{ 0 }, \bm{ \xi }^{ 0 } ) $. For $ \bm{ u } \in \mathbb{ R }^{ n_{ x } } $ and $ \bm{ v } \in \mathcal{ H } $, let $ \tilde{ \bm{ b } } = R' ( \bm{ x }^{ 0 } ) \bm{ u } + T' ( \bm{ x }^{ 0 } ) [ \bm{ u } ] \bm{ \xi }^{ 0 } + T ( \bm{ x }^{ 0 } ) \bm{ v } $.

	(i) We compute the right derivative at $ h = 0 $ of the function $ h \mapsto Z ( \bm{ x }^{ 0 } + h \bm{ u }, \bm{ \xi }^{ 0 } + h \bm{ v } ) = \max_{ \bm{ \pi } \in \Pi } \bm{ \pi }^{ \top } \bm{ b } ( \bm{ x }^{ 0 } + h \bm{ u }, \bm{ \xi }^{ 0 } + h \bm{ v } ) = \max_{ \bm{ \pi } \in \Pi } \bm{ \pi }^{ \top } [ \bm{ b }^{ 0 } + h \tilde{ \bm{ b } } + h^{ 2 } T' ( \bm{ x }^{ 0 } ) [ \bm{ u } ] \bm{ v } ] $.
	\begin{equation*}
		\begin{aligned}
			\bigg. \dfrac{ \text{d} }{ \text{d} h } \bm{ \pi }^{ \top } \bm{ b } ( \bm{ x }^{ 0 } + h \bm{ u }, \bm{ \xi }^{ 0 } + h \bm{ v } ) \Big|_{ h = 0 } & = \bm{ \pi }^{ \top } \tilde{ \bm{ b } }, \quad \forall \bm{ \pi } \in \Pi, \\
			\operatorname*{argmax}_{ \bm{ \pi } \in \Pi } \bm{ \pi }^{ \top } \bm{ b } ( \bm{ x }^{ 0 } + h \bm{ u }, \bm{ \xi }^{ 0 } + h \bm{ v } ) \Big|_{ h = 0 } & = \operatorname*{argmax}_{ \bm{ \pi } \in \Pi } \bm{ \pi }^{ \top } \bm{ b }^{ 0 } = \Pi ( \bm{ x }^{ 0 }, \bm{ \xi }^{ 0 } ).
		\end{aligned}
	\end{equation*}
	Hence Danskin's theorem \cite[Theorem 4.13]{BonnansShapiro2000} applied to this function gives the formula in (i).

	(ii) The map $ \bm{ b } \mapsto \max_{ \bm{ \pi } \in \Pi } \bm{ \pi }^{ \top } \bm{ b } $ is globally Lipschitz by the argument for \eqref{eq:recourse-global-lipschitz}. By the same argument as in (i), we have
	\begin{equation*}
		\lim_{ h \downarrow 0 } \dfrac{ \displaystyle \max\limits_{ \bm{ \pi } \in \Pi } \bm{ \pi }^{ \top } ( \bm{ b }^{ 0 } + h \tilde{ \bm{ b } } ) - \max\limits_{ \bm{ \pi } \in \Pi } \bm{ \pi }^{ \top } \bm{ b }^{ 0 } }{ h } = \max\limits_{ \bm{ \pi } \in \Pi ( \bm{ x }^{ 0 }, \bm{ \xi }^{ 0 } ) } \bm{ \pi }^{ \top } \tilde{ \bm{ b } } = Z' ( \bm{ x }^{ 0 }, \bm{ \xi }^{ 0 }; \bm{ u }, \bm{ v } ).
	\end{equation*}
	The triangle inequality together with \eqref{eq:recourse} and (i) gives
	\begin{equation*}
		\begin{aligned}
			& \bigg| \dfrac{ Z ( \bm{ x }^{ 0 } + h \bm{ u }, \bm{ \xi }^{ 0 } + h \bm{ v } ) - Z ( \bm{ x }^{ 0 }, \bm{ \xi }^{ 0 } ) }{ h } - Z' ( \bm{ x }^{ 0 }, \bm{ \xi }^{ 0 }; \bm{ u }, \bm{ v } ) \bigg| \\
			\leqslant \ & \bigg| \dfrac{ \displaystyle \max\limits_{ \bm{ \pi } \in \Pi } \bm{ \pi }^{ \top } ( \bm{ b }^{ 0 } + h \tilde{ \bm{ b } } ) - \max\limits_{ \bm{ \pi } \in \Pi } \bm{ \pi }^{ \top } \bm{ b }^{ 0 } }{ h } - \max\limits_{ \bm{ \pi } \in \Pi ( \bm{ x }^{ 0 }, \bm{ \xi }^{ 0 } ) } \bm{ \pi }^{ \top } \tilde{ \bm{ b } } \bigg| + \dfrac{ 1 }{ h } \bigg| \max\limits_{ \bm{ \pi } \in \Pi } \bm{ \pi }^{ \top } [ \bm{ b }^{ 0 } + h \tilde{ \bm{ b } } + h^{ 2 } T' ( \bm{ x }^{ 0 } ) [ \bm{ u } ] \bm{ v } ] - \max\limits_{ \bm{ \pi } \in \Pi } \bm{ \pi }^{ \top } ( \bm{ b }^{ 0 } + h \tilde{ \bm{ b } } ) \bigg| \\
			\leqslant \ & \sup_{ \tilde{ \bm{ b } } \in \mathcal{ B } } \bigg| \dfrac{ \displaystyle \max\limits_{ \bm{ \pi } \in \Pi } \bm{ \pi }^{ \top } ( \bm{ b }^{ 0 } + h \tilde{ \bm{ b } } ) - \max\limits_{ \bm{ \pi } \in \Pi } \bm{ \pi }^{ \top } \bm{ b }^{ 0 } }{ h } - \max\limits_{ \bm{ \pi } \in \Pi ( \bm{ x }^{ 0 }, \bm{ \xi }^{ 0 } ) } \bm{ \pi }^{ \top } \tilde{ \bm{ b } } \bigg| + h \max\limits_{ \bm{ \pi } \in \Pi } \big| \bm{ \pi }^{ \top } T' ( \bm{ x }^{ 0 } ) [ \bm{ u } ] \bm{ v } \big|,
		\end{aligned}
	\end{equation*}
	where $ \mathcal{ B } = \operatorname{cl} \{ \tilde{ \bm{ b } } : \| \bm{ u } \|_{ 2 } \leqslant M_{ \bm{ u } }, \| \bm{ v } \| \leqslant M_{ \bm{ v } } \} $ is compact in $ \mathbb{ R }^{ n_{ b } } $. Since the pointwise limit is continuous, Dini's theorem gives uniform convergence on $ \mathcal{ B } $ along $ h = 1 / n $. Monotonicity then extends this convergence to arbitrary $ h \downarrow 0 $. Also, $ h \max_{ \bm{ \pi } \in \Pi } | \bm{ \pi }^{ \top } T' ( \bm{ x }^{ 0 } ) [ \bm{ u } ] \bm{ v } | \leqslant L M_{ \bm{ u } } M_{ \bm{ v } } h \to 0 $. Hence, both terms converge uniformly to zero, proving (ii).
\end{proof}

\begin{example}\label{ex:infty-duality-gap}
	The joint first--order effect need not equal the sum of the separate effects. To see this, consider the recourse function
	\begin{equation*}
		Z ( x, \xi ) = \min_{ y \in \mathbb{ R } } \{ y : y \geqslant 0, \ y \geqslant \xi - x \} = \max \{ 0, \xi - x \}.
	\end{equation*}
	Then $ [ Z ( h u, h v ) - Z ( 0, 0 ) ] / h = \max \{ 0, v - u \} $ for $ h > 0 $, so $ Z' ( 0, 0; 1, 1 ) = 0 < Z' ( 0, 0; 1, 0 ) + Z' ( 0, 0; 0, 1 ) = 1 $.
\end{example}

To analyze joint perturbations directly, we first record two properties of the joint directional derivative. For every $ ( \bm{ x }, \bm{ \xi } ) \in \mathbb{ R }^{ n_{ x } } \times \mathcal{ H } $, the directional derivative is positively homogeneous:
\begin{equation}\label{eq:recourse-homogeneity}
	Z' ( \bm{ x }, \bm{ \xi }; t \bm{ u }, t \bm{ v } ) \overset{\text{Thm \ref{thm:recourse-derivative}(i)}}{=} t Z' ( \bm{ x }, \bm{ \xi }; \bm{ u }, \bm{ v } ), \ \forall t \geqslant 0, \ \bm{ u } \in \mathbb{ R }^{ n_{ x } }, \ \bm{ v } \in \mathcal{ H }.
\end{equation}
Moreover, as in \eqref{eq:scenario-lipschitz} and \eqref{eq:decision-lipschitz}, $ Z' ( \bm{ x }, \bm{ \xi }; \bm{ u }, \bm{ v } ) $ satisfies
\begin{equation}\label{eq:joint-lipschitz}
	\begin{aligned}
		| Z' ( \bm{ x }, \bm{ \xi }; \bm{ u }^{ 1 }, \bm{ v } ) - Z' ( \bm{ x }, \bm{ \xi }; \bm{ u }^{ 2 }, \bm{ v } ) | & \leqslant L ( 1 + \| \bm{ \xi } \| ) \| \bm{ u }^{ 1 } - \bm{ u }^{ 2 } \|_{ 2 }, \ \forall \bm{ u }^{ 1 }, \bm{ u }^{ 2 } \in \mathbb{ R }^{ n_{ x } }, \ \bm{ v } \in \mathcal{ H }, \\
		| Z' ( \bm{ x }, \bm{ \xi }; \bm{ u }, \bm{ v }^{ 1 } ) - Z' ( \bm{ x }, \bm{ \xi }; \bm{ u }, \bm{ v }^{ 2 } ) | & \leqslant L ( 1 + \| \bm{ x } \|_{ 2 } ) \| \bm{ v }^{ 1 } - \bm{ v }^{ 2 } \|, \ \forall \bm{ u } \in \mathbb{ R }^{ n_{ x } }, \ \bm{ v }^{ 1 }, \bm{ v }^{ 2 } \in \mathcal{ H }.
	\end{aligned}
\end{equation}

To bound changes in the risk functional in \eqref{eq:model}, we combine the recourse estimates above with the following properties of the Wasserstein distance and the penalty function.

\begin{remark}\label{rem:wasserstein-properties}
	Since $ \mathcal{ H } $ is separable and $ \Xi $ is closed, $ \Xi $ is Polish. The equivalence of $ \| \cdot \| $ and $ | \cdot |_{ \mathcal{ H } } $ implies that the transportation cost is continuous. Thus, for $ 1 \leqslant r < \infty $, the infimum in Definition \ref{def:wasserstein-distance} is attained \cite[Theorem 4.1]{Villani2009}. For $ r = \infty $, it is attained because $ \Gamma ( \mathbb{ P }, \mathbb{ Q } ) $ is weakly compact and the essential--supremum transport cost is weakly lower semicontinuous. For the Wasserstein order $ r $ under consideration, we assume throughout that the reference distribution $ \mathbb{ P } \in \mathcal{ P }_{ r } ( \Xi ) $. For $ 1 \leqslant r_{ 1 } \leqslant r_{ 2 } \leqslant \infty $, Lyapunov's inequality gives $ \mathcal{ P }_{ r_{ 2 } } ( \Xi ) \subseteq \mathcal{ P }_{ r_{ 1 } } ( \Xi ) $ and $ d_{ r_{ 1 } } ( \mathbb{ P }, \mathbb{ Q } ) \leqslant d_{ r_{ 2 } } ( \mathbb{ P }, \mathbb{ Q } ) $ for $ \mathbb{ P } $, $ \mathbb{ Q } \in \mathcal{ P }_{ r_{ 2 } } ( \Xi ) $.
\end{remark}

\begin{assumption}[Penalty function]\label{ass:penalty}
	Let $ \phi : [ 0, \infty ) \to [ 0, \infty ] $ be nondecreasing, with $ \phi ( 0 ) = 0 $ and $ \lim_{ a \to \infty } \phi ( a ) / a = \infty $.
\end{assumption}

By Assumption \ref{ass:penalty}, $ \phi^{ * } $ is finite, nonnegative, convex, nondecreasing, and continuous on $ \mathbb{ R } $. We use this conjugate to bound the change in the risk functional and establish the following properties.

\begin{proposition}[Stability and regularity of the risk functional]\label{prop:risk-functional-stability}
	Under Assumptions \ref{ass:base} and \ref{ass:penalty}, fix $ 1 \leqslant r \leqslant \infty $.
	\begin{enumerate}
		\item [\textbf{(i)}] Quantitative stability. $ 0 \leqslant I ( h ) Z ( \bm{ x }, \cdot ) - I ( 0 ) Z ( \bm{ x }, \cdot ) \leqslant h \phi^{ * } ( L ( 1 + \| \bm{ x } \|_{ 2 } ) ) $ holds for any $ \bm{ x } \in \mathbb{ R }^{ n_x } $ and $ h > 0 $.

		\item [\textbf{(ii)}] Qualitative stability. For every fixed $ \bm{ x } \in \mathbb{ R }^{ n_x } $, $ I ( h ) Z ( \bm{ x }, \cdot ) \to I ( 0 ) Z ( \bm{ x }, \cdot ) $ as $ h \downarrow 0 $.

		\item [\textbf{(iii)}] Regularity. For every $ h \geqslant 0 $, the function $ \bm{ x } \mapsto I ( h ) Z ( \bm{ x }, \cdot ) $ is finite and convex on $ \mathbb{ R }^{ n_x } $, hence continuous.
	\end{enumerate}
\end{proposition}

\begin{proof}
	We first show that $ I ( 0 ) Z ( \bm{ x }, \cdot ) $ is finite. Fix $ \bm{ x } \in \mathbb{ R }^{ n_x } $ and $ \bm{ \xi }^{ 0 } \in \Xi $. Then
	\begin{equation*}
		| I ( 0 ) Z ( \bm{ x }, \cdot ) | \leqslant \int_{ \Xi } | Z ( \bm{ x }, \bm{ \xi } ) | \mathbb{ P } ( \text{d} \bm{ \xi } ) \overset{\eqref{eq:scenario-lipschitz}}{\leqslant} | Z ( \bm{ x }, \bm{ \xi }^{ 0 } ) | + L ( 1 + \| \bm{ x } \|_{ 2 } ) \| \bm{ \xi } - \bm{ \xi }^{ 0 } \|_{ L^{ 1 } ( \mathbb{ P } ) } \overset{\text{Mink.}}{\leqslant} | Z ( \bm{ x }, \bm{ \xi }^{ 0 } ) | + L ( 1 + \| \bm{ x } \|_{ 2 } ) \big( \| \bm{ \xi } \|_{ L^{ 1 } ( \mathbb{ P } ) } + \| \bm{ \xi }^{ 0 } \| \big) < \infty,
	\end{equation*}
	where $ Z ( \bm{ x }, \bm{ \xi }^{ 0 } ) $ is finite by \eqref{eq:recourse} and $ \mathbb{ P } \in \mathcal{ P }_{ r } ( \Xi ) \subseteq \mathcal{ P }_{ 1 } ( \Xi ) $ by Remark \ref{rem:wasserstein-properties}. The same argument shows that $ Z ( \bm{ x }, \cdot ) $ is integrable under every $ \mathbb{ Q } \in \mathcal{ P }_{ r } ( \Xi ) $.

	(i) and (ii). Taking $ \mathbb{ Q } = \mathbb{ P } $ in \eqref{eq:model} and using $ \phi ( 0 ) = 0 $ give $ I ( h ) Z ( \bm{ x }, \cdot ) \geqslant I ( 0 ) Z ( \bm{ x }, \cdot ) $ for $ \bm{ x } \in \mathbb{ R }^{ n_x } $ and $ h > 0 $. For any $ 1 \leqslant r \leqslant \infty $, $ \bm{ x } \in \mathbb{ R }^{ n_x } $, $ h > 0 $, and $ \mathbb{ Q } \in \mathcal{ P }_{ r } ( \Xi ) $, let $ \tilde{ \gamma } \in \Gamma ( \mathbb{ P }, \mathbb{ Q } ) $. Thus,
	\begin{equation*}
		\begin{aligned}
			0 & \leqslant I ( h ) Z ( \bm{ x }, \cdot ) - I ( 0 ) Z ( \bm{ x }, \cdot ) \overset{\eqref{eq:model}}{=} \sup_{ \mathbb{ Q } \in \mathcal{ P }_{ r } ( \Xi ) } \bigg\{ \int_{ \Xi } Z ( \bm{ x }, \bm{ \eta } ) \mathbb{ Q } ( \text{d} \bm{ \eta } ) - \int_{ \Xi } Z ( \bm{ x }, \bm{ \xi } ) \mathbb{ P } ( \text{d} \bm{ \xi } ) - h \phi \bigg( \dfrac{ d_{ r } ( \mathbb{ P }, \mathbb{ Q } ) }{ h } \bigg) \bigg\} \\
			& = \sup_{ \mathbb{ Q } \in \mathcal{ P }_{ r } ( \Xi ) } \inf_{ \tilde{ \gamma } \in \Gamma ( \mathbb{ P }, \mathbb{ Q } ) } \bigg\{ \int_{ \Xi^{ 2 } } [ Z ( \bm{ x }, \bm{ \eta } ) - Z ( \bm{ x }, \bm{ \xi } ) ] \tilde{ \gamma } ( \text{d} \bm{ \xi }, \text{d} \bm{ \eta } ) - h \phi \bigg( \dfrac{ d_{ r } ( \mathbb{ P }, \mathbb{ Q } ) }{ h } \bigg) \bigg\} \\
			& \leqslant \sup_{ \mathbb{ Q } \in \mathcal{ P }_{ r } ( \Xi ) } \bigg\{ L ( 1 + \| \bm{ x } \|_{ 2 } ) d_{ 1 } ( \mathbb{ P }, \mathbb{ Q } ) - h \phi \bigg( \dfrac{ d_{ 1 } ( \mathbb{ P }, \mathbb{ Q } ) }{ h } \bigg) \bigg\} \\
			& \leqslant h \sup_{ a \geqslant 0 } \{ L ( 1 + \| \bm{ x } \|_{ 2 } ) a - \phi ( a ) \} = h \phi^{ * } ( L ( 1 + \| \bm{ x } \|_{ 2 } ) ) \to 0,
		\end{aligned}
	\end{equation*}
	where the penultimate inequality follows from \eqref{eq:scenario-lipschitz}, Assumption \ref{ass:penalty}, and Remark \ref{rem:wasserstein-properties}. Thus, (i) and (ii) follow.

	(iii). By \eqref{eq:recourse}, $ Z ( \cdot, \bm{ \xi } ) $ is convex for each $ \bm{ \xi } \in \Xi $. By \eqref{eq:model}, $ \bm{ x } \mapsto I ( h ) Z ( \bm{ x }, \cdot ) $ is convex for every $ h \geqslant 0 $, since expectations preserve convexity, as do pointwise suprema, and the penalty is independent of $ \bm{ x } $. Its finiteness follows from (i) and the finiteness of $ I ( 0 ) Z ( \bm{ x }, \cdot ) $, and its continuity follows from its finiteness and convexity on $ \mathbb{ R }^{ n_x } $.
\end{proof}

We next examine whether perturbed minimizers exist and where they can accumulate as $ h \downarrow 0 $.
\begin{assumption}\label{ass:nominal-solution}
	The set $ \mathcal{ X }_{ 0 }^{ * } $ is nonempty and bounded.
\end{assumption}

\begin{example}
	If $ \mathcal{ X }_{ 0 }^{ * } $ is unbounded, $ \mathcal{ X }_{ h }^{ * } $ may be empty for $ h > 0 $. Let $ \mathcal{ H } = \Xi = \mathbb{ R } $, $ \| \cdot \| = | \cdot | $, $ r = 1 $, $ \mathbb{ P } = \delta_{ 0 } $, and $ \phi = \iota_{ [ 0, 1 ] } $. Consider $ \mathcal{ X } = \{ \bm{ x } = ( x_{ 1 }, x_{ 2 } )^{ \top } \in \mathbb{ R }_{ + }^{ 2 } : x_{ 1 } x_{ 2 } \geqslant 1 \} $ and $ Z ( \bm{ x }, \xi ) = \min_{ y \in \mathbb{ R } } \{ y : y \geqslant x_{ 2 } \xi \} = x_{ 2 } \xi $, for which $ \Pi = \{ 1 \} $. Then $ I ( 0 ) Z ( \bm{ x }, \cdot ) = 0 $, so $ \mathcal{ X }_{ 0 }^{ * } = \mathcal{ X } $ is unbounded. For $ h > 0 $, using $ d_{ 1 } ( \delta_{ 0 }, \mathbb{ Q } ) = \int_{ \mathbb{ R } } | \xi | \mathbb{ Q } ( \text{d} \xi ) $ and $ d_{ 1 } ( \delta_{ 0 }, \delta_{ h } ) = h $, we obtain
	\begin{equation*}
		\begin{aligned}
			I ( h ) Z ( \bm{ x }, \cdot ) & = \sup_{ d_{ 1 } ( \delta_{ 0 }, \mathbb{ Q } ) \leqslant h } x_{ 2 } \int_{ \mathbb{ R } } \xi \mathbb{ Q } ( \text{d} \xi ) \leqslant h x_{ 2 } = x_{ 2 } \int_{ \mathbb{ R } } \xi \delta_{ h } ( \text{d} \xi ) \leqslant I ( h ) Z ( \bm{ x }, \cdot ), \\
			I ( h ) Z \bigg( \Big( k, \dfrac{ 1 }{ k } \Big)^{ \top }, \cdot \bigg) & = \dfrac{ h }{ k } \to 0.
		\end{aligned}
	\end{equation*}
	Since $ I ( h ) Z ( \bm{ x }, \cdot ) = h x_{ 2 } > 0 $ on $ \mathcal{ X } $ and $ ( k, 1 / k )^{ \top } \in \mathcal{ X } $ for $ k \geqslant 1 $, the infimum is zero and $ \mathcal{ X }_{ h }^{ * } = \emptyset $.
\end{example}

\begin{proposition}[Qualitative stability of first--stage optimal solutions]\label{prop:value-existence}
	Under Assumptions \ref{ass:base}--\ref{ass:nominal-solution}, fix $ 1 \leqslant r \leqslant \infty $. Then:
	\begin{enumerate}
		\item [\textbf{(i)}] For every $ h > 0 $, $ \mathcal{ X }_{ h }^{ * } $ is nonempty and compact.
		\item [\textbf{(ii)}] For any $ h_k \downarrow 0 $ and $ \bm{ x }^{ h_k } \in \mathcal{ X }_{ h_k }^{ * } $, the sequence $ \{ \bm{ x }^{ h_k } \} $ is bounded.
		\item [\textbf{(iii)}] Every cluster point of $ \{ \bm{ x }^{ h_k } \} $ belongs to $ \mathcal{ X }_{ 0 }^{ * } $.
	\end{enumerate}
\end{proposition}

\begin{proof}
	Fix $ \bm{ x }^{ 0 } \in \mathcal{ X }_{ 0 }^{ * } $. (i) Since $ \mathcal{ X } $ is nonempty, closed, and convex, Proposition \ref{prop:risk-functional-stability} (iii) implies that the function $ \bm{ x } \mapsto I ( 0 ) Z ( \bm{ x }, \cdot ) + \iota_{ \mathcal{ X } } ( \bm{ x } ) $ is proper, closed, and convex. Its minimizer set $ \mathcal{ X }_{ 0 }^{ * } $ is nonempty and bounded by Assumption \ref{ass:nominal-solution}. By \cite[Corollary 8.7.1]{rockafellar1970convex}, this function is level--bounded. By Proposition \ref{prop:risk-functional-stability} (i), $ \{ \bm{ x } \in \mathcal{ X } : I ( h ) Z ( \bm{ x }, \cdot ) \leqslant I ( h ) Z ( \bm{ x }^{ 0 }, \cdot ) \} \subseteq \{ \bm{ x } \in \mathcal{ X } : I ( 0 ) Z ( \bm{ x }, \cdot ) \leqslant I ( h ) Z ( \bm{ x }^{ 0 }, \cdot ) \} $. The set on the left is nonempty and compact. Therefore, by the Weierstrass theorem, $ \mathcal{ X }_{ h }^{ * } $ is nonempty and compact.

	(ii) Let $ h_k \downarrow 0 $ and $ \bm{ x }^{ h_k } \in \mathcal{ X }_{ h_k }^{ * } \subseteq \mathcal{ X } $. Then
	\begin{equation}\label{eq:nominal-value-convergence}
		\min_{ \bm{ x } \in \mathcal{ X } } I ( 0 ) Z ( \bm{ x }, \cdot ) \leqslant I ( 0 ) Z ( \bm{ x }^{ h_k }, \cdot ) \overset{\text{Prop \ref{prop:risk-functional-stability}(i)}}{\leqslant} I ( h_k ) Z ( \bm{ x }^{ h_k }, \cdot ) \leqslant I ( h_k ) Z ( \bm{ x }^{ 0 }, \cdot ) \xrightarrow{\text{Prop \ref{prop:risk-functional-stability}(ii)}} \min_{ \bm{ x } \in \mathcal{ X } } I ( 0 ) Z ( \bm{ x }, \cdot ).
	\end{equation}
	Thus, for all sufficiently large $ k $, $ \bm{ x }^{ h_k } \in \{ \bm{ x } \in \mathbb{ R }^{ n_x } : I ( 0 ) Z ( \bm{ x }, \cdot ) + \iota_{ \mathcal{ X } } ( \bm{ x } ) \leqslant I ( 0 ) Z ( \bm{ x }^{ 0 }, \cdot ) + 1 \} $ (take $ \varepsilon = 1 $). By the level--boundedness established in the proof of (i), this sublevel set is bounded, so $ \{ \bm{ x }^{ h_k } \} $ is bounded.

	(iii) Let $ \bar{ \bm{ x } } $ be any cluster point of $ \{ \bm{ x }^{ h_k } \} $. Along a subsequence, $ \bm{ x }^{ h_k } \to \bar{ \bm{ x } } $. Since $ \mathcal{ X } $ is closed, $ \bar{ \bm{ x } } \in \mathcal{ X } $. By Proposition \ref{prop:risk-functional-stability} (iii) and \eqref{eq:nominal-value-convergence}, $ I ( 0 ) Z ( \bar{ \bm{ x } }, \cdot ) = \lim_{ k \to \infty } I ( 0 ) Z ( \bm{ x }^{ h_k }, \cdot ) = \min_{ \bm{ x } \in \mathcal{ X } } I ( 0 ) Z ( \bm{ x }, \cdot ) $. Hence, $ \bar{ \bm{ x } } \in \mathcal{ X }_{ 0 }^{ * } $.
\end{proof}

\section{Joint first--order sensitivity analysis for \texorpdfstring{$ 1 < r \leqslant \infty $}{1 < r <= infinity}}\label{sec:joint-sensitivity}

\subsection{Joint first--order sensitivity of the risk functional}\label{subsec:joint-sensitivity}

We seek a first--order expansion of $ I ( h ) Z ( \bm{ x }^{ 0 } + h \bm{ u }, \cdot ) $ that is uniform for bounded $ \bm{ u } $. To this end, write $ \bm{ \eta } = \bm{ \xi } + h \bm{ v } $. Since $ \{ ( \bm{ \xi }, \bm{ v } ) \in \Xi \times \mathcal{ H } : \bm{ \xi } + h \bm{ v } \in \Xi \} $ is a Borel set, define
\begin{equation}\label{eq:scaled-couplings}
	\Gamma_{ h } ( \mathbb{ P } ) = \{ \gamma \in \mathcal{ P }_{ r } ( \Xi \times \mathcal{ H } ) : \gamma_{ 1 } = \mathbb{ P }, \ \gamma ( \{ ( \bm{ \xi }, \bm{ v } ) : \bm{ \xi } + h \bm{ v } \in \Xi \} ) = 1 \},
\end{equation}
where $ \gamma_{ 1 } $ denotes the first marginal of $ \gamma $. Here $ \mathcal{ P }_{ r } ( \Xi \times \mathcal{ H } ) $ consists of joint laws whose marginals have finite $ r $--th moments for $ r < \infty $ and bounded support for $ r = \infty $. For any $ \gamma \in \Gamma_{ h } ( \mathbb{ P } ) $, let $ \mathbb{ Q } = [ ( \bm{ \xi }, \bm{ v } ) \mapsto \bm{ \xi } + h \bm{ v } ]_{ \# } \gamma $. Then we have
\begin{equation}\label{eq:transport-bound}
	d_{ r } ( \mathbb{ P }, \mathbb{ Q } ) \overset{\text{Def \ref{def:wasserstein-distance}}}{=} \inf_{ \tilde{ \gamma } \in \Gamma ( \mathbb{ P }, \mathbb{ Q } ) } \| ( \bm{ \xi } + h \bm{ v } ) - \bm{ \xi } \|_{ L^{ r } ( \tilde{ \gamma } ) } \leqslant h \| \bm{ v } \|_{ L^{ r } ( \gamma ) }.
\end{equation}
When the coupling $ [ ( \bm{ \xi }, \bm{ v } ) \mapsto ( \bm{ \xi }, \bm{ \xi } + h \bm{ v } ) ]_{ \# } \gamma $ is optimal, equality holds in \eqref{eq:transport-bound}. Thus, the difference quotient of the risk functional under joint perturbations admits the following representation.

\begin{lemma}\label{lem:scaled-coupling}
	Under Assumptions \ref{ass:base}, \ref{ass:penalty}, fix $ 1 < r \leqslant \infty $ and $ \bm{ x }^{ 0 } \in \mathbb{ R }^{ n_{ x } } $. Then, for any $ h > 0 $ and $ \bm{ u } \in \mathbb{ R }^{ n_{ x } } $,
	\begin{equation*}
		\dfrac{ I ( h ) Z ( \bm{ x }^{ 0 } + h \bm{ u }, \cdot ) - I ( 0 ) Z ( \bm{ x }^{ 0 }, \cdot ) }{ h } = \sup_{ \gamma \in \Gamma_{ h } ( \mathbb{ P } ) } \bigg\{ \int_{ \Xi \times \mathcal{ H } } \dfrac{ Z ( \bm{ x }^{ 0 } + h \bm{ u }, \bm{ \xi } + h \bm{ v } ) - Z ( \bm{ x }^{ 0 }, \bm{ \xi } ) }{ h } \gamma ( \text{d} \bm{ \xi }, \text{d} \bm{ v } ) - \phi ( \| \bm{ v } \|_{ L^{ r } ( \gamma ) } ) \bigg\}.
	\end{equation*}
\end{lemma}

\begin{proof}
	First, we have
	\begin{equation}\label{eq:scaled-difference}
		\dfrac{ I ( h ) Z ( \bm{ x }^{ 0 } + h \bm{ u }, \cdot ) - I ( 0 ) Z ( \bm{ x }^{ 0 }, \cdot ) }{ h } \overset{\eqref{eq:model}}{=} \dfrac{ 1 }{ h } \sup_{ \mathbb{ Q } \in \mathcal{ P }_{ r } ( \Xi ) } \bigg\{ \int_{ \Xi } Z ( \bm{ x }^{ 0 } + h \bm{ u }, \bm{ \eta } ) \mathbb{ Q } ( \text{d} \bm{ \eta } ) - \int_{ \Xi } Z ( \bm{ x }^{ 0 }, \bm{ \xi } ) \mathbb{ P } ( \text{d} \bm{ \xi } ) - \phi_{ h } ( d_{ r } ( \mathbb{ P }, \mathbb{ Q } ) ) \bigg\}.
	\end{equation}

	($ \geqslant $) For any $ \gamma \in \Gamma_{ h } ( \mathbb{ P } ) $, let $ \mathbb{ Q } = [ ( \bm{ \xi }, \bm{ v } ) \mapsto \bm{ \xi } + h \bm{ v } ]_{ \# } \gamma \in \mathcal{ P }_{ r } ( \Xi ) $. Assumption \ref{ass:penalty} and \eqref{eq:transport-bound} yield $ \phi_{ h } ( d_{ r } ( \mathbb{ P }, \mathbb{ Q } ) ) \leqslant h \phi ( \| \bm{ v } \|_{ L^{ r } ( \gamma ) } ) $. Substituting this $ \mathbb{ Q } $ into \eqref{eq:scaled-difference}, we have
	\begin{equation*}
		\dfrac{ I ( h ) Z ( \bm{ x }^{ 0 } + h \bm{ u }, \cdot ) - I ( 0 ) Z ( \bm{ x }^{ 0 }, \cdot ) }{ h } \geqslant \int_{ \Xi \times \mathcal{ H } } \dfrac{ Z ( \bm{ x }^{ 0 } + h \bm{ u }, \bm{ \xi } + h \bm{ v } ) - Z ( \bm{ x }^{ 0 }, \bm{ \xi } ) }{ h } \gamma ( \text{d} \bm{ \xi }, \text{d} \bm{ v } ) - \phi ( \| \bm{ v } \|_{ L^{ r } ( \gamma ) } ).
	\end{equation*}
	Taking the supremum over $ \gamma \in \Gamma_{ h } ( \mathbb{ P } ) $ proves ($ \geqslant $).

	($ \leqslant $) For any $ \mathbb{ Q } \in \mathcal{ P }_{ r } ( \Xi ) $, let $ \gamma^{ * } \in \Gamma ( \mathbb{ P }, \mathbb{ Q } ) $ be an optimal coupling in Definition \ref{def:wasserstein-distance} and define $ \gamma = [ ( \bm{ \xi }, \bm{ \eta } ) \mapsto ( \bm{ \xi }, ( \bm{ \eta } - \bm{ \xi } ) / h ) ]_{ \# } \gamma^{ * } \in \Gamma_{ h } ( \mathbb{ P } ) $. Since $ \gamma^{ * } $ is optimal, $ d_{ r } ( \mathbb{ P }, \mathbb{ Q } ) = h \| \bm{ v } \|_{ L^{ r } ( \gamma ) } $ and $ \phi_{ h } ( d_{ r } ( \mathbb{ P }, \mathbb{ Q } ) ) = h \phi ( \| \bm{ v } \|_{ L^{ r } ( \gamma ) } ) $. Hence
	\begin{equation*}
		\begin{aligned}
			& \dfrac{ 1 }{ h } \bigg\{ \int_{ \Xi } Z ( \bm{ x }^{ 0 } + h \bm{ u }, \bm{ \eta } ) \mathbb{ Q } ( \text{d} \bm{ \eta } ) - \int_{ \Xi } Z ( \bm{ x }^{ 0 }, \bm{ \xi } ) \mathbb{ P } ( \text{d} \bm{ \xi } ) - \phi_{ h } ( d_{ r } ( \mathbb{ P }, \mathbb{ Q } ) ) \bigg\} \\
			\leqslant \ & \sup_{ \gamma \in \Gamma_{ h } ( \mathbb{ P } ) } \bigg\{ \int_{ \Xi \times \mathcal{ H } } \dfrac{ Z ( \bm{ x }^{ 0 } + h \bm{ u }, \bm{ \xi } + h \bm{ v } ) - Z ( \bm{ x }^{ 0 }, \bm{ \xi } ) }{ h } \gamma ( \text{d} \bm{ \xi }, \text{d} \bm{ v } ) - \phi ( \| \bm{ v } \|_{ L^{ r } ( \gamma ) } ) \bigg\}.
		\end{aligned}
	\end{equation*}
	Taking the supremum over $ \mathbb{ Q } \in \mathcal{ P }_{ r } ( \Xi ) $ and using \eqref{eq:scaled-difference} proves ($ \leqslant $).
\end{proof}

To analyze the representation in Lemma \ref{lem:scaled-coupling}, we next show that the supremum in \eqref{eq:model} can be restricted to distributions within Wasserstein distance of order $ h $ from $ \mathbb{ P } $.

\begin{lemma}\label{lem:localize}
	Under Assumptions \ref{ass:base}, \ref{ass:penalty}, for any fixed $ 1 < r \leqslant \infty $, $ \bm{ x }^{ 0 } \in \mathbb{ R }^{ n_{ x } } $ and $ 0 \leqslant M_{ \bm{ u } } < \infty $, there exists $ a_{ 1 } < \infty $ such that, for all $ 0 < h \leqslant 1 $ and $ \| \bm{ u } \|_{ 2 } \leqslant M_{ \bm{ u } } $, the supremum in $ I ( h ) Z ( \bm{ x }^{ 0 } + h \bm{ u }, \cdot ) $ may be restricted to $ \mathbb{ Q } \in \mathcal{ P }_{ r } ( \Xi ) $ with $ d_{ r } ( \mathbb{ P }, \mathbb{ Q } ) \leqslant a_{ 1 } h $.
\end{lemma}

\begin{proof}
	Fix $ 0 < h \leqslant 1 $ and $ \| \bm{ u } \|_{ 2 } \leqslant M_{ \bm{ u } } $. To exclude distributions with large transportation distances, we compare the objective values in \eqref{eq:model} at $ \mathbb{ Q } $ and $ \mathbb{ P } $. Fix $ \mathbb{ Q } \in \mathcal{ P }_{ r } ( \Xi ) $, and let $ \gamma^{ * } \in \Gamma ( \mathbb{ P }, \mathbb{ Q } ) $ be an optimal coupling in Definition \ref{def:wasserstein-distance}. By \eqref{eq:scenario-lipschitz} and Lyapunov's inequality,
	\begin{equation*}
		\begin{aligned}
			& \bigg[ \int_{ \Xi } Z ( \bm{ x }^{ 0 } + h \bm{ u }, \bm{ \eta } ) \mathbb{ Q } ( \text{d} \bm{ \eta } ) - \phi_{ h } ( d_{ r } ( \mathbb{ P }, \mathbb{ Q } ) ) \bigg] - \bigg[ \int_{ \Xi } Z ( \bm{ x }^{ 0 } + h \bm{ u }, \bm{ \xi } ) \mathbb{ P } ( \text{d} \bm{ \xi } ) - \phi_{ h } ( d_{ r } ( \mathbb{ P }, \mathbb{ P } ) ) \bigg] \\
			= \ & \int_{ \Xi^{ 2 } } [ Z ( \bm{ x }^{ 0 } + h \bm{ u }, \bm{ \eta } ) - Z ( \bm{ x }^{ 0 } + h \bm{ u }, \bm{ \xi } ) ] \gamma^{ * } ( \text{d} \bm{ \xi }, \text{d} \bm{ \eta } ) - \phi_{ h } ( d_{ r } ( \mathbb{ P }, \mathbb{ Q } ) ) \leqslant L d_{ r } ( \mathbb{ P }, \mathbb{ Q } ) - h \phi \bigg( \dfrac{ d_{ r } ( \mathbb{ P }, \mathbb{ Q } ) }{ h } \bigg).
		\end{aligned}
	\end{equation*}
	Assumption \ref{ass:penalty} yields $ a_{ 1 } > 0 $ such that $ \phi ( a ) > L a $ for all $ a > a_{ 1 } $. Taking $ a = d_{ r } ( \mathbb{ P }, \mathbb{ Q } ) / h > a_{ 1 } $ shows that the difference on the left is strictly negative. For $ \mathbb{ Q } = \mathbb{ P } $, we have $ d_{ r } ( \mathbb{ P }, \mathbb{ P } ) = 0 $ and $ \phi_{ h } ( 0 ) = 0 $. Hence the result follows.
\end{proof}

To analyze the localized transportation perturbations as $ h \downarrow 0 $, note that $ \bm{ \xi } + h \bm{ v } \in \Xi \Leftrightarrow \bm{ v } \in ( \Xi - \bm{ \xi } ) / h $ in \eqref{eq:scaled-couplings}. The tangent cone $ \mathcal{ T }_{ \Xi } ( \bm{ \xi } ) $ describes the limiting feasible directions of $ ( \Xi - \bm{ \xi } ) / h $ as $ h \downarrow 0 $. For fixed $ h > 0 $, $ \bm{ \xi } + h \bm{ v } \in \Xi \Rightarrow \bm{ v } \in \mathcal{T}_{ \Xi } ( \bm{ \xi } ) $, but $ \bm{ v } \in \mathcal{T}_{ \Xi } ( \bm{ \xi } ) \nRightarrow \bm{ \xi } + h \bm{ v } \in \Xi $. To use tangent directions in a lower bound for the difference quotient in Lemma \ref{lem:scaled-coupling}, we construct feasible approximations in the following lemma without increasing the transport norm.

\begin{lemma}\label{lem:recovery}
	For each $ h > 0 $, there exists a Borel measurable mapping $ \bm{ v }^{ h } : \mathcal{ H }^2 \to \mathcal{ H } $ such that, for every $ \bm{ \xi } \in \Xi $ and $ \bm{ v } \in \mathcal{T}_{ \Xi } ( \bm{ \xi } ) $:
	\begin{enumerate}
		\item [\textbf{(i)}] $ \bm{ \xi } + h \bm{ v }^{ h } ( \bm{ \xi }, \bm{ v } ) \in \Xi $.
		\item [\textbf{(ii)}] $ \| \bm{ v }^{ h } ( \bm{ \xi }, \bm{ v } ) \| \leqslant \| \bm{ v } \| $.
		\item [\textbf{(iii)}] $ \| \bm{ v }^{ h } ( \bm{ \xi }, \bm{ v } ) - \bm{ v } \| \to 0 $ $ ( h \downarrow 0 ) $.
	\end{enumerate}
\end{lemma}

\begin{proof}
	Since $ \Xi $ is nonempty, closed, and convex, the Hilbert projection $ \operatorname{proj}_{ \Xi } : \mathcal{ H } \to \Xi $ is unique and continuous, with $ \{ \operatorname{proj}_{ \Xi } ( \bm{ \xi } ) \} = \operatorname*{argmin}_{ \bm{ \eta } \in \Xi } | \bm{ \xi } - \bm{ \eta } |_{ \mathcal{ H } } $ for every $ \bm{ \xi } \in \mathcal{ H } $. For each $ h > 0 $, define
	\begin{equation*}
		\tilde{ \bm{ v } }^{ h } ( \bm{ \xi }, \bm{ v } ) = \dfrac{ \operatorname{proj}_{ \Xi } ( \bm{ \xi } + h \bm{ v } ) - \bm{ \xi } }{ h }, \ \bm{ v }^{ h } ( \bm{ \xi }, \bm{ v } ) =
		\begin{cases}
			\alpha_{ h } ( \bm{ \xi }, \bm{ v } ) \tilde{ \bm{ v } }^{ h } ( \bm{ \xi }, \bm{ v } ), & \tilde{ \bm{ v } }^{ h } ( \bm{ \xi }, \bm{ v } ) \neq \bm{ 0 }, \\
			\bm{ 0 }, & \tilde{ \bm{ v } }^{ h } ( \bm{ \xi }, \bm{ v } ) = \bm{ 0 },
		\end{cases}
	\end{equation*}
	where $ \alpha_{ h } ( \bm{ \xi }, \bm{ v } ) = \min \{ 1, \| \bm{ v } \| / \| \tilde{ \bm{ v } }^{ h } ( \bm{ \xi }, \bm{ v } ) \| \} \in [ 0, 1 ] $. Since $ \operatorname{proj}_{ \Xi } $ and $ \| \cdot \| $ are continuous, $ ( \bm{ \xi }, \bm{ v } ) \mapsto \tilde{ \bm{ v } }^{ h } ( \bm{ \xi }, \bm{ v } ) $ is continuous. Moreover, $ \{ ( \bm{ \xi }, \bm{ v } ) : \tilde{ \bm{ v } }^{ h } ( \bm{ \xi }, \bm{ v } ) = \bm{ 0 } \} $ is closed. Hence $ ( \bm{ \xi }, \bm{ v } ) \mapsto \bm{ v }^{ h } ( \bm{ \xi }, \bm{ v } ) $ is Borel measurable.

	(i) By the definition of the projection, $ \bm{ \xi } + h \tilde{ \bm{ v } }^{ h } ( \bm{ \xi }, \bm{ v } ) = \operatorname{proj}_{ \Xi } ( \bm{ \xi } + h \bm{ v } ) \in \Xi $. If $ \tilde{ \bm{ v } }^{ h } ( \bm{ \xi }, \bm{ v } ) = \bm{ 0 } $, then $ \bm{ v }^{ h } ( \bm{ \xi }, \bm{ v } ) = \bm{ 0 } $, and hence $ \bm{ \xi } + h \bm{ v }^{ h } ( \bm{ \xi }, \bm{ v } ) = \bm{ \xi } \in \Xi $. If $ \tilde{ \bm{ v } }^{ h } ( \bm{ \xi }, \bm{ v } ) \neq \bm{ 0 } $, then $ \bm{ \xi } + h \bm{ v }^{ h } ( \bm{ \xi }, \bm{ v } ) = \bm{ \xi } + h \alpha_{ h } ( \bm{ \xi }, \bm{ v } ) \tilde{ \bm{ v } }^{ h } ( \bm{ \xi }, \bm{ v } ) = ( 1 - \alpha_{ h } ( \bm{ \xi }, \bm{ v } ) ) \bm{ \xi } + \alpha_{ h } ( \bm{ \xi }, \bm{ v } ) ( \bm{ \xi } + h \tilde{ \bm{ v } }^{ h } ( \bm{ \xi }, \bm{ v } ) ) \in \Xi $ since $ \Xi $ is convex.

	(ii) If $ \tilde{ \bm{ v } }^{ h } ( \bm{ \xi }, \bm{ v } ) = \bm{ 0 } $, the claim is immediate. If $ \tilde{ \bm{ v } }^{ h } ( \bm{ \xi }, \bm{ v } ) \neq \bm{ 0 } $, then $ \| \bm{ v }^{ h } ( \bm{ \xi }, \bm{ v } ) \| = \| \alpha_{ h } ( \bm{ \xi }, \bm{ v } ) \tilde{ \bm{ v } }^{ h } ( \bm{ \xi }, \bm{ v } ) \| = \alpha_{ h } ( \bm{ \xi }, \bm{ v } ) \| \tilde{ \bm{ v } }^{ h } ( \bm{ \xi }, \bm{ v } ) \| = \min \{ \| \tilde{ \bm{ v } }^{ h } ( \bm{ \xi }, \bm{ v } ) \|, \| \bm{ v } \| \} \leqslant \| \bm{ v } \| $.

	(iii) For $ \bm{ v } \in \mathcal{ T }_{ \Xi } ( \bm{ \xi } ) $ and $ \varepsilon > 0 $, there exist $ \bm{ \eta } \in \Xi $ and $ t > 0 $ such that $ | \tilde{ \bm{ v } }^{ h } ( \bm{ \xi }, \bm{ v } ) - \bm{ v } |_{ \mathcal{ H } } = \operatorname{dist}_{ \mathcal{ H } } ( \bm{ \xi } + h \bm{ v }, \Xi ) / h \leqslant | \bm{ v } - ( \bm{ \eta } - \bm{ \xi } ) / t |_{ \mathcal{ H } } < \varepsilon $ for all $ 0 < h \leqslant t $. The first inequality follows from convexity and the minimum--distance property of the Hilbert projection, and the last from the definition of the tangent cone. Thus, $ | \tilde{ \bm{ v } }^{ h } ( \bm{ \xi }, \bm{ v } ) - \bm{ v } |_{ \mathcal{ H } } \to 0 $ as $ h \downarrow 0 $. Norm equivalence gives $ \| \tilde{ \bm{ v } }^{ h } ( \bm{ \xi }, \bm{ v } ) - \bm{ v } \| \to 0 $. Hence $ \| \bm{ v }^{ h } ( \bm{ \xi }, \bm{ v } ) - \bm{ v } \| \leqslant \| \bm{ v }^{ h } ( \bm{ \xi }, \bm{ v } ) - \tilde{ \bm{ v } }^{ h } ( \bm{ \xi }, \bm{ v } ) \| + \| \tilde{ \bm{ v } }^{ h } ( \bm{ \xi }, \bm{ v } ) - \bm{ v } \| = \max \{ 0, \| \tilde{ \bm{ v } }^{ h } ( \bm{ \xi }, \bm{ v } ) \| - \| \bm{ v } \| \} + \| \tilde{ \bm{ v } }^{ h } ( \bm{ \xi }, \bm{ v } ) - \bm{ v } \| \leqslant 2 \| \tilde{ \bm{ v } }^{ h } ( \bm{ \xi }, \bm{ v } ) - \bm{ v } \| \to 0 $.
\end{proof}

\begin{remark}
	Under $ \mathbb{ P } ( \operatorname{bd} \Xi ) = 0 $, Bartl et al. \cite{Bartl2021} use truncation in their supplement \cite[Section 7.2]{Bartl2021Appendix} to construct feasible approximations that recover the original directions $ \mathbb{ P } $--a.s., as do Fiechtner and Blanchet \cite[Appendix B.1]{FiechtnerBlanchet2026}. In contrast, without this condition, Lemma \ref{lem:recovery} provides the stronger pointwise guarantee of Borel measurable feasible approximations converging to every $ \bm{ v } \in \mathcal{T}_{ \Xi } ( \bm{ \xi } ) $ at every $ \bm{ \xi } \in \Xi $, including boundary points, without increasing the transport norm. When $ \mathbb{ P } ( \operatorname{bd} \Xi ) > 0 $, tangent directions $ \bm{ v } \in \mathcal{T}_{ \Xi } ( \bm{ \xi } ) $ at $ \bm{ \xi } \in \operatorname{bd} \Xi $ may affect the first--order sensitivity. If $ \Xi = \mathcal{ H } $, $ \bm{ v }^{ h } = \bm{ v } $, so no correction is needed to keep the perturbed scenario in $ \mathcal{ H } $, as in the full--space setting of Nendel and Sgarabottolo \cite[Section 2.1]{NendelSgarabottolo2026}.
\end{remark}

The set $ \{ ( \bm{ \xi }, \bm{ v } ) \in \Xi \times \mathcal{ H } : \bm{ v } \in \mathcal{T}_{ \Xi } ( \bm{ \xi } ) \} $ is Borel since $ \Xi $ is closed and convex. Define
\begin{equation}\label{eq:coupling-directions}
	\Gamma_{ \mathcal{T}_{ \Xi } } ( \mathbb{ P } ) = \{ \gamma \in \mathcal{ P }_{ r } ( \Xi \times \mathcal{ H } ) : \gamma_{ 1 } = \mathbb{ P }, \ \gamma ( \{ ( \bm{ \xi }, \bm{ v } ) : \bm{ v } \in \mathcal{T}_{ \Xi } ( \bm{ \xi } ) \} ) = 1 \}.
\end{equation}
By \eqref{eq:scaled-couplings} and \eqref{eq:coupling-directions}, $ \bm{ \xi } + h \bm{ v } \in \Xi $ implies $ \bm{ v } \in ( \Xi - \bm{ \xi } ) / h \subseteq \mathcal{T}_{ \Xi } ( \bm{ \xi } ) $ and then $ \Gamma_{ h } ( \mathbb{ P } ) \subseteq \Gamma_{ \mathcal{T}_{ \Xi } } ( \mathbb{ P } ) $.

Fix any $ \bm{ x } \in \mathbb{ R }^{ n_{ x } } $. By \eqref{eq:recourse}, $ ( \bm{ \xi }, \bm{ u }, \bm{ v } ) \mapsto [ Z ( \bm{ x } + h \bm{ u }, \bm{ \xi } + h \bm{ v } ) - Z ( \bm{ x }, \bm{ \xi } ) ] / h $ is continuous for every $ h > 0 $. By Theorem \ref{thm:recourse-derivative} (i), its pointwise limit as $ h \downarrow 0 $ along a sequence equals $ Z' ( \bm{ x }, \bm{ \xi }; \bm{ u }, \bm{ v } ) $, which is therefore jointly Borel measurable. For any $ \bm{ u } \in \mathbb{ R }^{ n_{ x } } $, by \eqref{eq:joint-lipschitz} and $ \mathbb{ P } \in \mathcal{ P }_{ r } ( \Xi ) $, the integrand below is integrable. Define
\begin{equation}\label{eq:directional-objective}
	\Phi ( \bm{ x }; \bm{ u } ) = \sup_{ \gamma \in \Gamma_{ \mathcal{T}_{ \Xi } } ( \mathbb{ P } ) } \bigg\{ \int_{ \Xi \times \mathcal{ H } } Z' ( \bm{ x }, \bm{ \xi }; \bm{ u }, \bm{ v } ) \gamma ( \text{d} \bm{ \xi }, \text{d} \bm{ v } ) - \phi ( \| \bm{ v } \|_{ L^{ r } ( \gamma ) } ) \bigg\}.
\end{equation}
Assumption \ref{ass:penalty} and \eqref{eq:joint-lipschitz} imply that $ \Phi ( \bm{ x }; \bm{ u } ) $ in \eqref{eq:directional-objective} is finite. Moreover, $ \Phi ( \bm{ x }; \cdot ) $ is convex and Lipschitz in $ \bm{ u } $. Indeed, for any $ \bm{ u }^{ 1 } $, $ \bm{ u }^{ 2 } \in \mathbb{ R }^{ n_{ x } } $,
\begin{equation}\label{eq:directional-objective-lipschitz}
	| \Phi ( \bm{ x }; \bm{ u }^{ 1 } ) - \Phi ( \bm{ x }; \bm{ u }^{ 2 } ) | \overset{\eqref{eq:joint-lipschitz}}{\leqslant} L \| \bm{ u }^{ 1 } - \bm{ u }^{ 2 } \|_{ 2 }.
\end{equation}

As in the localization of $ I ( h ) Z ( \bm{ x }^{ 0 } + h \bm{ u }, \cdot ) $ in Lemma \ref{lem:localize}, the supremum defining $ \Phi ( \bm{ x }^{ 0 }; \bm{ u } ) $ in \eqref{eq:directional-objective} can also be restricted without changing its value.

\begin{lemma}\label{lem:directional-objective-localization}
	Under Assumptions \ref{ass:base} and \ref{ass:penalty}, fix $ 1 < r \leqslant \infty $ and $ \bm{ x }^{ 0 } \in \mathbb{ R }^{ n_{ x } } $. There exists $ a_{ 2 } > 0 $ such that, for every $ \bm{ u } \in \mathbb{ R }^{ n_{ x } } $, the supremum in \eqref{eq:directional-objective} can be restricted to $ \| \bm{ v } \|_{ L^{ r } ( \gamma ) } \leqslant a_{ 2 } $.
\end{lemma}

\begin{proof}
	Fix $ \bm{ x }^{ 0 } \in \mathbb{ R }^{ n_{ x } } $. For any $ \bm{ u } \in \mathbb{ R }^{ n_{ x } } $, \eqref{eq:joint-lipschitz} gives
	\begin{equation}\label{eq:lemma4}
		Z' ( \bm{ x }^{ 0 }, \bm{ \xi }; \bm{ u }, \bm{ v } ) \leqslant Z' ( \bm{ x }^{ 0 }, \bm{ \xi }; \bm{ u }, \bm{ 0 } ) + L \| \bm{ v } \|.
	\end{equation}
	Assumption \ref{ass:penalty} yields $ 0 < a_{ 2 } < \infty $ such that $ \phi ( a ) > L a $ for all $ a > a_{ 2 } $. Taking $ a = \| \bm{ v } \|_{ L^{ r } ( \gamma ) } > a_{ 2 } $ shows that $ \phi ( \| \bm{ v } \|_{ L^{ r } ( \gamma ) } ) > L \| \bm{ v } \|_{ L^{ r } ( \gamma ) } $. Therefore, for any $ \gamma \in \Gamma_{ \mathcal{T}_{ \Xi } } ( \mathbb{ P } ) $ with $ \| \bm{ v } \|_{ L^{ r } ( \gamma ) } > a_{ 2 } $, using $ \gamma_{ 1 } = \mathbb{ P } $ and Lyapunov's inequality, we obtain
	\begin{equation*}
		\begin{aligned}
			& \int_{ \Xi \times \mathcal{ H } } Z' ( \bm{ x }^{ 0 }, \bm{ \xi }; \bm{ u }, \bm{ v } ) \gamma ( \text{d} \bm{ \xi }, \text{d} \bm{ v } ) - \phi ( \| \bm{ v } \|_{ L^{ r } ( \gamma ) } ) \\
			\leqslant \ & \int_{ \Xi } Z' ( \bm{ x }^{ 0 }, \bm{ \xi }; \bm{ u }, \bm{ 0 } ) \mathbb{ P } ( \text{d} \bm{ \xi } ) + L \| \bm{ v } \|_{ L^{ r } ( \gamma ) } - \phi ( \| \bm{ v } \|_{ L^{ r } ( \gamma ) } ) < \int_{ \Xi } Z' ( \bm{ x }^{ 0 }, \bm{ \xi }; \bm{ u }, \bm{ 0 } ) \mathbb{ P } ( \text{d} \bm{ \xi } ).
		\end{aligned}
	\end{equation*}
	The last integral is the objective value in \eqref{eq:directional-objective} at $ \gamma = [ \bm{ \xi } \mapsto ( \bm{ \xi }, \bm{ 0 } ) ]_{ \# } \mathbb{ P } $, since $ \| \bm{ v } \|_{ L^{ r } ( \gamma ) } = 0 \leqslant a_{ 2 } $ and $ \phi ( 0 ) = 0 $. Therefore, for every $ \bm{ u } \in \mathbb{ R }^{ n_{ x } } $, the supremum in \eqref{eq:directional-objective} can be restricted to $ \| \bm{ v } \|_{ L^{ r } ( \gamma ) } \leqslant a_{ 2 } $.
\end{proof}

\begin{remark}\label{rem:measurable-maximum}
	For subsequent applications of the measurable maximum theorem \cite[Theorem 18.19]{aliprantis2006infinite}, we verify its conditions here once. Fix $ a \geqslant 0 $.

	(i) Nonemptiness and weak compactness. The multifunction $ \bm{ \xi } \mapsto \mathcal{ T }_{ \Xi } ( \bm{ \xi } ) \cap \{ \bm{ v } : \| \bm{ v } \| \leqslant a \} $ has nonempty values since they contain $ \bm{ 0 } $. These values are weakly compact because they are closed, convex, and bounded, and $ \mathcal{ H } $ is reflexive.

	(ii) Measurability of the multifunction. Radially truncating to radius $ a $ the positive integer multiples of the displacements from $ \bm{ \xi } $ to a countable dense subset of $ \Xi $ yields a countable family of continuous feasible selections that is norm--dense in every value. Hence, the multifunction is measurable.

	(iii) Measurability and weak continuity of the objectives. The objective functions used below, $ \bm{ \pi }^{ \top } T ( \bm{ x } ) \bm{ v } $ and $ Z' ( \bm{ x }, \bm{ \xi }; \bm{ u }, \bm{ v } ) $, are Borel measurable in $ \bm{ \xi } $ and weakly continuous in $ \bm{ v } $.

	Therefore, for both objectives, the measurable maximum theorem yields Borel measurable maximum values and Borel measurable maximizers over these sets.
\end{remark}

Since $ \bm{ x }^{ h } \to \bm{ x }^{ 0 } $ alone does not ensure boundedness of $ \bm{ u }^{ h } $, we derive a lower bound valid for every $ \bm{ u } \in \mathbb{ R }^{ n_{ x } } $.
\begin{lemma}\label{lem:unbounded-direction-lower}
	Under Assumptions \ref{ass:base}, \ref{ass:penalty}, fix $ 1 < r \leqslant \infty $ and $ \bm{ x }^{ 0 } \in \mathbb{ R }^{ n_{ x } } $. There exists $ L > 0 $ such that, for every $ \varepsilon > 0 $, some $ h_{ \varepsilon } > 0 $ satisfies
	\begin{equation*}
		\dfrac{ I ( h ) Z ( \bm{ x }^{ 0 } + h \bm{ u }, \cdot ) - I ( 0 ) Z ( \bm{ x }^{ 0 }, \cdot ) }{ h } \geqslant \Phi ( \bm{x}^0; \bm{ u } ) - \varepsilon - L h \| \bm{ u } \|_{ 2 },
	\end{equation*}
	for all $ 0 < h < h_{ \varepsilon } $ and $ \bm{ u } \in \mathbb{ R }^{ n_{ x } } $.
\end{lemma}

\begin{proof}
	By Lemma \ref{lem:directional-objective-localization}, the supremum in \eqref{eq:directional-objective} can be restricted to $ \| \bm{ v } \|_{ L^{ r } ( \gamma ) } \leqslant a_{ 2 } $ independent of $ \bm{ u } $.

	Fix $ \bm{ \xi } \in \Xi $. For $ s > 0 $, define
	\begin{equation*}
		D_{ 0 } ( \bm{ \xi } ) := \mathcal{ T }_{ \Xi } ( \bm{ \xi } ) \cap \{ \tilde{ \bm{ v } } : \| \tilde{ \bm{ v } } \| \leqslant 1 \}, \quad D_{ s } ( \bm{ \xi } ) := \{ \tilde{ \bm{ v } } : \| \tilde{ \bm{ v } } \| \leqslant 1,\ \bm{ \xi } + s \tilde{ \bm{ v } } \in \Xi \}.
	\end{equation*}
	These sets are nonempty since they contain $ \bm{ 0 } $, and weakly compact as closed, convex, and bounded subsets of the reflexive space $ \mathcal{ H } $.

	For any $ 0 < s' < s $, convexity of $ \Xi $ gives $ D_{ s } ( \bm{ \xi } ) \subseteq D_{ s' } ( \bm{ \xi } ) \subseteq D_{ 0 } ( \bm{ \xi } ) $, so $ \max_{ \tilde{ \bm{ v } } \in D_{ s } ( \bm{ \xi } ) } \bm{ \pi }^{ \top } T ( \bm{ x }^{ 0 } ) \tilde{ \bm{ v } } \leqslant \max_{ \tilde{ \bm{ v } } \in D_{ 0 } ( \bm{ \xi } ) } \bm{ \pi }^{ \top } T ( \bm{ x }^{ 0 } ) \tilde{ \bm{ v } } $.

	Conversely, for any $ \bm{ \pi } \in \Pi $, take $ \tilde{ \bm{ v } }^{ * } \in \operatorname*{argmax}_{ \tilde{ \bm{ v } } \in D_{ 0 } ( \bm{ \xi } ) } \bm{ \pi }^{ \top } T ( \bm{ x }^{ 0 } ) \tilde{ \bm{ v } } $. By Lemma \ref{lem:recovery}, $ \bm{ v }^{ s } ( \bm{ \xi }, \tilde{ \bm{ v } }^{ * } ) \in D_{ s } ( \bm{ \xi } ) $ and $ \bm{ v }^{ s } ( \bm{ \xi }, \tilde{ \bm{ v } }^{ * } ) \to \tilde{ \bm{ v } }^{ * } $ as $ s \downarrow 0 $. Thus, $ \max_{ \tilde{ \bm{ v } } \in D_{ s } ( \bm{ \xi } ) } \bm{ \pi }^{ \top } T ( \bm{ x }^{ 0 } ) \tilde{ \bm{ v } } \geqslant \bm{ \pi }^{ \top } T ( \bm{ x }^{ 0 } ) \bm{ v }^{ s } ( \bm{ \xi }, \tilde{ \bm{ v } }^{ * } ) \to \bm{ \pi }^{ \top } T ( \bm{ x }^{ 0 } ) \tilde{ \bm{ v } }^{ * } = \max_{ \tilde{ \bm{ v } } \in D_{ 0 } ( \bm{ \xi } ) } \bm{ \pi }^{ \top } T ( \bm{ x }^{ 0 } ) \tilde{ \bm{ v } } $.

	The two inequalities give pointwise convergence, and Dini's theorem yields
	\begin{equation*}
		\lim_{ s \downarrow 0 } \max_{ \bm{ \pi } \in \Pi } \bigg\{ \max_{ \tilde{ \bm{ v } } \in D_{ 0 } ( \bm{ \xi } ) } \bm{ \pi }^{ \top } T ( \bm{ x }^{ 0 } ) \tilde{ \bm{ v } } - \max_{ \tilde{ \bm{ v } } \in D_{ s } ( \bm{ \xi } ) } \bm{ \pi }^{ \top } T ( \bm{ x }^{ 0 } ) \tilde{ \bm{ v } } \bigg\} = 0.
	\end{equation*}
	By Remark \ref{rem:measurable-maximum} (ii), the analogous construction for $ D_{ s } ( \bm{ \xi } ) $, and continuity in $ \bm{ \pi } $, the integrand is measurable. It is nonnegative and uniformly bounded by $ L $, so dominated convergence gives
	\begin{equation*}
		\lim_{ s \downarrow 0 } \int_{ \Xi } \max_{ \bm{ \pi } \in \Pi } \bigg\{ \max_{ \tilde{ \bm{ v } } \in D_{ 0 } ( \bm{ \xi } ) } \bm{ \pi }^{ \top } T ( \bm{ x }^{ 0 } ) \tilde{ \bm{ v } } - \max_{ \tilde{ \bm{ v } } \in D_{ s } ( \bm{ \xi } ) } \bm{ \pi }^{ \top } T ( \bm{ x }^{ 0 } ) \tilde{ \bm{ v } } \bigg\} \mathbb{ P } ( \text{d} \bm{ \xi } ) = 0.
	\end{equation*}

	Fix $ h > 0 $ and $ \bm{ u } \in \mathbb{ R }^{ n_{ x } } $. As in Remark \ref{rem:measurable-maximum}, the multifunction $ ( \bm{ \xi }, \bm{ v } ) \mapsto \{ \tilde{ \bm{ v } } : \| \tilde{ \bm{ v } } \| \leqslant \| \bm{ v } \|,\ \bm{ \xi } + h \tilde{ \bm{ v } } \in \Xi \} $ has nonempty weakly compact values and is measurable by radial truncation. By applying the measurable maximum theorem on bounded regions and pasting the selections, we obtain a Borel measurable selection $ \hat{ \bm{ v } }_{ h } = \hat{ \bm{ v } }_{ h } ( \bm{ \xi }, \bm{ v }; \bm{ u } ) $ satisfying
	\begin{equation*}
		\hat{ \bm{ v } }_{ h } \in \operatorname*{argmax}_{ \substack{ \| \tilde{ \bm{ v } } \| \leqslant \| \bm{ v } \| \\ \bm{ \xi } + h \tilde{ \bm{ v } } \in \Xi } } Z' ( \bm{ x }^{ 0 }, \bm{ \xi }; \bm{ u }, \tilde{ \bm{ v } } ).
	\end{equation*}

	Fix $ M_{ \bm{ v } } > 0 $. Let $ \bm{ v } \in \mathcal{ T }_{ \Xi } ( \bm{ \xi } ) $ satisfy $ 0 < \| \bm{ v } \| \leqslant M_{ \bm{ v } } $. Since $ \bm{ v } / \| \bm{ v } \| \in D_{ 0 } ( \bm{ \xi } ) $, for every $ \bm{ \pi } \in \Pi ( \bm{ x }^{ 0 }, \bm{ \xi } ) $ we have $ \bm{ \pi }^{ \top } T ( \bm{ x }^{ 0 } ) \bm{ v } = \| \bm{ v } \| \bm{ \pi }^{ \top } T ( \bm{ x }^{ 0 } ) ( \bm{ v } / \| \bm{ v } \| ) \leqslant \| \bm{ v } \| \max_{ \tilde{ \bm{ v } } \in D_{ 0 } ( \bm{ \xi } ) } \bm{ \pi }^{ \top } T ( \bm{ x }^{ 0 } ) \tilde{ \bm{ v } } $. Thus, Theorem \ref{thm:recourse-derivative} (i) gives
	\begin{equation*}
		Z' ( \bm{ x }^{ 0 }, \bm{ \xi }; \bm{ u }, \bm{ v } ) \leqslant \max_{ \bm{ \pi } \in \Pi ( \bm{ x }^{ 0 }, \bm{ \xi } ) } \bigg\{ \bm{ \pi }^{ \top } [ R' ( \bm{ x }^{ 0 } ) \bm{ u } + T' ( \bm{ x }^{ 0 } ) [ \bm{ u } ] \bm{ \xi } ] + \| \bm{ v } \| \max_{ \tilde{ \bm{ v } } \in D_{ 0 } ( \bm{ \xi } ) } \bm{ \pi }^{ \top } T ( \bm{ x }^{ 0 } ) \tilde{ \bm{ v } } \bigg\}.
	\end{equation*}
	Since $ \{ \tilde{ \bm{ v } } : \| \tilde{ \bm{ v } } \| \leqslant \| \bm{ v } \|,\ \bm{ \xi } + h \tilde{ \bm{ v } } \in \Xi \} = \| \bm{ v } \| D_{ h \| \bm{ v } \| } ( \bm{ \xi } ) $, the choice of $ \hat{ \bm{ v } }_{ h } $ and the same formula give
	\begin{equation*}
		Z' ( \bm{ x }^{ 0 }, \bm{ \xi }; \bm{ u }, \hat{ \bm{ v } }_{ h } ) = \max_{ \bm{ \pi } \in \Pi ( \bm{ x }^{ 0 }, \bm{ \xi } ) } \bigg\{ \bm{ \pi }^{ \top } [ R' ( \bm{ x }^{ 0 } ) \bm{ u } + T' ( \bm{ x }^{ 0 } ) [ \bm{ u } ] \bm{ \xi } ] + \| \bm{ v } \| \max_{ \tilde{ \bm{ v } } \in D_{ h \| \bm{ v } \| } ( \bm{ \xi } ) } \bm{ \pi }^{ \top } T ( \bm{ x }^{ 0 } ) \tilde{ \bm{ v } } \bigg\}.
	\end{equation*}
	Bounding the difference of the two maxima and combining $ D_{ h M_{ \bm{ v } } } ( \bm{ \xi } ) \subseteq D_{ h \| \bm{ v } \| } ( \bm{ \xi } ) \subseteq D_{ 0 } ( \bm{ \xi } ) $ yields
	\begin{equation*}
		Z' ( \bm{ x }^{ 0 }, \bm{ \xi }; \bm{ u }, \bm{ v } ) - Z' ( \bm{ x }^{ 0 }, \bm{ \xi }; \bm{ u }, \hat{ \bm{ v } }_{ h } ) \leqslant M_{ \bm{ v } } \max_{ \bm{ \pi } \in \Pi } \bigg\{ \max_{ \tilde{ \bm{ v } } \in D_{ 0 } ( \bm{ \xi } ) } \bm{ \pi }^{ \top } T ( \bm{ x }^{ 0 } ) \tilde{ \bm{ v } } - \max_{ \tilde{ \bm{ v } } \in D_{ h M_{ \bm{ v } } } ( \bm{ \xi } ) } \bm{ \pi }^{ \top } T ( \bm{ x }^{ 0 } ) \tilde{ \bm{ v } } \bigg\}.
	\end{equation*}
	The same bound holds for $ \bm{ v } = \bm{ 0 } $, since $ \hat{ \bm{ v } }_{ h } = \bm{ 0 } $.

	For $ \| \bm{ v } \| > M_{ \bm{ v } } $, the optimality of $ \hat{ \bm{ v } }_{ h } $ and the feasibility of $ \bm{ 0 } $ give
	\begin{equation*}
		Z' ( \bm{ x }^{ 0 }, \bm{ \xi }; \bm{ u }, \bm{ v } ) - Z' ( \bm{ x }^{ 0 }, \bm{ \xi }; \bm{ u }, \hat{ \bm{ v } }_{ h } ) \leqslant Z' ( \bm{ x }^{ 0 }, \bm{ \xi }; \bm{ u }, \bm{ v } ) - Z' ( \bm{ x }^{ 0 }, \bm{ \xi }; \bm{ u }, \bm{ 0 } ) \overset{\eqref{eq:joint-lipschitz}}{\leqslant} L \| \bm{ v } \|.
	\end{equation*}
	For $ 1 < r < \infty $, any $ a > 0 $ and $ \gamma \in \mathcal{ P }_{ r } ( \Xi \times \mathcal{ H } ) $ with $ \| \bm{ v } \|_{ L^{ r } ( \gamma ) } \leqslant a $, $ \| \bm{ v } \| = \| \bm{ v } \|^{ 1 - r } \cdot \| \bm{ v } \|^{ r } \leqslant M_{ \bm{ v } }^{ 1 - r } \cdot \| \bm{ v } \|^{ r } $ on $ \{ \| \bm{ v } \| > M_{ \bm{ v } } \} $ gives
	\begin{equation}\label{eq:tail-bound}
		\int_{ \| \bm{ v } \| > M_{ \bm{ v } } } \| \bm{ v } \| \gamma ( \text{d} \bm{ \xi }, \text{d} \bm{ v } ) \leqslant M_{ \bm{ v } }^{ 1 - r } \int_{ \Xi \times \mathcal{ H } } \| \bm{ v } \|^{ r } \gamma ( \text{d} \bm{ \xi }, \text{d} \bm{ v } ) \leqslant a^{ r } M_{ \bm{ v } }^{ 1 - r } \xrightarrow{ M_{ \bm{ v } } \to \infty } 0.
	\end{equation}
	For $ r = \infty $, if $ \| \bm{ v } \|_{ L^{ \infty } ( \gamma ) } \leqslant a $, then $ \gamma ( \{ \| \bm{ v } \| > M_{ \bm{ v } } \} ) = 0 $ whenever $ M_{ \bm{ v } } > a $ and thus $ \int_{ \| \bm{ v } \| > M_{ \bm{ v } } } \| \bm{ v } \| \gamma ( \text{d} \bm{ \xi }, \text{d} \bm{ v } ) = 0 $.

	For $ \gamma \in \Gamma_{ \mathcal{T}_{ \Xi } } ( \mathbb{ P } ) $ with $ \| \bm{ v } \|_{ L^{ r } ( \gamma ) } \leqslant a_{ 2 } $, splitting the integral over $ \{ \| \bm{ v } \| \leqslant M_{ \bm{ v } } \} $ and $ \{ \| \bm{ v } \| > M_{ \bm{ v } } \} $ and using $ \gamma_{ 1 } = \mathbb{ P } $ gives
	\begin{equation*}
		\begin{aligned}
			& \int_{ \Xi \times \mathcal{ H } } [ Z' ( \bm{ x }^{ 0 }, \bm{ \xi }; \bm{ u }, \bm{ v } ) - Z' ( \bm{ x }^{ 0 }, \bm{ \xi }; \bm{ u }, \hat{ \bm{ v } }_{ h } ) ] \gamma ( \text{d} \bm{ \xi }, \text{d} \bm{ v } ) \\
			\leqslant \ & M_{ \bm{ v } } \int_{ \Xi } \max_{ \bm{ \pi } \in \Pi } \bigg\{ \max_{ \tilde{ \bm{ v } } \in D_{ 0 } ( \bm{ \xi } ) } \bm{ \pi }^{ \top } T ( \bm{ x }^{ 0 } ) \tilde{ \bm{ v } } - \max_{ \tilde{ \bm{ v } } \in D_{ h M_{ \bm{ v } } } ( \bm{ \xi } ) } \bm{ \pi }^{ \top } T ( \bm{ x }^{ 0 } ) \tilde{ \bm{ v } } \bigg\} \mathbb{ P } ( \text{d} \bm{ \xi } ) + L \int_{ \| \bm{ v } \| > M_{ \bm{ v } } } \| \bm{ v } \| \gamma ( \text{d} \bm{ \xi }, \text{d} \bm{ v } ).
		\end{aligned}
	\end{equation*}
	For $ 1 < r < \infty $, first choose $ M_{ \bm{ v } } $ sufficiently large to control the tail by \eqref{eq:tail-bound}, and then let $ h \downarrow 0 $ with $ M_{ \bm{ v } } $ fixed. For $ r = \infty $, choose any $ M_{ \bm{ v } } > a_{ 2 } $, so that the tail integral vanishes. In both cases, the preceding integral convergence shows that the right--hand side can be made arbitrarily small. Since the estimates are uniform in $ \bm{ u } $ and $ \gamma $, for every $ \varepsilon > 0 $, there exists $ h_{ \varepsilon } > 0 $ such that, for all $ 0 < h < h_{ \varepsilon } $,
	\begin{equation}\label{eq:integral-approximation}
		\int_{ \Xi \times \mathcal{ H } } Z' ( \bm{ x }^{ 0 }, \bm{ \xi }; \bm{ u }, \hat{ \bm{ v } }_{ h } ) \gamma ( \text{d} \bm{ \xi }, \text{d} \bm{ v } ) \geqslant \int_{ \Xi \times \mathcal{ H } } Z' ( \bm{ x }^{ 0 }, \bm{ \xi }; \bm{ u }, \bm{ v } ) \gamma ( \text{d} \bm{ \xi }, \text{d} \bm{ v } ) - \varepsilon.
	\end{equation}

	For such $ \gamma $ define $ \gamma_{ h } = [ ( \bm{ \xi }, \bm{ v } ) \mapsto ( \bm{ \xi }, \hat{ \bm{ v } }_{ h } ( \bm{ \xi }, \bm{ v }; \bm{ u } ) ) ]_{ \# } \gamma \in \Gamma_{ h } ( \mathbb{ P } ) $. Then, $ \| \bm{ v } \|_{ L^{ r } ( \gamma_{ h } ) } = \| \hat{ \bm{ v } }_{ h } \|_{ L^{ r } ( \gamma ) } \leqslant \| \bm{ v } \|_{ L^{ r } ( \gamma ) } \leqslant a_{ 2 } $ and $ \phi ( \| \bm{ v } \|_{ L^{ r } ( \gamma_{ h } ) } ) \leqslant \phi ( \| \bm{ v } \|_{ L^{ r } ( \gamma ) } ) $ by the monotonicity of $ \phi $ in Assumption \ref{ass:penalty}. By the measurable maximum theorem, take a Borel measurable maximizer $ \bm{ \pi }^{ * } = \bm{ \pi }^{ * } ( \bm{ \xi }, \bm{ v } ) \in \Pi ( \bm{ x }^{ 0 }, \bm{ \xi } ) $ attaining the maximum for $ Z' ( \bm{ x }^{ 0 }, \bm{ \xi }; \bm{ u }, \hat{ \bm{ v } }_{ h } ) $. Since $ Z ( \bm{ x }^{ 0 }, \bm{ \xi } ) = ( \bm{ \pi }^{ * } )^{ \top } \bm{ b } ( \bm{ x }^{ 0 }, \bm{ \xi } ) $, we obtain
	\begin{equation*}
		\begin{aligned}
			& \dfrac{ I ( h ) Z ( \bm{ x }^{ 0 } + h \bm{ u }, \cdot ) - I ( 0 ) Z ( \bm{ x }^{ 0 }, \cdot ) }{ h } \overset{\text{Lem \ref{lem:scaled-coupling}}}{\geqslant} \int_{ \Xi \times \mathcal{ H } } \dfrac{ Z ( \bm{ x }^{ 0 } + h \bm{ u }, \bm{ \xi } + h \bm{ v } ) - Z ( \bm{ x }^{ 0 }, \bm{ \xi } ) }{ h } \gamma_{ h } ( \text{d} \bm{ \xi }, \text{d} \bm{ v } ) - \phi ( \| \bm{ v } \|_{ L^{ r } ( \gamma_{ h } ) } ) \\
			= \ & \int_{ \Xi \times \mathcal{ H } } \dfrac{ Z ( \bm{ x }^{ 0 } + h \bm{ u }, \bm{ \xi } + h \hat{ \bm{ v } }_{ h } ) - Z ( \bm{ x }^{ 0 }, \bm{ \xi } ) }{ h } \gamma ( \text{d} \bm{ \xi }, \text{d} \bm{ v } ) - \phi ( \| \bm{ v } \|_{ L^{ r } ( \gamma_{ h } ) } ) \\
			\overset{\eqref{eq:recourse}}{\geqslant} \ & \int_{ \Xi \times \mathcal{ H } } ( \bm{ \pi }^{ * } )^{ \top } \dfrac{ \bm{ b } ( \bm{ x }^{ 0 } + h \bm{ u }, \bm{ \xi } + h \hat{ \bm{ v } }_{ h } ) - \bm{ b } ( \bm{ x }^{ 0 }, \bm{ \xi } ) }{ h } \gamma ( \text{d} \bm{ \xi }, \text{d} \bm{ v } ) - \phi ( \| \bm{ v } \|_{ L^{ r } ( \gamma_{ h } ) } ) \\
			= \ & \int_{ \Xi \times \mathcal{ H } } \bigg\{ ( \bm{ \pi }^{ * } )^{ \top } [ R' ( \bm{ x }^{ 0 } ) \bm{ u } + T' ( \bm{ x }^{ 0 } ) [ \bm{ u } ] \bm{ \xi } + T ( \bm{ x }^{ 0 } ) \hat{ \bm{ v } }_{ h } ] + h ( \bm{ \pi }^{ * } )^{ \top } T' ( \bm{ x }^{ 0 } ) [ \bm{ u } ] \hat{ \bm{ v } }_{ h } \bigg\} \gamma ( \text{d} \bm{ \xi }, \text{d} \bm{ v } ) - \phi ( \| \bm{ v } \|_{ L^{ r } ( \gamma_{ h } ) } ) \\
			\overset{\text{Thm \ref{thm:recourse-derivative}(i)}}{\geqslant} \ & \int_{ \Xi \times \mathcal{ H } } \big[ Z' ( \bm{ x }^{ 0 }, \bm{ \xi }; \bm{ u }, \hat{ \bm{ v } }_{ h } ) - h | ( \bm{ \pi }^{ * } )^{ \top } T' ( \bm{ x }^{ 0 } ) [ \bm{ u } ] \hat{ \bm{ v } }_{ h } | \big] \gamma ( \text{d} \bm{ \xi }, \text{d} \bm{ v } ) - \phi ( \| \bm{ v } \|_{ L^{ r } ( \gamma_{ h } ) } ) \\
			\overset{\text{Hölder}}{\underset{\text{Lyap.}}{\geqslant}} \ & \int_{ \Xi \times \mathcal{ H } } Z' ( \bm{ x }^{ 0 }, \bm{ \xi }; \bm{ u }, \hat{ \bm{ v } }_{ h } ) \gamma ( \text{d} \bm{ \xi }, \text{d} \bm{ v } ) - L h \| \bm{ u } \|_{ 2 } \| \hat{ \bm{ v } }_{ h } \|_{ L^{ r } ( \gamma ) } - \phi ( \| \bm{ v } \|_{ L^{ r } ( \gamma_{ h } ) } ) \\
			\overset{\eqref{eq:integral-approximation}}{\geqslant} \ & \int_{ \Xi \times \mathcal{ H } } Z' ( \bm{ x }^{ 0 }, \bm{ \xi }; \bm{ u }, \bm{ v } ) \gamma ( \text{d} \bm{ \xi }, \text{d} \bm{ v } ) - \varepsilon - L h \| \bm{ u } \|_{ 2 } - \phi ( \| \bm{ v } \|_{ L^{ r } ( \gamma ) } ).
		\end{aligned}
	\end{equation*}
	Taking the supremum over $ \gamma \in \Gamma_{ \mathcal{T}_{ \Xi } } ( \mathbb{ P } ) $ with $ \| \bm{ v } \|_{ L^{ r } ( \gamma ) } \leqslant a_{ 2 } $ proves the result.
\end{proof}

\begin{proposition}[Uniform convergence of difference quotients]\label{prop:joint}
	Under Assumptions \ref{ass:base}, \ref{ass:penalty}, for any fixed $ 1 < r \leqslant \infty $, $ \bm{ x }^{ 0 } \in \mathbb{ R }^{ n_{ x } } $ and $ 0 \leqslant M_{ \bm{ u } } < \infty $,
	\begin{equation*}
		\lim_{ h \downarrow 0 } \sup_{ \| \bm{ u } \|_{ 2 } \leqslant M_{ \bm{ u } } } \bigg| \dfrac{ I ( h ) Z ( \bm{ x }^{ 0 } + h \bm{ u }, \cdot ) - I ( 0 ) Z ( \bm{ x }^{ 0 }, \cdot ) }{ h } - \Phi ( \bm{ x }^{ 0 }; \bm{ u } ) \bigg| = 0.
	\end{equation*}
\end{proposition}

\begin{proof}
	By Lemmas \ref{lem:scaled-coupling} and \ref{lem:localize}, there exists $ a_{ 1 } < \infty $ such that, for all $ 0 < h \leqslant 1 $ and $ \| \bm{ u } \|_{ 2 } \leqslant M_{ \bm{ u } } $, the supremum can be restricted to $ \| \bm{ v } \|_{ L^{ r } ( \gamma ) } \leqslant a_{ 1 } $. Let $ a = a_{ 1 } $. Fix $ 0 < M_{ \bm{ v } } < \infty $.

	For $ 0 < h \leqslant 1 $, $ \| \bm{ u } \|_{ 2 } \leqslant M_{ \bm{ u } } $, and $ \| \bm{ v } \| \leqslant M_{ \bm{ v } } $, we have
	\begin{equation*}
		\dfrac{ | Z ( \bm{ x }^{ 0 } + h \bm{ u }, \bm{ \xi } + h \bm{ v } ) - Z ( \bm{ x }^{ 0 }, \bm{ \xi } ) | }{ h } \leqslant \dfrac{ | Z ( \bm{ x }^{ 0 } + h \bm{ u }, \bm{ \xi } + h \bm{ v } ) - Z ( \bm{ x }^{ 0 } + h \bm{ u }, \bm{ \xi } ) | }{ h } + \dfrac{ | Z ( \bm{ x }^{ 0 } + h \bm{ u }, \bm{ \xi } ) - Z ( \bm{ x }^{ 0 }, \bm{ \xi } ) | }{ h } \overset{\eqref{eq:scenario-lipschitz}}{\underset{\eqref{eq:decision-lipschitz}}{\leqslant}} L ( 1 + \| \bm{ \xi } \| + M_{ \bm{ v } } ).
	\end{equation*}
	Since $ Z' ( \bm{ x }^{ 0 }, \bm{ \xi }; \bm{ 0 }, \bm{ 0 } ) = 0 $, $ | Z' ( \bm{ x }^{ 0 }, \bm{ \xi }; \bm{ u }, \bm{ v } ) | \leqslant | Z' ( \bm{ x }^{ 0 }, \bm{ \xi }; \bm{ u }, \bm{ v } ) - Z' ( \bm{ x }^{ 0 }, \bm{ \xi }; \bm{ 0 }, \bm{ v } ) | + | Z' ( \bm{ x }^{ 0 }, \bm{ \xi }; \bm{ 0 }, \bm{ v } ) - Z' ( \bm{ x }^{ 0 }, \bm{ \xi }; \bm{ 0 }, \bm{ 0 } ) | \overset{\eqref{eq:joint-lipschitz}}{\leqslant} L ( 1 + \| \bm{ \xi } \| + M_{ \bm{ v } } ) $. Hence,
	\begin{equation*}
		\bigg| \dfrac{ Z ( \bm{ x }^{ 0 } + h \bm{ u }, \bm{ \xi } + h \bm{ v } ) - Z ( \bm{ x }^{ 0 }, \bm{ \xi } ) }{ h } - Z' ( \bm{ x }^{ 0 }, \bm{ \xi }; \bm{ u }, \bm{ v } ) \bigg| \leqslant 2 L ( 1 + \| \bm{ \xi } \| + M_{ \bm{ v } } ).
	\end{equation*}
	The right--hand side is integrable since $ \mathbb{ P } \in \mathcal{ P }_{ r } ( \Xi ) \subseteq \mathcal{ P }_{ 1 } ( \Xi ) $ by Remark \ref{rem:wasserstein-properties}. Thus, Theorem \ref{thm:recourse-derivative} (ii) and the dominated convergence theorem give
	\begin{equation}\label{eq:bounded-direction-remainder}
		\lim_{ h \downarrow 0 } \int_{ \Xi } \sup_{ \substack{ \| \bm{ u } \|_{ 2 } \leqslant M_{ \bm{ u } } \\ \| \bm{ v } \| \leqslant M_{ \bm{ v } } } } \bigg| \dfrac{ Z ( \bm{ x }^{ 0 } + h \bm{ u }, \bm{ \xi } + h \bm{ v } ) - Z ( \bm{ x }^{ 0 }, \bm{ \xi } ) }{ h } - Z' ( \bm{ x }^{ 0 }, \bm{ \xi }; \bm{ u }, \bm{ v } ) \bigg| \mathbb{ P } ( \text{d} \bm{ \xi } ) = 0.
	\end{equation}

	For any $ \bm{ v } \in \mathcal{ H } $, set $ \bm{ v }' = [ M_{ \bm{ v } } / \max \{ M_{ \bm{ v } }, \| \bm{ v } \| \} ] \bm{ v } $. Then $ \| \bm{ v }' \| \leqslant M_{ \bm{ v } } $ and $ \| \bm{ v } - \bm{ v }' \| = ( \| \bm{ v } \| - M_{ \bm{ v } } )_{ + } \leqslant \| \bm{ v } \| \mathbf{ 1 }_{ \{ \| \bm{ v } \| > M_{ \bm{ v } } \} } $. For $ 0 < h \leqslant 1 $ and $ \| \bm{ u } \|_{ 2 } \leqslant M_{ \bm{ u } } $, we have $ \| \bm{ x }^{ 0 } + h \bm{ u } \|_{ 2 } \leqslant \| \bm{ x }^{ 0 } \|_{ 2 } + M_{ \bm{ u } } $. Thus, the triangle inequality, \eqref{eq:scenario-lipschitz}, and \eqref{eq:joint-lipschitz} give, with $ L $ independent of $ h $, $ \bm{ u } $, and $ M_{ \bm{ v } } $,
	\begin{equation*}
		\begin{aligned}
			& \bigg| \dfrac{ Z ( \bm{ x }^{ 0 } + h \bm{ u }, \bm{ \xi } + h \bm{ v } ) - Z ( \bm{ x }^{ 0 }, \bm{ \xi } ) }{ h } - Z' ( \bm{ x }^{ 0 }, \bm{ \xi }; \bm{ u }, \bm{ v } ) \bigg| \\
			\leqslant \ & \bigg| \dfrac{ Z ( \bm{ x }^{ 0 } + h \bm{ u }, \bm{ \xi } + h \bm{ v }' ) - Z ( \bm{ x }^{ 0 }, \bm{ \xi } ) }{ h } - Z' ( \bm{ x }^{ 0 }, \bm{ \xi }; \bm{ u }, \bm{ v }' ) \bigg| \\
			& + \dfrac{ | Z ( \bm{ x }^{ 0 } + h \bm{ u }, \bm{ \xi } + h \bm{ v } ) - Z ( \bm{ x }^{ 0 } + h \bm{ u }, \bm{ \xi } + h \bm{ v }' ) | }{ h } + | Z' ( \bm{ x }^{ 0 }, \bm{ \xi }; \bm{ u }, \bm{ v } ) - Z' ( \bm{ x }^{ 0 }, \bm{ \xi }; \bm{ u }, \bm{ v }' ) | \\
			\leqslant \ & \bigg| \dfrac{ Z ( \bm{ x }^{ 0 } + h \bm{ u }, \bm{ \xi } + h \bm{ v }' ) - Z ( \bm{ x }^{ 0 }, \bm{ \xi } ) }{ h } - Z' ( \bm{ x }^{ 0 }, \bm{ \xi }; \bm{ u }, \bm{ v }' ) \bigg| + L ( \| \bm{ v } \| - M_{ \bm{ v } } )_{ + }.
		\end{aligned}
	\end{equation*}
	For any $ \gamma \in \mathcal{ P }_{ r } ( \Xi \times \mathcal{ H } ) $ with $ \gamma_{ 1 } = \mathbb{ P } $ and $ \| \bm{ v } \|_{ L^{ r } ( \gamma ) } \leqslant a $, integration gives
	\begin{equation*}
		\begin{aligned}
			& \int_{ \Xi \times \mathcal{ H } } \bigg| \dfrac{ Z ( \bm{ x }^{ 0 } + h \bm{ u }, \bm{ \xi } + h \bm{ v } ) - Z ( \bm{ x }^{ 0 }, \bm{ \xi } ) }{ h } - Z' ( \bm{ x }^{ 0 }, \bm{ \xi }; \bm{ u }, \bm{ v } ) \bigg| \gamma ( \text{d} \bm{ \xi }, \text{d} \bm{ v } ) \\
			\leqslant \ & \int_{ \Xi } \sup_{ \substack{ \| \tilde{ \bm{ u } } \|_{ 2 } \leqslant M_{ \bm{ u } } \\ \| \tilde{ \bm{ v } } \| \leqslant M_{ \bm{ v } } } } \bigg| \dfrac{ Z ( \bm{ x }^{ 0 } + h \tilde{ \bm{ u } }, \bm{ \xi } + h \tilde{ \bm{ v } } ) - Z ( \bm{ x }^{ 0 }, \bm{ \xi } ) }{ h } - Z' ( \bm{ x }^{ 0 }, \bm{ \xi }; \tilde{ \bm{ u } }, \tilde{ \bm{ v } } ) \bigg| \mathbb{ P } ( \text{d} \bm{ \xi } ) + L \int_{ \| \bm{ v } \| > M_{ \bm{ v } } } \| \bm{ v } \| \gamma ( \text{d} \bm{ \xi }, \text{d} \bm{ v } ).
		\end{aligned}
	\end{equation*}
	For $ 1 < r < \infty $, choose $ M_{ \bm{ v } } $ sufficiently large so that the tail integral is arbitrarily small by \eqref{eq:tail-bound}. For $ r = \infty $, choose any $ M_{ \bm{ v } } > a $, so that the tail integral vanishes. In both cases, the first integral converges to zero as $ h \downarrow 0 $ by \eqref{eq:bounded-direction-remainder}. Consequently, for every fixed $ 1 < r \leqslant \infty $,
	\begin{equation}\label{eq:integral-remainder}
		\lim_{ h \downarrow 0 } \sup_{ \substack{ \| \bm{ u } \|_{ 2 } \leqslant M_{ \bm{ u } }, \gamma \in \mathcal{ P }_{ r } ( \Xi \times \mathcal{ H } ) \\ \gamma_{ 1 } = \mathbb{ P }, \| \bm{ v } \|_{ L^{ r } ( \gamma ) } \leqslant a } } \int_{ \Xi \times \mathcal{ H } } \bigg| \dfrac{ Z ( \bm{ x }^{ 0 } + h \bm{ u }, \bm{ \xi } + h \bm{ v } ) - Z ( \bm{ x }^{ 0 }, \bm{ \xi } ) }{ h } - Z' ( \bm{ x }^{ 0 }, \bm{ \xi }; \bm{ u }, \bm{ v } ) \bigg| \gamma ( \text{d} \bm{ \xi }, \text{d} \bm{ v } ) = 0.
	\end{equation}

	Since $ \Gamma_{ h } ( \mathbb{ P } ) \subseteq \Gamma_{ \mathcal{T}_{ \Xi } } ( \mathbb{ P } ) $, for any $ \gamma \in \Gamma_{ h } ( \mathbb{ P } ) $,
	\begin{equation}\label{eq:directional-coupling-bound}
		\Phi ( \bm{ x }^{ 0 }; \bm{ u } ) \overset{\eqref{eq:directional-objective}}{\geqslant} \int_{ \Xi \times \mathcal{ H } } Z' ( \bm{ x }^{ 0 }, \bm{ \xi }; \bm{ u }, \bm{ v } ) \gamma ( \text{d} \bm{ \xi }, \text{d} \bm{ v } ) - \phi ( \| \bm{ v } \|_{ L^{ r } ( \gamma ) } ).
	\end{equation}
	Lemmas \ref{lem:scaled-coupling} and \ref{lem:localize}, together with \eqref{eq:directional-coupling-bound}, give
	\begin{equation*}
		\begin{aligned}
			& \sup_{ \| \bm{ u } \|_{ 2 } \leqslant M_{ \bm{ u } } } \bigg\{ \dfrac{ I ( h ) Z ( \bm{ x }^{ 0 } + h \bm{ u }, \cdot ) - I ( 0 ) Z ( \bm{ x }^{ 0 }, \cdot ) }{ h } - \Phi ( \bm{ x }^{ 0 }; \bm{ u } ) \bigg\} \\
			\leqslant \ & \sup_{ \substack{ \| \bm{ u } \|_{ 2 } \leqslant M_{ \bm{ u } }, \gamma \in \mathcal{ P }_{ r } ( \Xi \times \mathcal{ H } ) \\ \gamma_{ 1 } = \mathbb{ P }, \| \bm{ v } \|_{ L^{ r } ( \gamma ) } \leqslant a } } \int_{ \Xi \times \mathcal{ H } } \bigg| \dfrac{ Z ( \bm{ x }^{ 0 } + h \bm{ u }, \bm{ \xi } + h \bm{ v } ) - Z ( \bm{ x }^{ 0 }, \bm{ \xi } ) }{ h } - Z' ( \bm{ x }^{ 0 }, \bm{ \xi }; \bm{ u }, \bm{ v } ) \bigg| \gamma ( \text{d} \bm{ \xi }, \text{d} \bm{ v } ) \overset{\eqref{eq:integral-remainder}}{\to} 0.
		\end{aligned}
	\end{equation*}
	Conversely, for every $ \varepsilon > 0 $ and all sufficiently small $ h > 0 $, we have
	\begin{equation*}
		\sup_{ \| \bm{ u } \|_{ 2 } \leqslant M_{ \bm{ u } } } \bigg\{ \Phi ( \bm{ x }^{ 0 }; \bm{ u } ) - \dfrac{ I ( h ) Z ( \bm{ x }^{ 0 } + h \bm{ u }, \cdot ) - I ( 0 ) Z ( \bm{ x }^{ 0 }, \cdot ) }{ h } \bigg\} \overset{\text{Lem \ref{lem:unbounded-direction-lower}}}{\leqslant} \varepsilon + L h M_{ \bm{ u } }.
	\end{equation*}
	Letting $ h \downarrow 0 $ and then $ \varepsilon \downarrow 0 $ proves the result.
\end{proof}

Proposition \ref{prop:joint} holds without requiring $ \bm{ x }^{ 0 } + h \bm{ u } \in \mathcal{ X } $. We first consider $ \bm{ u } = \bm{ 0 } $ and then study minimization over $ \mathcal{ X } $ in the following subsection.

\subsection{Optimal--value sensitivity}\label{subsec:optimal-value}

\begin{theorem}[Fixed--decision sensitivity]\label{thm:riskbound}
	Under Assumptions \ref{ass:base}, \ref{ass:penalty} with $ r \in ( 1, \infty ] $, for any $ \bm{ x } \in \mathbb{ R }^{ n_x } $,
	\begin{equation*}
		\lim_{ h \downarrow 0 } \dfrac{ I ( h ) Z ( \bm{ x }, \cdot ) - I ( 0 ) Z ( \bm{ x }, \cdot ) }{ h } = \Phi ( \bm{ x }; \bm{ 0 } ) = \phi^{ * } \bigg( \bigg\| \sup_{ \bm{ v } \in D_{ 0 } ( \bm{ \xi } ) } Z' ( \bm{ x }, \bm{ \xi }; \bm{ 0 }, \bm{ v } ) \bigg\|_{ L^{ r^{ * } } ( \mathbb{ P } ) } \bigg).
	\end{equation*}
\end{theorem}

\begin{proof}
	The proof of Proposition \ref{prop:joint} with $ \bm{ u } = \bm{ 0 } $ gives the first equality for every $ \bm{ x } \in \mathbb{ R }^{ n_x } $.

	By Remark \ref{rem:measurable-maximum}, the map $ \bm{ \xi } \mapsto \sup_{ \bm{ v } \in D_{ 0 } ( \bm{ \xi } ) } Z' ( \bm{ x }, \bm{ \xi }; \bm{ 0 }, \bm{ v } ) $ is measurable. Since $ \bm{ 0 } \in \mathcal{ T }_{ \Xi } ( \bm{ \xi } ) $, Theorem \ref{thm:recourse-derivative} (i) and \eqref{eq:joint-lipschitz} give $ 0 \leqslant \sup_{ \bm{ v } \in D_{ 0 } ( \bm{ \xi } ) } Z' ( \bm{ x }, \bm{ \xi }; \bm{ 0 }, \bm{ v } ) \leqslant L $. For every $ \bm{ 0 } \ne \bm{ v } \in \mathcal{ T }_{ \Xi } ( \bm{ \xi } ) $, we have $ \bm{ v } / \| \bm{ v } \| \in \mathcal{ T }_{ \Xi } ( \bm{ \xi } ) $ and $ \| ( \bm{ v } / \| \bm{ v } \| ) \| = 1 $. The case $ \bm{ v } = \bm{ 0 } $ is immediate. Therefore, for every $ a \geqslant 0 $ and $ \gamma \in \Gamma_{ \mathcal{ T }_{ \Xi } } ( \mathbb{ P } ) $ satisfying $ \| \bm{ v } \|_{ L^{ r } ( \gamma ) } \leqslant a $, using $ \gamma_{ 1 } = \mathbb{ P } $, we obtain
	\begin{equation*}
		\begin{aligned}
			& \int_{ \Xi \times \mathcal{ H } } Z' ( \bm{ x }, \bm{ \xi }; \bm{ 0 }, \bm{ v } ) \gamma ( \text{d} \bm{ \xi }, \text{d} \bm{ v } ) \overset{\eqref{eq:recourse-homogeneity}}{\leqslant} \int_{ \Xi \times \mathcal{ H } } \| \bm{ v } \| \sup_{ \tilde{ \bm{ v } } \in D_{ 0 } ( \bm{ \xi } ) } Z' ( \bm{ x }, \bm{ \xi }; \bm{ 0 }, \tilde{ \bm{ v } } ) \gamma ( \text{d} \bm{ \xi }, \text{d} \bm{ v } ) \\
			\overset{\text{Hölder}}{\leqslant} \ & \bigg\| \sup_{ \tilde{ \bm{ v } } \in D_{ 0 } ( \bm{ \xi } ) } Z' ( \bm{ x }, \bm{ \xi }; \bm{ 0 }, \tilde{ \bm{ v } } ) \bigg\|_{ L^{ r^{ * } } ( \mathbb{ P } ) } \| \bm{ v } \|_{ L^{ r } ( \gamma ) } \leqslant a \bigg\| \sup_{ \tilde{ \bm{ v } } \in D_{ 0 } ( \bm{ \xi } ) } Z' ( \bm{ x }, \bm{ \xi }; \bm{ 0 }, \tilde{ \bm{ v } } ) \bigg\|_{ L^{ r^{ * } } ( \mathbb{ P } ) }.
		\end{aligned}
	\end{equation*}

	To show that equality holds above, fix $ a \geqslant 0 $. By Remark \ref{rem:measurable-maximum}, there exists a Borel measurable selection $ \tilde{ \bm{ v } } ( \bm{ \xi } ) \in \mathcal{ T }_{ \Xi } ( \bm{ \xi } ) $, $ \| \tilde{ \bm{ v } } ( \bm{ \xi } ) \| \leqslant 1 $ such that $ Z' ( \bm{ x }, \bm{ \xi }; \bm{ 0 }, \tilde{ \bm{ v } } ( \bm{ \xi } ) ) = \max_{ \bm{ v } \in D_{ 0 } ( \bm{ \xi } ) } Z' ( \bm{ x }, \bm{ \xi }; \bm{ 0 }, \bm{ v } ) $. Define
	\begin{equation*}
		\bm{ v } ( \bm{ \xi } ) =
		\begin{cases}
			\dfrac{ a Z' ( \bm{ x }, \bm{ \xi }; \bm{ 0 }, \tilde{ \bm{ v } } ( \bm{ \xi } ) )^{ r^{ * } - 1 } }{ \| Z' ( \bm{ x }, \bm{ \xi }; \bm{ 0 }, \tilde{ \bm{ v } } ( \bm{ \xi } ) ) \|_{ L^{ r^{ * } } ( \mathbb{ P } ) }^{ r^{ * } - 1 } } \tilde{ \bm{ v } } ( \bm{ \xi } ), & 1 < r < \infty,\ \| Z' ( \bm{ x }, \bm{ \xi }; \bm{ 0 }, \tilde{ \bm{ v } } ( \bm{ \xi } ) ) \|_{ L^{ r^{ * } } ( \mathbb{ P } ) } > 0, \\
			\bm{ 0 }, & 1 < r < \infty,\ \| Z' ( \bm{ x }, \bm{ \xi }; \bm{ 0 }, \tilde{ \bm{ v } } ( \bm{ \xi } ) ) \|_{ L^{ r^{ * } } ( \mathbb{ P } ) } = 0, \\
			a \tilde{ \bm{ v } } ( \bm{ \xi } ), & r = \infty.
		\end{cases}
	\end{equation*}
	It is easy to check that $ \bm{ v } ( \bm{ \xi } ) \in \mathcal{ T }_{ \Xi } ( \bm{ \xi } ) $ and $ \| \bm{ v } ( \bm{ \xi } ) \|_{ L^{ r } ( \mathbb{ P } ) } \leqslant a $. Let $ \gamma = [ \bm{ \xi } \mapsto ( \bm{ \xi }, \bm{ v } ( \bm{ \xi } ) ) ]_{ \# } \mathbb{ P } \in \Gamma_{ \mathcal{ T }_{ \Xi } } ( \mathbb{ P } ) $. By \eqref{eq:recourse-homogeneity}, the choice of $ \tilde{ \bm{ v } } $ gives
	\begin{equation*}
		\int_{ \Xi \times \mathcal{ H } } Z' ( \bm{ x }, \bm{ \xi }; \bm{ 0 }, \bm{ v } ) \gamma ( \text{d} \bm{ \xi }, \text{d} \bm{ v } )
		= \int_{ \Xi } Z' ( \bm{ x }, \bm{ \xi }; \bm{ 0 }, \bm{ v } ( \bm{ \xi } ) ) \mathbb{ P } ( \text{d} \bm{ \xi } )
		= a \| Z' ( \bm{ x }, \bm{ \xi }; \bm{ 0 }, \tilde{ \bm{ v } } ( \bm{ \xi } ) ) \|_{ L^{ r^{ * } } ( \mathbb{ P } ) }
		= a \bigg\| \sup_{ \bm{ v } \in D_{ 0 } ( \bm{ \xi } ) } Z' ( \bm{ x }, \bm{ \xi }; \bm{ 0 }, \bm{ v } ) \bigg\|_{ L^{ r^{ * } } ( \mathbb{ P } ) }.
	\end{equation*}
	Hence,
	\begin{equation*}
		\sup_{ \substack{ \tilde{ \gamma } \in \Gamma_{ \mathcal{ T }_{ \Xi } } ( \mathbb{ P } ) \\ \| \bm{ v } \|_{ L^{ r } ( \tilde{ \gamma } ) } \leqslant a } } \int_{ \Xi \times \mathcal{ H } } Z' ( \bm{ x }, \bm{ \xi }; \bm{ 0 }, \bm{ v } ) \tilde{ \gamma } ( \text{d} \bm{ \xi }, \text{d} \bm{ v } ) = a \bigg\| \sup_{ \bm{ v } \in D_{ 0 } ( \bm{ \xi } ) } Z' ( \bm{ x }, \bm{ \xi }; \bm{ 0 }, \bm{ v } ) \bigg\|_{ L^{ r^{ * } } ( \mathbb{ P } ) }.
	\end{equation*}

	By \eqref{eq:directional-objective}, since $ \phi $ is nondecreasing by Assumption \ref{ass:penalty}, we have
	\begin{equation*}
		\begin{aligned}
			\Phi ( \bm{ x }; \bm{ 0 } )
			& = \sup_{ a \geqslant 0 } \bigg\{ \sup_{ \substack{ \tilde{ \gamma } \in \Gamma_{ \mathcal{ T }_{ \Xi } } ( \mathbb{ P } ) \\ \| \bm{ v } \|_{ L^{ r } ( \tilde{ \gamma } ) } \leqslant a } } \int_{ \Xi \times \mathcal{ H } } Z' ( \bm{ x }, \bm{ \xi }; \bm{ 0 }, \bm{ v } ) \tilde{ \gamma } ( \text{d} \bm{ \xi }, \text{d} \bm{ v } ) - \phi ( a ) \bigg\} \\
			& = \sup_{ a \geqslant 0 } \bigg\{ a \bigg\| \sup_{ \bm{ v } \in D_{ 0 } ( \bm{ \xi } ) } Z' ( \bm{ x }, \bm{ \xi }; \bm{ 0 }, \bm{ v } ) \bigg\|_{ L^{ r^{ * } } ( \mathbb{ P } ) } - \phi ( a ) \bigg\} = \phi^{ * } \bigg( \bigg\| \sup_{ \bm{ v } \in D_{ 0 } ( \bm{ \xi } ) } Z' ( \bm{ x }, \bm{ \xi }; \bm{ 0 }, \bm{ v } ) \bigg\|_{ L^{ r^{ * } } ( \mathbb{ P } ) } \bigg).
		\end{aligned}
	\end{equation*}
	This proves the result.
\end{proof}

For any fixed $ \bm{ x } \in \mathcal{ X } $, Theorem \ref{thm:riskbound} gives $ I ( h ) Z ( \bm{ x }, \cdot ) = I ( 0 ) Z ( \bm{ x }, \cdot ) + h \Phi ( \bm{ x }; \bm{ 0 } ) + o ( h ) $ as $ h \downarrow 0 $. Thus, for any two nominal optimal solutions $ \bm{ x }^{ 1 } $, $ \bm{ x }^{ 2 } \in \mathcal{ X }_{ 0 }^{ * } $, their first--order sensitivities $ \Phi ( \bm{ x }^{ 1 }; \bm{ 0 } ) $, $ \Phi ( \bm{ x }^{ 2 }; \bm{ 0 } ) $ measure the responses of their risk values to distributional perturbations. Since their nominal values coincide, if $ \Phi ( \bm{ x }^{ 1 }; \bm{ 0 } ) < \Phi ( \bm{ x }^{ 2 }; \bm{ 0 } ) $, then $ I ( h ) Z ( \bm{ x }^{ 1 }, \cdot ) < I ( h ) Z ( \bm{ x }^{ 2 }, \cdot ) $ for all sufficiently small $ h > 0 $. We next characterize the optimal value sensitivity when the first--stage decision is optimized for each $ h $.

\begin{theorem}[Optimal value sensitivity]\label{thm:value}
	Under Assumptions \ref{ass:base}--\ref{ass:nominal-solution}, for any fixed $ 1 < r \leqslant \infty $,
	\begin{equation*}
		\lim_{ h \downarrow 0 } \dfrac{ \displaystyle \min_{ \bm{ x } \in \mathcal{ X } } I ( h ) Z ( \bm{ x }, \cdot ) - \min_{ \bm{ x } \in \mathcal{ X } } I ( 0 ) Z ( \bm{ x }, \cdot ) }{ h } = \inf_{ \bm{ x } \in \mathcal{ X }_{ 0 }^{ * } } \inf_{ \bm{ u } \in \mathcal{T}_{ \mathcal{ X } } ( \bm{ x } ) } \Phi ( \bm{ x }; \bm{ u } ).
	\end{equation*}
\end{theorem}

\begin{proof}
	Fix any $ \bm{ x }^{ 0 } \in \mathcal{ X }_{ 0 }^{ * } $ and $ \bm{ u } \in \mathcal{T}_{ \mathcal{ X } } ( \bm{ x }^{ 0 } ) $. Applied to $ \mathcal{ X } $, Lemma \ref{lem:recovery} gives $ \bm{ u }^{ h } \to \bm{ u } $ with $ \bm{ x }^{ 0 } + h \bm{ u }^{ h } \in \mathcal{ X } $ and $ \| \bm{ u }^{ h } \|_{ 2 } \leqslant \| \bm{ u } \|_{ 2 } $. By Proposition \ref{prop:joint}, the first term on the right below tends to zero. Thus,
	\begin{equation*}
		\bigg| \dfrac{ I ( h ) Z ( \bm{ x }^{ 0 } + h \bm{ u }^{ h }, \cdot ) - I ( 0 ) Z ( \bm{ x }^{ 0 }, \cdot ) }{ h } - \Phi ( \bm{ x }^{ 0 }; \bm{ u } ) \bigg| \overset{\eqref{eq:directional-objective-lipschitz}}{\leqslant} \bigg| \dfrac{ I ( h ) Z ( \bm{ x }^{ 0 } + h \bm{ u }^{ h }, \cdot ) - I ( 0 ) Z ( \bm{ x }^{ 0 }, \cdot ) }{ h } - \Phi ( \bm{ x }^{ 0 }; \bm{ u }^{ h } ) \bigg| + L \| \bm{ u }^{ h } - \bm{ u } \|_{ 2 } \to 0.
	\end{equation*}
	Since $ \bm{ x }^{ 0 } + h \bm{ u }^{ h } \in \mathcal{ X } $ and $ \bm{ x }^{ 0 } \in \mathcal{ X }_{ 0 }^{ * } $, we obtain
	\begin{equation*}
		\limsup_{ h \downarrow 0 } \dfrac{ \displaystyle \min_{ \bm{ x } \in \mathcal{ X } } I ( h ) Z ( \bm{ x }, \cdot ) - \min_{ \bm{ x } \in \mathcal{ X } } I ( 0 ) Z ( \bm{ x }, \cdot ) }{ h } \leqslant \lim_{ h \downarrow 0 } \dfrac{ I ( h ) Z ( \bm{ x }^{ 0 } + h \bm{ u }^{ h }, \cdot ) - I ( 0 ) Z ( \bm{ x }^{ 0 }, \cdot ) }{ h } = \Phi ( \bm{ x }^{ 0 }; \bm{ u } ).
	\end{equation*}
	Taking the infimum over $ \bm{ u } \in \mathcal{T}_{ \mathcal{ X } } ( \bm{ x }^{ 0 } ) $ and $ \bm{ x }^{ 0 } \in \mathcal{ X }_{ 0 }^{ * } $ gives
	\begin{equation*}
		\limsup_{ h \downarrow 0 } \dfrac{ \displaystyle \min_{ \bm{ x } \in \mathcal{ X } } I ( h ) Z ( \bm{ x }, \cdot ) - \min_{ \bm{ x } \in \mathcal{ X } } I ( 0 ) Z ( \bm{ x }, \cdot ) }{ h } \leqslant \inf_{ \bm{ x } \in \mathcal{ X }_{ 0 }^{ * } } \inf_{ \bm{ u } \in \mathcal{T}_{ \mathcal{ X } } ( \bm{ x } ) } \Phi ( \bm{ x }; \bm{ u } ).
	\end{equation*}

	On the other hand, since $ \bm{ x }^{ 0 } \in \mathcal{ X }_{ 0 }^{ * } \subseteq \mathcal{ X } $,
	\begin{equation*}
		0 \overset{\text{Prop \ref{prop:risk-functional-stability}(i)}}{\leqslant} \dfrac{ \displaystyle \min_{ \bm{ x } \in \mathcal{ X } } I ( h ) Z ( \bm{ x }, \cdot ) - \min_{ \bm{ x } \in \mathcal{ X } } I ( 0 ) Z ( \bm{ x }, \cdot ) }{ h } \leqslant \dfrac{ I ( h ) Z ( \bm{ x }^{ 0 }, \cdot ) - I ( 0 ) Z ( \bm{ x }^{ 0 }, \cdot ) }{ h } \xrightarrow{\text{Thm \ref{thm:riskbound}}} \Phi ( \bm{ x }^{ 0 }; \bm{ 0 } ) < \infty.
	\end{equation*}
	Choose $ h_k \downarrow 0 $ such that
	\begin{equation*}
		\liminf_{ h \downarrow 0 } \dfrac{ \displaystyle \min_{ \bm{ x } \in \mathcal{ X } } I ( h ) Z ( \bm{ x }, \cdot ) - \min_{ \bm{ x } \in \mathcal{ X } } I ( 0 ) Z ( \bm{ x }, \cdot ) }{ h } = \lim_{ k \to \infty } \dfrac{ \displaystyle \min_{ \bm{ x } \in \mathcal{ X } } I ( h_k ) Z ( \bm{ x }, \cdot ) - \min_{ \bm{ x } \in \mathcal{ X } } I ( 0 ) Z ( \bm{ x }, \cdot ) }{ h_k }.
	\end{equation*}
	For each $ k $, choose $ \bm{ x }^{ h_k } \in \mathcal{ X }_{ h_k }^{ * } $ by Proposition \ref{prop:value-existence} (i). Along a subsequence, $ \bm{ x }^{ h_k } \to \bar{ \bm{ x } } \in \mathcal{ X }_{ 0 }^{ * } $ by the Bolzano--Weierstrass theorem and (ii)--(iii).

	Fix any $ \varepsilon > 0 $. Take $ \bm{ u }^{ h_k } := ( \bm{ x }^{ h_k } - \bar{ \bm{ x } } ) / h_k \in ( \mathcal{ X } - \bar{ \bm{ x } } ) / h_k \subseteq \mathcal{T}_{ \mathcal{ X } } ( \bar{ \bm{ x } } ) $. For all sufficiently large $ k $,
	\begin{equation*}
		\begin{aligned}
			& \dfrac{ \displaystyle \min_{ \bm{ x } \in \mathcal{ X } } I ( h_k ) Z ( \bm{ x }, \cdot ) - \min_{ \bm{ x } \in \mathcal{ X } } I ( 0 ) Z ( \bm{ x }, \cdot ) }{ h_k } = \dfrac{ I ( h_k ) Z ( \bm{ x }^{ h_k }, \cdot ) - I ( 0 ) Z ( \bar{ \bm{ x } }, \cdot ) }{ h_k } \\
			\overset{\text{Lem \ref{lem:unbounded-direction-lower}}}{\geqslant} \ & \Phi ( \bar{ \bm{ x } }; \bm{ u }^{ h_k } ) - \varepsilon - L \| \bm{ x }^{ h_k } - \bar{ \bm{ x } } \|_{ 2 } \geqslant \inf_{ \tilde{ \bm{ u } } \in \mathcal{T}_{ \mathcal{ X } } ( \bar{ \bm{ x } } ) } \Phi ( \bar{ \bm{ x } }; \tilde{ \bm{ u } } ) - \varepsilon - L \| \bm{ x }^{ h_k } - \bar{ \bm{ x } } \|_{ 2 }.
		\end{aligned}
	\end{equation*}
	Letting $ k \to \infty $ and using $ \bm{ x }^{ h_k } \to \bar{ \bm{ x } } $, we obtain
	\begin{equation*}
		\liminf_{ h \downarrow 0 } \dfrac{ \displaystyle \min_{ \bm{ x } \in \mathcal{ X } } I ( h ) Z ( \bm{ x }, \cdot ) - \min_{ \bm{ x } \in \mathcal{ X } } I ( 0 ) Z ( \bm{ x }, \cdot ) }{ h } \geqslant \inf_{ \tilde{ \bm{ u } } \in \mathcal{T}_{ \mathcal{ X } } ( \bar{ \bm{ x } } ) } \Phi ( \bar{ \bm{ x } }; \tilde{ \bm{ u } } ) - \varepsilon \geqslant \inf_{ \bm{ x } \in \mathcal{ X }_{ 0 }^{ * } } \inf_{ \bm{ u } \in \mathcal{T}_{ \mathcal{ X } } ( \bm{ x } ) } \Phi ( \bm{ x }; \bm{ u } ) - \varepsilon.
	\end{equation*}
	Letting $ \varepsilon \downarrow 0 $ and combining with the preceding upper bound proves the claimed limit.
\end{proof}

Gao et al. \cite[Theorem 1]{GaoChenKleywegt2024} studied fixed--loss Wasserstein regularization, while Obłój and Wiesel \cite[Theorem 6.2]{OblojWiesel2021} studied optimal portfolio values, corresponding to the settings of Theorems \ref{thm:riskbound} and \ref{thm:value}, respectively. Unlike the fixed--decision expansion underlying \cite[Theorem 2.2]{Bartl2021} and the fixed--loss expansion in \cite[Theorem 2.5]{NendelSgarabottolo2026}, Theorem \ref{thm:value} must account for the potentially nonadditive joint effects of first--stage and transport directions. Proposition \ref{prop:joint} addresses potentially unbounded transport directions for $ 1 < r < \infty $ to establish uniform convergence over bounded first--stage directions, while Lemma \ref{lem:unbounded-direction-lower} establishes a lower bound without requiring bounded first--stage directions. These results yield the optimal--value sensitivity formula in Theorem \ref{thm:value} without requiring uniqueness of the nominal optimal solution or boundedness of the first--stage optimal--solution difference quotients.

\subsection{First--stage optimal--solution sensitivity}\label{subsec:first-stage-solutions}

For $ h_k \downarrow 0 $ and $ \bm{ x }^{ h_k } \in \mathcal{ X }_{ h_k }^{ * } $, Proposition \ref{prop:value-existence} (iii) shows that every cluster point of $ \{ \bm{ x }^{ h_k } \} $ belongs to $ \mathcal{ X }_{ 0 }^{ * } $, but does not determine whether $ \bm{ x }^{ h } - \bm{ x }^{ 0 } = O( h ) $ or $ \lim_{ h \downarrow 0 } \bm{ u }^{ h } $ exists. We therefore investigate the first--order sensitivity of optimal solutions at $ h = 0^{ + } $.

\begin{proposition}\label{prop:solution-localize}
	Under Assumptions \ref{ass:base}--\ref{ass:nominal-solution}, fix $ 1 < r \leqslant \infty $. Let $ h_k \downarrow 0 $ and $ \bm{ x }^{ h_k } \in \mathcal{ X }_{ h_k }^{ * } $. Suppose $ \bm{ x }^{ h_k } \to \bar{ \bm{ x } } $ and set $ \bm{ u }^{ h_k } := ( \bm{ x }^{ h_k } - \bar{ \bm{ x } } ) / h_k $. Then

	\begin{enumerate}
		\item [\textbf{(i)}] Cluster--point selection.
		\begin{equation*}
			\inf_{ \bm{ u } \in \mathcal{T}_{ \mathcal{ X } } ( \bar{ \bm{ x } } ) } \Phi ( \bar{ \bm{ x } }; \bm{ u } ) = \inf_{ \bm{ x } \in \mathcal{ X }_{ 0 }^{ * } } \inf_{ \bm{ u } \in \mathcal{T}_{ \mathcal{ X } } ( \bm{ x } ) } \Phi ( \bm{ x }; \bm{ u } ).
		\end{equation*}

		\item [\textbf{(ii)}] Asymptotic optimality of difference quotients.
		\begin{equation*}
			\lim_{ k \to \infty } \Phi ( \bar{ \bm{ x } }; \bm{ u }^{ h_k } ) = \inf_{ \bm{ u } \in \mathcal{T}_{ \mathcal{ X } } ( \bar{ \bm{ x } } ) } \Phi ( \bar{ \bm{ x } }; \bm{ u } ).
		\end{equation*}
	\end{enumerate}
\end{proposition}

\begin{proof}
	By Proposition \ref{prop:value-existence} (iii), $ \bar{ \bm{ x } } \in \mathcal{ X }_{ 0 }^{ * } $. Fix $ \varepsilon > 0 $. Taking $ h = h_k $ and $ \bm{ u } = \bm{ u }^{ h_k } $ gives, for all sufficiently large $ k $,
	\begin{equation*}
		\Phi ( \bar{ \bm{ x } }; \bm{ u }^{ h_k } ) \overset{\text{Lem \ref{lem:unbounded-direction-lower}}}{\leqslant} \dfrac{ \displaystyle \min_{ \bm{ x } \in \mathcal{ X } } I ( h_k ) Z ( \bm{ x }, \cdot ) - \min_{ \bm{ x } \in \mathcal{ X } } I ( 0 ) Z ( \bm{ x }, \cdot ) }{ h_k } + \varepsilon + L \| \bm{ x }^{ h_k } - \bar{ \bm{ x } } \|_{ 2 }.
	\end{equation*}
	Since $ \bm{ u }^{ h_k } \in ( \mathcal{ X } - \bar{ \bm{ x } } ) / h_k \subseteq \mathcal{T}_{ \mathcal{ X } } ( \bar{ \bm{ x } } ) $, Theorem \ref{thm:value} and $ \bm{ x }^{ h_k } \to \bar{ \bm{ x } } $ yield
	\begin{equation*}
		\inf_{ \bm{ u } \in \mathcal{T}_{ \mathcal{ X } } ( \bar{ \bm{ x } } ) } \Phi ( \bar{ \bm{ x } }; \bm{ u } ) \leqslant \liminf_{ k \to \infty } \Phi ( \bar{ \bm{ x } }; \bm{ u }^{ h_k } ) \leqslant \limsup_{ k \to \infty } \Phi ( \bar{ \bm{ x } }; \bm{ u }^{ h_k } ) \leqslant \inf_{ \bm{ x } \in \mathcal{ X }_{ 0 }^{ * } } \inf_{ \bm{ u } \in \mathcal{T}_{ \mathcal{ X } } ( \bm{ x } ) } \Phi ( \bm{ x }; \bm{ u } ) + \varepsilon \leqslant \inf_{ \bm{ u } \in \mathcal{T}_{ \mathcal{ X } } ( \bar{ \bm{ x } } ) } \Phi ( \bar{ \bm{ x } }; \bm{ u } ) + \varepsilon.
	\end{equation*}
	Letting $ \varepsilon \downarrow 0 $ proves (i) and (ii).
\end{proof}

For $ 1 < r \leqslant \infty $ and $ \bm{ x } \in \mathcal{ X } $, define $ \mathcal{ U }^{ * } ( \bm{ x } ) := \operatorname*{argmin}_{ \bm{ u } \in \mathcal{ T }_{ \mathcal{ X } } ( \bm{ x } ) } \Phi ( \bm{ x }; \bm{ u } ) $.
\begin{lemma}\label{lemma:sharp-minimum}
	Under Assumptions \ref{ass:base}--\ref{ass:nominal-solution}, fix $ 1 < r \leqslant \infty $ and $ \bm{ x }^{ 0 } \in \mathcal{ X }_{ 0 }^{ * } $. The following are equivalent:
	\begin{enumerate}
		\item [\textbf{(i)}] $ \mathcal{ U }^{ * } ( \bm{ x }^{ 0 } ) $ is nonempty and bounded.
		\item [\textbf{(ii)}] The nominal objective has a sharp minimum at $ \bm{ x }^{ 0 } $, that is, there exists $ c > 0 $ such that
		\begin{equation*}
			I ( 0 ) Z ( \bm{ x }, \cdot ) - I ( 0 ) Z ( \bm{ x }^{ 0 }, \cdot ) \geqslant c \| \bm{ x } - \bm{ x }^{ 0 } \|_{ 2 }, \quad \forall \bm{ x } \in \mathcal{ X }.
		\end{equation*}
	\end{enumerate}
	When either condition holds, $ \mathcal{ X }_{ 0 }^{ * } = \{ \bm{ x }^{ 0 } \} $.
\end{lemma}

\begin{proof}
	For any $ \bm{ u } \in \mathcal{ T }_{ \mathcal{ X } } ( \bm{ x }^{ 0 } ) $, we have
	\begin{equation}\label{eq:sharp-minimum-bound}
		0 \overset{\eqref{eq:directional-objective}}{\leqslant} \Phi ( \bm{ x }^{ 0 }; \bm{ u } ) - \int_{ \Xi } Z' ( \bm{ x }^{ 0 }, \bm{ \xi }; \bm{ u }, \bm{ 0 } ) \mathbb{ P } ( \text{d} \bm{ \xi } ) \overset{\eqref{eq:lemma4}}{\underset{\eqref{eq:coupling-directions}}{\leqslant}} \sup_{ \gamma \in \Gamma_{ \mathcal{T}_{ \Xi } } ( \mathbb{ P } ) } \bigg\{ L \| \bm{ v } \|_{ L^{ 1 } ( \gamma ) } - \phi ( \| \bm{ v } \|_{ L^{ r } ( \gamma ) } ) \bigg\} \overset{\text{Lyap.}}{\leqslant} \sup_{ a \geqslant 0 } \{ L a - \phi ( a ) \} = \phi^{ * } ( L ) < \infty,
	\end{equation}
	where $ L $ is independent of $ \bm{ u } $.

	(i) $ \Rightarrow $ (ii). By \cite[Corollary 8.7.1]{rockafellar1970convex}, $ \Phi ( \bm{ x }^{ 0 }; \cdot ) + \iota_{ \mathcal{ T }_{ \mathcal{ X } } ( \bm{ x }^{ 0 } ) } $ is level--bounded. Thus, there exists $ R > 0 $ such that
	\begin{equation*}
		\forall \bm{ u } \in \mathcal{ T }_{ \mathcal{ X } } ( \bm{ x }^{ 0 } ), \quad \| \bm{ u } \|_{ 2 } = R \Rightarrow \Phi ( \bm{ x }^{ 0 }; \bm{ u } ) > \phi^{ * } ( L ) + 1.
	\end{equation*}
	For such $ \bm{ u } $, we have
	\begin{equation*}
		\int_{ \Xi } Z' ( \bm{ x }^{ 0 }, \bm{ \xi }; \bm{ u }, \bm{ 0 } ) \mathbb{ P } ( \text{d} \bm{ \xi } ) \overset{\eqref{eq:sharp-minimum-bound}}{\geqslant} \Phi ( \bm{ x }^{ 0 }; \bm{ u } ) - \phi^{ * } ( L ) > 1.
	\end{equation*}
	Therefore, for any $ \bm{ u } \in \mathcal{ T }_{ \mathcal{ X } } ( \bm{ x }^{ 0 } ) \setminus \{ \bm{ 0 } \} $,
	\begin{equation*}
		\int_{ \Xi } Z' ( \bm{ x }^{ 0 }, \bm{ \xi }; \bm{ u }, \bm{ 0 } ) \mathbb{ P } ( \text{d} \bm{ \xi } ) \overset{\eqref{eq:recourse-homogeneity}}{=} \dfrac{ \| \bm{ u } \|_{ 2 } }{ R } \int_{ \Xi } Z' \bigg( \bm{ x }^{ 0 }, \bm{ \xi }; \dfrac{ R \bm{ u } }{ \| \bm{ u } \|_{ 2 } }, \bm{ 0 } \bigg) \mathbb{ P } ( \text{d} \bm{ \xi } ) > \dfrac{ \| \bm{ u } \|_{ 2 } }{ R }.
	\end{equation*}
	Taking $ c = 1 / R > 0 $, we obtain the following bound, with equality at $ \bm{ u } = \bm{ 0 } $:
	\begin{equation}\label{eq:1}
		\int_{ \Xi } Z' ( \bm{ x }^{ 0 }, \bm{ \xi }; \bm{ u }, \bm{ 0 } ) \mathbb{ P } ( \text{d} \bm{ \xi } ) \geqslant c \| \bm{ u } \|_{ 2 }, \quad \forall \bm{ u } \in \mathcal{ T }_{ \mathcal{ X } } ( \bm{ x }^{ 0 } ).
	\end{equation}
	For any $ \bm{ x } \in \mathcal{ X } $,
	\begin{equation*}
		I ( 0 ) Z ( \bm{ x }, \cdot ) - I ( 0 ) Z ( \bm{ x }^{ 0 }, \cdot ) \overset{\text{Prop \ref{prop:risk-functional-stability}(iii)}}{\underset{\eqref{eq:bounded-direction-remainder}}{\geqslant}} \int_{ \Xi } Z' ( \bm{ x }^{ 0 }, \bm{ \xi }; \bm{ x } - \bm{ x }^{ 0 }, \bm{ 0 } ) \mathbb{ P } ( \text{d} \bm{ \xi } ) \geqslant c \| \bm{ x } - \bm{ x }^{ 0 } \|_{ 2 },
	\end{equation*}
	giving (ii).

	(ii) $ \Rightarrow $ (i). For any $ \bm{ u } \in \mathcal{ T }_{ \mathcal{ X } } ( \bm{ x }^{ 0 } ) $, Lemma \ref{lem:recovery} gives $ \bm{ u }^{ h } \to \bm{ u } $ with $ \bm{ x }^{ 0 } + h \bm{ u }^{ h } \in \mathcal{ X } $. Thus,
	\begin{equation*}
		\int_{ \Xi } Z' ( \bm{ x }^{ 0 }, \bm{ \xi }; \bm{ u }, \bm{ 0 } ) \mathbb{ P } ( \text{d} \bm{ \xi } ) \overset{\eqref{eq:bounded-direction-remainder}}{\underset{\eqref{eq:joint-lipschitz}}{=}} \lim_{ h \downarrow 0 } \dfrac{ I ( 0 ) Z ( \bm{ x }^{ 0 } + h \bm{ u }^{ h }, \cdot ) - I ( 0 ) Z ( \bm{ x }^{ 0 }, \cdot ) }{ h } \overset{\text{(ii)}}{\geqslant} c \lim_{ h \downarrow 0 } \| \bm{ u }^{ h } \|_{ 2 } = c \| \bm{ u } \|_{ 2 }.
	\end{equation*}
	Consequently,
	\begin{equation*}
		\Phi ( \bm{ x }^{ 0 }; \bm{ u } ) \overset{\eqref{eq:sharp-minimum-bound}}{\geqslant} \int_{ \Xi } Z' ( \bm{ x }^{ 0 }, \bm{ \xi }; \bm{ u }, \bm{ 0 } ) \mathbb{ P } ( \text{d} \bm{ \xi } ) \geqslant c \| \bm{ u } \|_{ 2 }.
	\end{equation*}
	Hence, $ \Phi ( \bm{ x }^{ 0 }; \cdot ) + \iota_{ \mathcal{ T }_{ \mathcal{ X } } ( \bm{ x }^{ 0 } ) } $ is level--bounded, giving (i) by \cite[Theorem 1.9]{RockafellarWets1998}.

	Finally, (ii) directly implies $ \mathcal{ X }_{ 0 }^{ * } = \{ \bm{ x }^{ 0 } \} $.
\end{proof}

\begin{remark}
	Once a nominal optimal solution $ \bm{ x }^{ 0 } $ has been obtained, by the proof of Lemma \ref{lemma:sharp-minimum}, $ \mathcal{ U }^{ * } ( \bm{ x }^{ 0 } ) $ is nonempty and bounded if and only if there exists $ c > 0 $ such that \eqref{eq:1} holds. Since the integral is continuous and positively homogeneous in $ \bm{ u } $ and $ \{ \bm{ u } \in \mathcal{ T }_{ \mathcal{ X } } ( \bm{ x }^{ 0 } ) : \| \bm{ u } \|_{ 2 } = 1 \} $ is compact, this is equivalent to
	\begin{equation*}
		\bigg\{ \bm{ u } \in \mathcal{ T }_{ \mathcal{ X } } ( \bm{ x }^{ 0 } ) : \int_{ \Xi } Z' ( \bm{ x }^{ 0 }, \bm{ \xi }; \bm{ u }, \bm{ 0 } ) \mathbb{ P } ( \text{d} \bm{ \xi } ) \leqslant 0 \bigg\} = \{ \bm{ 0 } \}.
	\end{equation*}
	Since the integral is positively homogeneous, this condition holds if and only if, for every $ j = 1 $, $ \cdots $, $ n_x $, both systems
	\begin{equation*}
		\begin{cases}
			\bm{ u } \in \mathcal{ T }_{ \mathcal{ X } } ( \bm{ x }^{ 0 } ), \\
			\displaystyle \int_{ \Xi } Z' ( \bm{ x }^{ 0 }, \bm{ \xi }; \bm{ u }, \bm{ 0 } ) \mathbb{ P } ( \text{d} \bm{ \xi } ) \leqslant 0, \\
			u_{ j } \geqslant 1,
		\end{cases}
		\quad
		\begin{cases}
			\bm{ u } \in \mathcal{ T }_{ \mathcal{ X } } ( \bm{ x }^{ 0 } ), \\
			\displaystyle \int_{ \Xi } Z' ( \bm{ x }^{ 0 }, \bm{ \xi }; \bm{ u }, \bm{ 0 } ) \mathbb{ P } ( \text{d} \bm{ \xi } ) \leqslant 0, \\
			u_{ j } \leqslant -1,
		\end{cases}
	\end{equation*}
	are infeasible. Thus, it suffices to check whether all $ 2 n_x $ convex feasibility problems are infeasible, without evaluating $ \Phi $.
\end{remark}

\begin{theorem}[Optimal solution sensitivity]\label{thm:solutions}
	Under Assumptions \ref{ass:base}--\ref{ass:nominal-solution}, fix $ 1 < r \leqslant \infty $ and $ \bm{ x }^{ 0 } \in \mathcal{ X }_{ 0 }^{ * } $. If $ \mathcal{ U }^{ * } ( \bm{ x }^{ 0 } ) \ne \emptyset $ and the set is bounded, then
	\begin{equation*}
		\lim_{ h \downarrow 0 } \sup_{ \bm{ x }^{ h } \in \mathcal{ X }_{ h }^{ * } } \operatorname{dist}_{ 2 } ( \bm{ u }^{ h }, \mathcal{ U }^{ * } ( \bm{ x }^{ 0 } ) ) = 0.
	\end{equation*}
\end{theorem}

\begin{proof}
	By Lemma \ref{lemma:sharp-minimum}, there exists $ c > 0 $ such that, for any $ h > 0 $ and $ \bm{ x }^{ h } \in \mathcal{ X }_{ h }^{ * } $,
	\begin{equation*}
		\begin{aligned}
			c \| \bm{ x }^{ h } - \bm{ x }^{ 0 } \|_{ 2 } & \leqslant I ( 0 ) Z ( \bm{ x }^{ h }, \cdot ) - I ( 0 ) Z ( \bm{ x }^{ 0 }, \cdot ) \overset{\text{Prop \ref{prop:risk-functional-stability}(i)}}{\leqslant} I ( h ) Z ( \bm{ x }^{ h }, \cdot ) - I ( 0 ) Z ( \bm{ x }^{ 0 }, \cdot ) \\
			& \leqslant I ( h ) Z ( \bm{ x }^{ 0 }, \cdot ) - I ( 0 ) Z ( \bm{ x }^{ 0 }, \cdot ) \overset{\text{Prop \ref{prop:risk-functional-stability}(i)}}{\leqslant} L h,
		\end{aligned}
	\end{equation*}
	where $ L > 0 $ is independent of $ h $ and $ \bm{ x }^{ h } $. Thus, $ \bm{ u }^{ h } \in ( \mathcal{ X } - \bm{ x }^{ 0 } ) / h \subseteq \mathcal{T}_{ \mathcal{ X } } ( \bm{ x }^{ 0 } ) $ and
	\begin{equation*}
		\sup_{ \bm{ x }^{ h } \in \mathcal{ X }_{ h }^{ * } } \| \bm{ u }^{ h } \|_{ 2 } \leqslant \dfrac{ L }{ c }, \quad h > 0.
	\end{equation*}
	In particular, $ \bm{ x }^{ h } \to \bm{ x }^{ 0 } $ as $ h \downarrow 0 $ uniformly over $ \bm{ x }^{ h } \in \mathcal{ X }_{ h }^{ * } $.

	For any $ h_k \downarrow 0 $ and $ \bm{ x }^{ h_k } \in \mathcal{ X }_{ h_k }^{ * } $, the preceding uniform bound and the Bolzano--Weierstrass theorem imply that every subsequence of $ \{ \bm{ u }^{ h_k } \}_{ k } $ admits a further subsequence converging to some $ \bm{ u } \in \mathcal{T}_{ \mathcal{ X } } ( \bm{ x }^{ 0 } ) $. Along this subsequence, we have
	\begin{equation*}
		| \Phi ( \bm{ x }^{ 0 }; \bm{ u }^{ h_k } ) - \Phi ( \bm{ x }^{ 0 }; \bm{ u } ) | \overset{\eqref{eq:directional-objective-lipschitz}}{\leqslant} L \| \bm{ u }^{ h_k } - \bm{ u } \|_{ 2 } \to 0.
	\end{equation*}
	Combining this with Proposition \ref{prop:solution-localize}(ii) yields $ \Phi ( \bm{ x }^{ 0 }; \bm{ u } ) = \inf_{ \tilde{ \bm{ u } } \in \mathcal{T}_{ \mathcal{ X } } ( \bm{ x }^{ 0 } ) } \Phi ( \bm{ x }^{ 0 }; \tilde{ \bm{ u } } ) $, so $ \bm{ u } \in \mathcal{ U }^{ * } ( \bm{ x }^{ 0 } ) $. Hence
	\begin{equation*}
		0 \leqslant \operatorname{dist}_{ 2 } ( \bm{ u }^{ h_k }, \mathcal{ U }^{ * } ( \bm{ x }^{ 0 } ) ) \leqslant \| \bm{ u }^{ h_k } - \bm{ u } \|_{ 2 } \to 0.
	\end{equation*}
	Since every subsequence admits a further subsequence satisfying this convergence, the distances converge to zero along the original sequence. Since $ h_k $ and $ \bm{ x }^{ h_k } $ are arbitrary, the result follows.
\end{proof}

\subsection{Second--stage optimal--solution sensitivity}\label{sec:recourse-vector}

Let $ \mathcal{ Y }^{ * } ( \bm{ x }, \bm{ \xi } ) $ denote the set of minimizers of \eqref{eq:primal} at $ ( \bm{ x }, \bm{ \xi } ) $. Fix $ \bm{ x }^{ 0 } \in \mathbb{ R }^{ n_{ x } } $ and $ \bm{ \xi }^{ 0 } \in \mathcal{ H } $, and take $ \bm{ y }^{ 0 } \in \mathcal{ Y }^{ * } ( \bm{ x }^{ 0 }, \bm{ \xi }^{ 0 } ) $. Fix $ \bm{ u } \in \mathbb{ R }^{ n_{ x } } $ and $ \bm{ v } \in \mathcal{ H } $. As in the proof of Theorem \ref{thm:recourse-derivative}, let $ \bm{ b }^{ 0 } := \bm{ b } ( \bm{ x }^{ 0 }, \bm{ \xi }^{ 0 } ) $ and $ \tilde{ \bm{ b } } := R' ( \bm{ x }^{ 0 } ) \bm{ u } + T' ( \bm{ x }^{ 0 } ) [ \bm{ u } ] \bm{ \xi }^{ 0 } + T ( \bm{ x }^{ 0 } ) \bm{ v } $. We write $ \bm{ b } $, $ \bm{ b }^{ k } $, and $ \bm{ b }^{ h } $ analogously for the right--hand sides at $ ( \bm{ x }, \bm{ \xi } ) $, $ ( \bm{ x }^{ k }, \bm{ \xi }^{ k } ) $, and $ ( \bm{ x }^{ h }, \bm{ \xi }^{ h } ) $, respectively. For perturbed decisions $ \bm{ x }^{ h } $ and $ \bm{ y }^{ h } $ with $ h > 0 $, write $ \bm{ u }^{ h } := ( \bm{ x }^{ h } - \bm{ x }^{ 0 } ) / h $ and $ \bm{ w }^{ h } := ( \bm{ y }^{ h } - \bm{ y }^{ 0 } ) / h $. Since $ R $ and $ T $ are affine, whenever $ \bm{ u }^{ h } \to \bm{ u } $ and $ ( \bm{ \xi }^{ h } - \bm{ \xi }^{ 0 } ) / h \to \bm{ v } $ as $ h \downarrow 0 $, we have
\begin{equation}\label{eq:b^h-b^0}
	\dfrac{ \bm{ b }^{ h } - \bm{ b }^{ 0 } }{ h } = R' ( \bm{ x }^{ 0 } ) \bm{ u }^{ h } + T' ( \bm{ x }^{ 0 } ) [ \bm{ u }^{ h } ] \bm{ \xi }^{ 0 } + T ( \bm{ x }^{ h } ) \dfrac{ \bm{ \xi }^{ h } - \bm{ \xi }^{ 0 } }{ h } \to \tilde{ \bm{ b } } \in \mathbb{ R }^{ n_{ b } }.
\end{equation}
The same relation holds along any sequence $ h_k \downarrow 0 $ satisfying the corresponding directional limits.

To analyze second--stage optimal--solution sensitivity, we introduce the following linearized recourse problem:
\begin{equation}\label{eq:recourse-vector-linearized}
	\min \{ \bm{ q }^{ \top } \bm{ w } : \bm{ w } \in \mathcal{ W } ( \bm{ u }, \bm{ v } ) \}.
\end{equation}
Let $ \mathcal{ W } ( \bm{ u }, \bm{ v } ) := \{ \bm{ w } \in \mathbb{ R }^{ n_y } : \bm{ w } \in \mathcal{ T }_{ \mathcal{ K }_{ y } } ( \bm{ y }^{ 0 } ), \ W \bm{ w } - \tilde{ \bm{ b } } \in \mathcal{ T }_{ \mathbb{ R }_{ + }^{ n_{ b } } } ( W \bm{ y }^{ 0 } - \bm{ b }^{ 0 } ) \} $ and $ \mathcal{ W }^{ * } ( \bm{ u }, \bm{ v } ) := \operatorname*{argmin}_{ \bm{ w } \in \mathcal{ W } ( \bm{ u }, \bm{ v } ) } \bm{ q }^{ \top } \bm{ w } \subseteq \mathcal{ W } ( \bm{ u }, \bm{ v } ) $. In particular, $ \mathcal{ W } ( \bm{ 0 }, \bm{ 0 } ) = \{ \bm{ w } \in \mathbb{ R }^{ n_y } : \bm{ w } \in \mathcal{ T }_{ \mathcal{ K }_{ y } } ( \bm{ y }^{ 0 } ), \ W \bm{ w } \in \mathcal{ T }_{ \mathbb{ R }_{ + }^{ n_{ b } } } ( W \bm{ y }^{ 0 } - \bm{ b }^{ 0 } ) \} $ and $ \mathcal{ W }^{ * } ( \bm{ 0 }, \bm{ 0 } ) = \operatorname*{argmin}_{ \bm{ w } \in \mathcal{ W } ( \bm{ 0 }, \bm{ 0 } ) } \bm{ q }^{ \top } \bm{ w } \subseteq \mathcal{ W } ( \bm{ 0 }, \bm{ 0 } ) $.

\begin{lemma}\label{lem:recourse-vector}
	Under Assumption \ref{ass:base}, let $ h_k \downarrow 0 $ and take $ \bm{ y }^{ h_k } \in \mathcal{ Y }^{ * } ( \bm{ x }^{ h_k }, \bm{ \xi }^{ h_k } ) $, where $ \bm{ u }^{ h_k } \to \bm{ u } $ and $ ( \bm{ \xi }^{ h_k } - \bm{ \xi }^{ 0 } ) / h_k \to \bm{ v } $. If $ \bm{ w }^{ h_k } \to \bm{ w } $, then $ \bm{ w } \in \mathcal{ W }^{ * } ( \bm{ u }, \bm{ v } ) $ and $ \bm{ q }^{ \top } \bm{ w } = Z' ( \bm{ x }^{ 0 }, \bm{ \xi }^{ 0 }; \bm{ u }, \bm{ v } ) $.
\end{lemma}

\begin{proof}
	Constraint 1. Since $ \bm{ w } \leftarrow \bm{ w }^{ h_k } \in ( \mathcal{ K }_{ y } - \bm{ y }^{ 0 } ) / h_k \subseteq \mathcal{ T }_{ \mathcal{ K }_{ y } } ( \bm{ y }^{ 0 } ) $ and $ \mathcal{ T }_{ \mathcal{ K }_{ y } } ( \bm{ y }^{ 0 } ) $ is closed, we have $ \bm{ w } \in \mathcal{ T }_{ \mathcal{ K }_{ y } } ( \bm{ y }^{ 0 } ) $.

	Constraint 2. Since $ \bm{ y }^{ h_k } $ and $ \bm{ y }^{ 0 } $ are feasible in \eqref{eq:primal}, we have $ W \bm{ y }^{ h_k } - \bm{ b }^{ h_k } \in \mathbb{ R }_{ + }^{ n_{ b } } $ and $ W \bm{ y }^{ 0 } - \bm{ b }^{ 0 } \in \mathbb{ R }_{ + }^{ n_{ b } } $. It follows that
	\begin{equation*}
		W \bm{ w } - \tilde{ \bm{ b } } \overset{\eqref{eq:b^h-b^0}}{\leftarrow} W \bm{ w }^{ h_k } - \dfrac{ \bm{ b }^{ h_k } - \bm{ b }^{ 0 } }{ h_k } = \dfrac{ ( W \bm{ y }^{ h_k } - \bm{ b }^{ h_k } ) - ( W \bm{ y }^{ 0 } - \bm{ b }^{ 0 } ) }{ h_k } \in \dfrac{ \mathbb{ R }_{ + }^{ n_{ b } } - ( W \bm{ y }^{ 0 } - \bm{ b }^{ 0 } ) }{ h_k } \subseteq \mathcal{ T }_{ \mathbb{ R }_{ + }^{ n_{ b } } } ( W \bm{ y }^{ 0 } - \bm{ b }^{ 0 } ).
	\end{equation*}
	Since $ \mathcal{ T }_{ \mathbb{ R }_{ + }^{ n_{ b } } } ( W \bm{ y }^{ 0 } - \bm{ b }^{ 0 } ) $ is closed, we obtain $ W \bm{ w } - \tilde{ \bm{ b } } \in \mathcal{ T }_{ \mathbb{ R }_{ + }^{ n_{ b } } } ( W \bm{ y }^{ 0 } - \bm{ b }^{ 0 } ) $. Thus $ \bm{ w } $ is feasible in \eqref{eq:recourse-vector-linearized}.

	Result 1. Since $ \bm{ y }^{ h_k } \in \mathcal{ Y }^{ * } ( \bm{ x }^{ h_k }, \bm{ \xi }^{ h_k } ) $ and $ \bm{ y }^{ 0 } \in \mathcal{ Y }^{ * } ( \bm{ x }^{ 0 }, \bm{ \xi }^{ 0 } ) $, we have $ \bm{ q }^{ \top } \bm{ y }^{ h_k } = Z ( \bm{ x }^{ h_k }, \bm{ \xi }^{ h_k } ) $ and $ \bm{ q }^{ \top } \bm{ y }^{ 0 } = Z ( \bm{ x }^{ 0 }, \bm{ \xi }^{ 0 } ) $. By Theorem \ref{thm:recourse-derivative} (ii) and \eqref{eq:joint-lipschitz}, we obtain
	\begin{equation*}
		\bm{ q }^{ \top } \bm{ w } \leftarrow \bm{ q }^{ \top } \bm{ w }^{ h_k } = \dfrac{ Z ( \bm{ x }^{ h_k }, \bm{ \xi }^{ h_k } ) - Z ( \bm{ x }^{ 0 }, \bm{ \xi }^{ 0 } ) }{ h_k } \to Z' ( \bm{ x }^{ 0 }, \bm{ \xi }^{ 0 }; \bm{ u }, \bm{ v } ).
	\end{equation*}

	Result 2. For any $ \bm{ \pi }^{ 0 } \in \Pi ( \bm{ x }^{ 0 }, \bm{ \xi }^{ 0 } ) $, strong duality in \eqref{eq:recourse} gives $ \bm{ q }^{ \top } \bm{ y }^{ 0 } = Z ( \bm{ x }^{ 0 }, \bm{ \xi }^{ 0 } ) = ( \bm{ \pi }^{ 0 } )^{ \top } \bm{ b }^{ 0 } $ and the complementary slackness conditions give $ ( \bm{ q } - W^{ \top } \bm{ \pi }^{ 0 } )^{ \top } \bm{ y }^{ 0 } = 0 $, $ ( \bm{ \pi }^{ 0 } )^{ \top } ( W \bm{ y }^{ 0 } - \bm{ b }^{ 0 } ) = 0 $. For any feasible $ \tilde{ \bm{ w } } $ in \eqref{eq:recourse-vector-linearized}, since $ \bm{ \pi }^{ 0 } $ is dual feasible, the complementary slackness conditions and the tangent constraints imply $ ( \bm{ q } - W^{ \top } \bm{ \pi }^{ 0 } )^{ \top } \tilde{ \bm{ w } } \geqslant 0 $ and $ ( \bm{ \pi }^{ 0 } )^{ \top } ( W \tilde{ \bm{ w } } - \tilde{ \bm{ b } } ) \geqslant 0 $. Consequently,
	\begin{equation*}
		\bm{ q }^{ \top } \tilde{ \bm{ w } } = ( \bm{ q } - W^{ \top } \bm{ \pi }^{ 0 } )^{ \top } \tilde{ \bm{ w } } + ( \bm{ \pi }^{ 0 } )^{ \top } W \tilde{ \bm{ w } } \geqslant ( \bm{ \pi }^{ 0 } )^{ \top } W \tilde{ \bm{ w } } \geqslant ( \bm{ \pi }^{ 0 } )^{ \top } \tilde{ \bm{ b } }.
	\end{equation*}
	Maximizing over $ \Pi ( \bm{ x }^{ 0 }, \bm{ \xi }^{ 0 } ) $ and using Theorem \ref{thm:recourse-derivative} (i) yields $ \bm{ q }^{ \top } \tilde{ \bm{ w } } \geqslant Z' ( \bm{ x }^{ 0 }, \bm{ \xi }^{ 0 }; \bm{ u }, \bm{ v } ) = \bm{ q }^{ \top } \bm{ w } $. Hence $ \bm{ w } \in \mathcal{ W }^{ * } ( \bm{ u }, \bm{ v } ) $.
\end{proof}

Notice that $ \bm{ 0 } \in \mathcal{ W } ( \bm{ 0 }, \bm{ 0 } ) $. For any sequence $ h_k \downarrow 0 $, applying Lemma \ref{lem:recourse-vector} with $ \bm{ u } = \bm{ 0 } $, $ \bm{ v } = \bm{ 0 } $, $ \bm{ x }^{ h_k } = \bm{ x }^{ 0 } $, $ \bm{ \xi }^{ h_k } = \bm{ \xi }^{ 0 } $, and $ \bm{ y }^{ h_k } = \bm{ y }^{ 0 } $ gives $ \bm{ 0 } \in \mathcal{ W }^{ * } ( \bm{ 0 }, \bm{ 0 } ) $. We next establish quantitative stability of second--stage optimal solutions.
\begin{proposition}[Quantitative stability of second--stage optimal solutions]\label{prop:recourse-stability}
	Under Assumption \ref{ass:base}, suppose that $ \mathcal{ W }^{ * } ( \bm{ 0 }, \bm{ 0 } ) = \{ \bm{ 0 } \} $. Then there exists $ L > 0 $ such that, for every $ \bm{ x } \in \mathbb{ R }^{ n_{ x } } $ and $ \bm{ \xi } \in \mathcal{ H } $, $ \mathcal{ Y }^{ * } ( \bm{ x }, \bm{ \xi } ) $ is nonempty and compact, and every $ \bm{ y } \in \mathcal{ Y }^{ * } ( \bm{ x }, \bm{ \xi } ) $ satisfies
	\begin{equation*}
		\| \bm{ y } - \bm{ y }^{ 0 } \|_{ 2 } \leqslant L \| \bm{ b } - \bm{ b }^{ 0 } \|_{ 2 }.
	\end{equation*}
\end{proposition}

\begin{proof}
	Since $ \bm{ y }^{ 0 } \in \mathcal{ Y }^{ * } ( \bm{ x }^{ 0 }, \bm{ \xi }^{ 0 } ) $, we have $ \bm{ y }^{ 0 } \in \mathcal{ K }_{ y } $, $ W \bm{ y }^{ 0 } \geqslant \bm{ b }^{ 0 } $, and $ \bm{ q }^{ \top } \bm{ y }^{ 0 } = Z ( \bm{ x }^{ 0 }, \bm{ \xi }^{ 0 } ) $.

	We first claim that there exists $ L \geqslant 1 $ such that, for every $ \bm{ x } \in \mathbb{ R }^{ n_{ x } } $ and $ \bm{ \xi } \in \mathcal{ H } $ and every feasible $ \bm{ y } $ at $ ( \bm{ x }, \bm{ \xi } ) $,
	\begin{equation}\label{eq:recourse-vector-feasible-bound}
		\| \bm{ y } - \bm{ y }^{ 0 } \|_{ 2 } \leqslant L ( | \bm{ q }^{ \top } \bm{ y } - Z ( \bm{ x }^{ 0 }, \bm{ \xi }^{ 0 } ) | + \| \bm{ b } - \bm{ b }^{ 0 } \|_{ 2 } ).
	\end{equation}
	Otherwise, for each $ k \geqslant 1 $, the estimate fails for $ L = k $, so there exist $ \bm{ x }^{ k } \in \mathbb{ R }^{ n_{ x } } $, $ \bm{ \xi }^{ k } \in \mathcal{ H } $, and $ \bm{ y }^{ k } \in \mathcal{ K }_{ y } $ with $ W \bm{ y }^{ k } \geqslant \bm{ b }^{ k } $ and $ \bm{ y }^{ k } \ne \bm{ y }^{ 0 } $ such that
	\begin{equation}\label{eq:fangsuo}
		0 \leqslant \max \bigg\{ \dfrac{ | \bm{ q }^{ \top } ( \bm{ y }^{ k } - \bm{ y }^{ 0 } ) | }{ \| \bm{ y }^{ k } - \bm{ y }^{ 0 } \|_{ 2 } }, \dfrac{ \| \bm{ b }^{ k } - \bm{ b }^{ 0 } \|_{ 2 } }{ \| \bm{ y }^{ k } - \bm{ y }^{ 0 } \|_{ 2 } } \bigg\} \leqslant \dfrac{ | \bm{ q }^{ \top } ( \bm{ y }^{ k } - \bm{ y }^{ 0 } ) | + \| \bm{ b }^{ k } - \bm{ b }^{ 0 } \|_{ 2 } }{ \| \bm{ y }^{ k } - \bm{ y }^{ 0 } \|_{ 2 } } < \dfrac{ 1 }{ k } \to 0.
	\end{equation}
	Let $ \bm{ w }^{ k } := ( \bm{ y }^{ k } - \bm{ y }^{ 0 } ) / \| \bm{ y }^{ k } - \bm{ y }^{ 0 } \|_{ 2 } \in ( \mathcal{ K }_{ y } - \bm{ y }^{ 0 } ) / \| \bm{ y }^{ k } - \bm{ y }^{ 0 } \|_{ 2 } \subseteq \mathcal{ T }_{ \mathcal{ K }_{ y } } ( \bm{ y }^{ 0 } ) $ with $ \| \bm{ w }^{ k } \|_{ 2 } = 1 $.

	Constraint 1. The Bolzano--Weierstrass theorem and closedness of the tangent cone give a subsequence $ \bm{ w }^{ k } \to \bm{ w } \in \mathcal{ T }_{ \mathcal{ K }_{ y } } ( \bm{ y }^{ 0 } ) $ with $ \| \bm{ w } \|_{ 2 } = 1 $.

	Constraint 2. Meanwhile,
	\begin{equation*}
		W \bm{ w } \leftarrow W \bm{ w }^{ k } - \dfrac{ \bm{ b }^{ k } - \bm{ b }^{ 0 } }{ \| \bm{ y }^{ k } - \bm{ y }^{ 0 } \|_{ 2 } } = \dfrac{ ( W \bm{ y }^{ k } - \bm{ b }^{ k } ) - ( W \bm{ y }^{ 0 } - \bm{ b }^{ 0 } ) }{ \| \bm{ y }^{ k } - \bm{ y }^{ 0 } \|_{ 2 } } \in \dfrac{ \mathbb{ R }_{ + }^{ n_{ b } } - ( W \bm{ y }^{ 0 } - \bm{ b }^{ 0 } ) }{ \| \bm{ y }^{ k } - \bm{ y }^{ 0 } \|_{ 2 } } \subseteq \mathcal{ T }_{ \mathbb{ R }_{ + }^{ n_{ b } } } ( W \bm{ y }^{ 0 } - \bm{ b }^{ 0 } ).
	\end{equation*}
	By \eqref{eq:fangsuo} and $ \bm{ w }^{ k } \to \bm{ w } $ and the closedness of the tangent cone, we obtain $ W \bm{ w } \in \mathcal{ T }_{ \mathbb{ R }_{ + }^{ n_{ b } } } ( W \bm{ y }^{ 0 } - \bm{ b }^{ 0 } ) $.

	Thus, $ \bm{ w } \in \mathcal{ W } ( \bm{ 0 }, \bm{ 0 } ) $. By \eqref{eq:fangsuo} and $ \bm{ w }^{ k } \to \bm{ w } $, we have $ \bm{ q }^{ \top } \bm{ w } = 0 $. Since $ \bm{ 0 } \in \mathcal{ W }^{ * } ( \bm{ 0 }, \bm{ 0 } ) $, it follows that $ \bm{ w } \in \mathcal{ W }^{ * } ( \bm{ 0 }, \bm{ 0 } ) = \{ \bm{ 0 } \} $, contradicting $ \| \bm{ w } \|_{ 2 } = 1 $. Hence, \eqref{eq:recourse-vector-feasible-bound} holds.

	Fix any $ \bm{ x } \in \mathbb{ R }^{ n_{ x } } $ and $ \bm{ \xi } \in \mathcal{ H } $. By \eqref{eq:primal} and \eqref{eq:recourse}, $ Z ( \bm{ x }, \bm{ \xi } ) \in \mathbb{ R } $. Consider the nonempty closed set $ \{ \bm{ y } \in \mathcal{ K }_{ y } : W \bm{ y } \geqslant \bm{ b }, \ \bm{ q }^{ \top } \bm{ y } \leqslant Z ( \bm{ x }, \bm{ \xi } ) + 1 \} $ (take $ \varepsilon = 1 $). Thus, for every $ \bm{ y } $ in this set, \eqref{eq:recourse-vector-feasible-bound} yields
	\begin{equation*}
		\| \bm{ y } - \bm{ y }^{ 0 } \|_{ 2 } \leqslant L ( | Z ( \bm{ x }, \bm{ \xi } ) - Z ( \bm{ x }^{ 0 }, \bm{ \xi }^{ 0 } ) | + 1 + \| \bm{ b } - \bm{ b }^{ 0 } \|_{ 2 } ) \overset{\eqref{eq:recourse-global-lipschitz}}{\leqslant} L ( 1 + L ) ( 1 + \| \bm{ b } - \bm{ b }^{ 0 } \|_{ 2 } ),
	\end{equation*}
	which shows that the set is bounded, hence compact, and the infimum over it remains $ Z ( \bm{ x }, \bm{ \xi } ) $. By the Weierstrass theorem, $ \mathcal{ Y }^{ * } ( \bm{ x }, \bm{ \xi } ) \ne \emptyset $.

	For any $ \bm{ y } \in \mathcal{ Y }^{ * } ( \bm{ x }, \bm{ \xi } ) $, we have
	\begin{equation*}
		\| \bm{ y } - \bm{ y }^{ 0 } \|_{ 2 } \overset{\eqref{eq:recourse-vector-feasible-bound}}{\leqslant} L ( | Z ( \bm{ x }, \bm{ \xi } ) - Z ( \bm{ x }^{ 0 }, \bm{ \xi }^{ 0 } ) | + \| \bm{ b } - \bm{ b }^{ 0 } \|_{ 2 } ) \overset{\eqref{eq:recourse-global-lipschitz}}{\leqslant} L ( 1 + L ) \| \bm{ b } - \bm{ b }^{ 0 } \|_{ 2 }.
	\end{equation*}
	The set $ \mathcal{ Y }^{ * } ( \bm{ x }, \bm{ \xi } ) $ is closed and bounded, hence compact, and the stated estimate holds (enlarging $ L $ if necessary).
\end{proof}

\begin{theorem}[Joint sensitivity of second--stage optimal solutions]\label{thm:recourse-vector}
	Under Assumption \ref{ass:base}, suppose that $ \mathcal{ W }^{ * } ( \bm{ u }, \bm{ v } ) $ is nonempty and bounded. Let $ \bm{ x }^{ h } $ and $ \bm{ \xi }^{ h } $ satisfy $ \bm{ u }^{ h } \to \bm{ u } $ and $ ( \bm{ \xi }^{ h } - \bm{ \xi }^{ 0 } ) / h \to \bm{ v } $ as $ h \downarrow 0 $. For all sufficiently small $ h > 0 $, $ \mathcal{ Y }^{ * } ( \bm{ x }^{ h }, \bm{ \xi }^{ h } ) $ is nonempty and compact. Moreover,
	\begin{equation*}
		\lim_{ h \downarrow 0 } \sup_{ \bm{ y }^{ h } \in \mathcal{ Y }^{ * } ( \bm{ x }^{ h }, \bm{ \xi }^{ h } ) } \operatorname{dist}_{ 2 } ( \bm{ w }^{ h }, \mathcal{ W }^{ * } ( \bm{ u }, \bm{ v } ) ) = 0.
	\end{equation*}
	Every $ \bm{ w } \in \mathcal{ W }^{ * } ( \bm{ u }, \bm{ v } ) $ satisfies $ \bm{ q }^{ \top } \bm{ w } = Z' ( \bm{ x }^{ 0 }, \bm{ \xi }^{ 0 }; \bm{ u }, \bm{ v } ) $.
\end{theorem}

\begin{proof}
	We first claim that $ \mathcal{ W }^{ * } ( \bm{ 0 }, \bm{ 0 } ) = \{ \bm{ 0 } \} $. Otherwise, $ \mathcal{ W }^{ * } ( \bm{ 0 }, \bm{ 0 } ) \ne \{ \bm{ 0 } \} $. Since $ \bm{ 0 } \in \mathcal{ W }^{ * } ( \bm{ 0 }, \bm{ 0 } ) $, there exists $ \tilde{ \bm{ w } } \in \mathcal{ W }^{ * } ( \bm{ 0 }, \bm{ 0 } ) $ with $ \| \tilde{ \bm{ w } } \|_{ 2 } = 1 $ ($ \mathcal{ W } ( \bm{ 0 }, \bm{ 0 } ) $ is a cone) and $ \bm{ q }^{ \top } \tilde{ \bm{ w } } = 0 $. Choose $ \bm{ w } \in \mathcal{ W }^{ * } ( \bm{ u }, \bm{ v } ) $ and consider $ \bm{ w } + t \tilde{ \bm{ w } } $ for $ t \geqslant 0 $. It is easy to check that $ \bm{ w } + t \tilde{ \bm{ w } } \in \mathcal{ W } ( \bm{ u }, \bm{ v } ) $ and $ \bm{ q }^{ \top } ( \bm{ w } + t \tilde{ \bm{ w } } ) = \bm{ q }^{ \top } \bm{ w } $, and thus $ \{ \bm{ w } + t \tilde{ \bm{ w } } : t \geqslant 0 \} \subseteq \mathcal{ W }^{ * } ( \bm{ u }, \bm{ v } ) $. However, $ \| \bm{ w } + t \tilde{ \bm{ w } } \|_{ 2 } \geqslant t \| \tilde{ \bm{ w } } \|_{ 2 } - \| \bm{ w } \|_{ 2 } = t - \| \bm{ w } \|_{ 2 } \to \infty $, contradicting the assumption that $ \mathcal{ W }^{ * } ( \bm{ u }, \bm{ v } ) $ is bounded. Hence $ \mathcal{ W }^{ * } ( \bm{ 0 }, \bm{ 0 } ) = \{ \bm{ 0 } \} $.

	By Proposition \ref{prop:recourse-stability}, $ \mathcal{ Y }^{ * } ( \bm{ x }^{ h }, \bm{ \xi }^{ h } ) $ is nonempty and compact. For suitable $ L > 0 $ and $ h_{ 0 } > 0 $, every $ \bm{ y }^{ h } \in \mathcal{ Y }^{ * } ( \bm{ x }^{ h }, \bm{ \xi }^{ h } ) $ satisfies
	\begin{equation*}
		\| \bm{ y }^{ h } - \bm{ y }^{ 0 } \|_{ 2 } \overset{\text{Prop \ref{prop:recourse-stability}}}{\leqslant} L \| \bm{ b }^{ h } - \bm{ b }^{ 0 } \|_{ 2 } \overset{\eqref{eq:b^h-b^0}}{\leqslant} L^{ 2 } h, \quad 0 < h < h_{ 0 }.
	\end{equation*}
	After enlarging $ L $ if necessary so that $ \| \bm{ y }^{ h } - \bm{ y }^{ 0 } \|_{ 2 } \leqslant L h $, taking the supremum over $ \bm{ y }^{ h } \in \mathcal{ Y }^{ * } ( \bm{ x }^{ h }, \bm{ \xi }^{ h } ) $ yields
	\begin{equation*}
		\sup_{ \bm{ y }^{ h } \in \mathcal{ Y }^{ * } ( \bm{ x }^{ h }, \bm{ \xi }^{ h } ) } \| \bm{ y }^{ h } - \bm{ y }^{ 0 } \|_{ 2 } \leqslant L h = O ( h ).
	\end{equation*}

	Suppose that the stated supremum convergence fails. Then there exist $ \varepsilon_0 > 0 $, $ h_k \downarrow 0 $ in $ ( 0, h_{ 0 } ) $, and $ \bm{ y }^{ h_k } \in \mathcal{ Y }^{ * } ( \bm{ x }^{ h_k }, \bm{ \xi }^{ h_k } ) $ such that $ \operatorname{dist}_{ 2 } ( \bm{ w }^{ h_k }, \mathcal{ W }^{ * } ( \bm{ u }, \bm{ v } ) ) \geqslant \varepsilon_0 $. By the preceding uniform bound, $ \| \bm{ w }^{ h_k } \|_{ 2 } \leqslant L $. The Bolzano--Weierstrass theorem gives a subsequence $ \bm{ w }^{ h_k } \to \bm{ w } \in \mathcal{ W }^{ * } ( \bm{ u }, \bm{ v } ) $ by Lemma \ref{lem:recourse-vector}. Hence
	\begin{equation*}
		0 < \varepsilon_0 \leqslant \operatorname{dist}_{ 2 } ( \bm{ w }^{ h_k }, \mathcal{ W }^{ * } ( \bm{ u }, \bm{ v } ) ) \leqslant \| \bm{ w }^{ h_k } - \bm{ w } \|_{ 2 } \to 0,
	\end{equation*}
	a contradiction. The final assertion follows from Lemma \ref{lem:recourse-vector} by applying the preceding boundedness and subsequence argument independently of the contradiction hypothesis.
\end{proof}

\begin{remark}
	Under Assumption \ref{ass:base}, given $ \bm{ y }^{ 0 } \in \mathcal{ Y }^{ * } ( \bm{ x }^{ 0 }, \bm{ \xi }^{ 0 } ) $, $ \mathcal{ W }^{ * } ( \bm{ u }, \bm{ v } ) $ is nonempty and bounded if and only if $ \mathcal{ W }^{ * } ( \bm{ 0 }, \bm{ 0 } ) = \{ \bm{ 0 } \} $. The necessity follows from the proof of Theorem \ref{thm:recourse-vector}. To prove the sufficiency, suppose that $ \mathcal{ W }^{ * } ( \bm{ 0 }, \bm{ 0 } ) = \{ \bm{ 0 } \} $. For any $ h_k \downarrow 0 $, take $ \bm{ x }^{ h_k } = \bm{ x }^{ 0 } + h_k \bm{ u } $ and $ \bm{ \xi }^{ h_k } = \bm{ \xi }^{ 0 } + h_k \bm{ v } $. By Proposition \ref{prop:recourse-stability}, for each $ k $, there exists $ \bm{ y }^{ h_k } \in \mathcal{ Y }^{ * } ( \bm{ x }^{ h_k }, \bm{ \xi }^{ h_k } ) $ such that
	\begin{equation*}
		\| \bm{ w }^{ h_k } \|_{ 2 } \leqslant L \dfrac{ \| \bm{ b }^{ h_k } - \bm{ b }^{ 0 } \|_{ 2 } }{ h_k } = O ( 1 ).
	\end{equation*}
	The Bolzano--Weierstrass theorem and Lemma \ref{lem:recourse-vector} imply that $ \{ \bm{ w }^{ h_k } \}_{ k } $ admits a subsequence converging to some $ \bm{ w } \in \mathcal{ W }^{ * } ( \bm{ u }, \bm{ v } ) $. Hence $ \mathcal{ W }^{ * } ( \bm{ u }, \bm{ v } ) $ is nonempty.

	If $ \mathcal{ W }^{ * } ( \bm{ u }, \bm{ v } ) $ were unbounded, there would exist $ \bm{ w }^{ k } \in \mathcal{ W }^{ * } ( \bm{ u }, \bm{ v } ) $ with $ \| \bm{ w }^{ k } \|_{ 2 } \to \infty $. Along a subsequence,
	\begin{equation*}
		\dfrac{ \bm{ w }^{ k } }{ \| \bm{ w }^{ k } \|_{ 2 } } \to \bm{ w } \in \mathcal{ T }_{ \mathcal{ K }_{ y } } ( \bm{ y }^{ 0 } ), \quad \| \bm{ w } \|_{ 2 } = 1,
	\end{equation*}
	and
	\begin{equation*}
		\dfrac{ W \bm{ w }^{ k } - \tilde{ \bm{ b } } }{ \| \bm{ w }^{ k } \|_{ 2 } } \to W \bm{ w } \in \mathcal{ T }_{ \mathbb{ R }_{ + }^{ n_b } } ( W \bm{ y }^{ 0 } - \bm{ b }^{ 0 } ), \quad \bm{ q }^{ \top } \bm{ w } = \lim_{ k \to \infty } \dfrac{ \bm{ q }^{ \top } \bm{ w }^{ k } }{ \| \bm{ w }^{ k } \|_{ 2 } } = 0.
	\end{equation*}
	Thus, $ \bm{ w } \in \mathcal{ W }^{ * } ( \bm{ 0 }, \bm{ 0 } ) $ and $ \| \bm{ w } \|_{ 2 } = 1 $, contradicting $ \mathcal{ W }^{ * } ( \bm{ 0 }, \bm{ 0 } ) = \{ \bm{ 0 } \} $.

	Since $ \mathcal{ W } ( \bm{ 0 }, \bm{ 0 } ) $ is a closed convex cone and $ \bm{ 0 } \in \mathcal{ W }^{ * } ( \bm{ 0 }, \bm{ 0 } ) $, the condition $ \mathcal{ W }^{ * } ( \bm{ 0 }, \bm{ 0 } ) = \{ \bm{ 0 } \} $ holds if and only if, for every $ j = 1 $, $ \cdots $, $ n_y $, both systems
	\begin{equation*}
		\begin{cases}
			\bm{ w } \in \mathcal{ W } ( \bm{ 0 }, \bm{ 0 } ), \\
			\bm{ q }^{ \top } \bm{ w } = 0, \\
			w_{ j } \geqslant 1,
		\end{cases}
		\quad
		\begin{cases}
			\bm{ w } \in \mathcal{ W } ( \bm{ 0 }, \bm{ 0 } ), \\
			\bm{ q }^{ \top } \bm{ w } = 0, \\
			w_{ j } \leqslant -1,
		\end{cases}
	\end{equation*}
	are infeasible. Thus, it suffices to check whether all $ 2 n_y $ convex feasibility problems are infeasible, independently of $ \bm{ u } $ and $ \bm{ v } $.
\end{remark}

Theorem \ref{thm:recourse-vector} gives scenario--wise sensitivity of second--stage optimal solutions, complementing the recourse--value result in Theorem \ref{thm:recourse-derivative} (i). We combine this with the first--stage solution sensitivity in Theorem \ref{thm:solutions} and impose uniform integrability of the recourse--policy difference quotients to obtain convergence of the integrated distances.

\begin{assumption}[Uniform integrability]\label{ass:recourse-uniform-integrability}
	Fix $ 1 < r \leqslant \infty $, $ \bm{ x }^{ 0 } \in \mathcal{ X }_{ 0 }^{ * } $, and $ \gamma \in \Gamma_{ \mathcal{ T }_{ \Xi } } ( \mathbb{ P } ) $. Let $ \bm{ y }^{ 0 } ( \cdot ) $ be a Borel measurable selection of $ \mathcal{ Y }^{ * } ( \bm{ x }^{ 0 }, \cdot ) $. Suppose that there exists $ h_{ 0 } > 0 $ such that the family
	\begin{equation*}
		\bigg\{ \bigg\| \frac{ \bm{ y }^{ h } ( \bm{ \xi } + h \bm{ v }^{ h } ( \bm{ \xi }, \bm{ v } ) ) - \bm{ y }^{ 0 } ( \bm{ \xi } ) }{ h } \bigg\|_{ 2 } : 0 < h < h_{ 0 }, \ \bm{ x }^{ h } \in \mathcal{ X }_{ h }^{ * }, \ \bm{ y }^{ h } ( \cdot ) \in \mathcal{ Y }^{ * } ( \bm{ x }^{ h }, \cdot ) \text{ is Borel measurable } \bigg\}
	\end{equation*}
	is uniformly integrable with respect to $ \gamma $, where $ \bm{ v }^{ h } $ is given by Lemma \ref{lem:recovery}.
\end{assumption}

For $ h > 0 $, $ \bm{ x }^{ h } \in \mathcal{ X }_{ h }^{ * } $, and each Borel measurable selection $ \bm{ y }^{ h } ( \cdot ) $ of $ \mathcal{ Y }^{ * } ( \bm{ x }^{ h }, \cdot ) $, write $ \bm{ w }^{ h } ( \bm{ \xi }, \bm{ v } ) := ( \bm{ y }^{ h } ( \bm{ \xi } + h \bm{ v }^{ h } ( \bm{ \xi }, \bm{ v } ) ) - \bm{ y }^{ 0 } ( \bm{ \xi } ) ) / h $. For the following theorem, $ \mathcal{ W }_{ \bm{ \xi } }^{ * } ( \bm{ u }, \bm{ v } ) $ is evaluated at $ ( \bm{ x }^{ 0 }, \bm{ \xi }, \bm{ y }^{ 0 } ( \bm{ \xi } ) ) $ for each $ ( \bm{ \xi }, \bm{ v } ) $, as in \eqref{eq:recourse-vector-linearized}.

\begin{theorem}[Joint sensitivity of optimal recourse policies]\label{thm:recourse-policy}
	Under Assumptions \ref{ass:base}--\ref{ass:nominal-solution}, fix $ 1 < r \leqslant \infty $, $ \bm{ x }^{ 0 } \in \mathcal{ X }_{ 0 }^{ * } $, and $ \gamma \in \Gamma_{ \mathcal{ T }_{ \Xi } } ( \mathbb{ P } ) $. Suppose that Assumption \ref{ass:recourse-uniform-integrability} holds for these choices, $ \mathcal{ U }^{ * } ( \bm{ x }^{ 0 } ) $ is nonempty and bounded, and $ \mathcal{ W }_{ \bm{ \xi } }^{ * } ( \bm{ u }, \bm{ v } ) $ is nonempty and bounded for every $ \bm{ u } \in \mathcal{ U }^{ * } ( \bm{ x }^{ 0 } ) $ and $ \gamma $--a.s. $ ( \bm{ \xi }, \bm{ v } ) $. Then
	\begin{equation}\label{eq:recourse-policy-direction}
		\lim_{ h \downarrow 0 } \sup_{ \substack{ \bm{ x }^{ h } \in \mathcal{ X }_{ h }^{ * } \\ \bm{ y }^{ h } ( \cdot ) \in \mathcal{ Y }^{ * } ( \bm{ x }^{ h }, \cdot ) } } \inf_{ \bm{ u } \in \mathcal{ U }^{ * } ( \bm{ x }^{ 0 } ) } \bigg\{ \| \bm{ u }^{ h } - \bm{ u } \|_{ 2 } + \int_{ \Xi \times \mathcal{ H } } \operatorname{dist}_{ 2 } ( \bm{ w }^{ h } ( \bm{ \xi }, \bm{ v } ), \mathcal{ W }_{ \bm{ \xi } }^{ * } ( \bm{ u }, \bm{ v } ) ) \gamma ( \text{d} \bm{ \xi }, \text{d} \bm{ v } ) \bigg\} = 0.
	\end{equation}
	The supremum is taken over Borel measurable selections $ \bm{ y }^{ h } ( \cdot ) $ of $ \mathcal{ Y }^{ * } ( \bm{ x }^{ h }, \cdot ) $.
\end{theorem}

\begin{proof}
	First justify measurability of $ \bm{ y }^{ h } ( \cdot ) : \Xi \to \mathbb{ R }^{ n_y } $. By the proof of Theorem \ref{thm:recourse-vector} and Proposition \ref{prop:recourse-stability}, $ \mathcal{ Y }^{ * } ( \bm{ x }, \bm{ \xi } ) $ is nonempty for every $ ( \bm{ x }, \bm{ \xi } ) \in \mathbb{ R }^{ n_x } \times \mathcal{ H } $. For every fixed $ \bm{ x } $, \cite[Theorem 14.36]{RockafellarWets1998} applied to the constraint system defining $ \mathcal{ Y }^{ * } ( \bm{ x }, \cdot ) $ yields a Borel measurable selection.

	Next establish the measurability of the distance functions in \eqref{eq:recourse-policy-direction}. For each fixed $ \bm{ u } \in \mathcal{ U }^{ * } ( \bm{ x }^{ 0 } ) $, the tangent--cone mappings $ \bm{ \xi } \mapsto \mathcal{ T }_{ \mathcal{ K }_{ y } } ( \bm{ y }^{ 0 } ( \bm{ \xi } ) ) $ and $ \bm{ \xi } \mapsto \mathcal{ T }_{ \mathbb{ R }_{ + }^{ n_{ b } } } ( W \bm{ y }^{ 0 } ( \bm{ \xi } ) - \bm{ b } ( \bm{ x }^{ 0 }, \bm{ \xi } ) ) $ in \eqref{eq:recourse-vector-linearized} are measurable by \cite[Theorem 14.26]{RockafellarWets1998}. On the full--measure set where Theorem \ref{thm:recourse-vector} applies, $ \mathcal{ W }_{ \bm{ \xi } }^{ * } ( \bm{ u }, \bm{ v } ) $ consists of the directions satisfying the two tangent--cone constraints and $ \bm{ q }^{ \top } \bm{ w } = Z' ( \bm{ x }^{ 0 }, \bm{ \xi }; \bm{ u }, \bm{ v } ) $. Since $ \tilde{ \bm{ b } } $ and $ Z' $ are Borel measurable, \cite[Theorem 14.36]{RockafellarWets1998} shows that this multifunction is measurable and closed--valued. The distance functions are therefore Borel measurable by \cite[Theorem 14.3(j)]{RockafellarWets1998} and continuity in the point argument.

	Suppose that \eqref{eq:recourse-policy-direction} fails. Then there exist $ \varepsilon_{ 0 } > 0 $, $ h_k \downarrow 0 $, $ \bm{ x }^{ h_k } \in \mathcal{ X }_{ h_k }^{ * } $, and Borel measurable selections $ \bm{ y }^{ h_k } ( \cdot ) \in \mathcal{ Y }^{ * } ( \bm{ x }^{ h_k }, \cdot ) $ such that the infimum in \eqref{eq:recourse-policy-direction} is at least $ \varepsilon_{ 0 } $ for every $ k $. By Theorem \ref{thm:solutions} and its proof, the sequence $ \{ \bm{ u }^{ h_k } \}_{ k } $ is bounded and $ \operatorname{dist}_{ 2 } ( \bm{ u }^{ h_k }, \mathcal{ U }^{ * } ( \bm{ x }^{ 0 } ) ) \to 0 $. By the Bolzano--Weierstrass theorem, along a subsequence, $ \bm{ u }^{ h_k } \to \bm{ u } \in \mathcal{ U }^{ * } ( \bm{ x }^{ 0 } ) $.

	For $ \gamma $--a.s. $ ( \bm{ \xi }, \bm{ v } ) $, Lemma \ref{lem:recovery} gives $ \bm{ \xi } + h_k \bm{ v }^{ h_k } ( \bm{ \xi }, \bm{ v } ) \in \Xi $ and $ \bm{ v }^{ h_k } ( \bm{ \xi }, \bm{ v } ) \to \bm{ v } $. Consequently, \eqref{eq:b^h-b^0} with $ \bm{ \xi }^{ 0 } = \bm{ \xi } $ and $ \bm{ \xi }^{ h_k } = \bm{ \xi } + h_k \bm{ v }^{ h_k } ( \bm{ \xi }, \bm{ v } ) $ yields $ ( \bm{ b }^{ h_k } - \bm{ b }^{ 0 } ) / h_k \to \tilde{ \bm{ b } } $ $ \gamma $--a.s. Since $ \mathcal{ W }_{ \bm{ \xi } }^{ * } ( \bm{ u }, \bm{ v } ) $ is nonempty and bounded, Theorem \ref{thm:recourse-vector} gives
	\begin{equation}\label{eq:recourse-policy-as-convergence}
		\operatorname{dist}_{ 2 } ( \bm{ w }^{ h_k } ( \bm{ \xi }, \bm{ v } ), \mathcal{ W }_{ \bm{ \xi } }^{ * } ( \bm{ u }, \bm{ v } ) ) \to 0, \quad \gamma\text{--a.s.}
	\end{equation}
	The triangle inequality, the preceding almost sure convergence, and Assumption \ref{ass:recourse-uniform-integrability} give
	\begin{equation*}
		\begin{aligned}
			\int_{ \Xi \times \mathcal{ H } } \operatorname{dist}_{ 2 } ( \bm{ 0 }, \mathcal{ W }_{ \bm{ \xi } }^{ * } ( \bm{ u }, \bm{ v } ) ) \gamma ( \text{d} \bm{ \xi }, \text{d} \bm{ v } ) & \leqslant \int_{ \Xi \times \mathcal{ H } } \liminf_{ k \to \infty } \bigg[ \| \bm{ w }^{ h_k } ( \bm{ \xi }, \bm{ v } ) \|_{ 2 } + \operatorname{dist}_{ 2 } ( \bm{ w }^{ h_k } ( \bm{ \xi }, \bm{ v } ), \mathcal{ W }_{ \bm{ \xi } }^{ * } ( \bm{ u }, \bm{ v } ) ) \bigg] \gamma ( \text{d} \bm{ \xi }, \text{d} \bm{ v } ) \\
			& \overset{\text{Fatou}}{\underset{\eqref{eq:recourse-policy-as-convergence}}{\leqslant}} \liminf_{ k \to \infty } \int_{ \Xi \times \mathcal{ H } } \| \bm{ w }^{ h_k } ( \bm{ \xi }, \bm{ v } ) \|_{ 2 } \gamma ( \text{d} \bm{ \xi }, \text{d} \bm{ v } ) < \infty.
		\end{aligned}
	\end{equation*}

	The triangle inequality yields
	\begin{equation*}
		\operatorname{dist}_{ 2 } ( \bm{ w }^{ h_k } ( \bm{ \xi }, \bm{ v } ), \mathcal{ W }_{ \bm{ \xi } }^{ * } ( \bm{ u }, \bm{ v } ) ) \leqslant \| \bm{ w }^{ h_k } ( \bm{ \xi }, \bm{ v } ) \|_{ 2 } + \operatorname{dist}_{ 2 } ( \bm{ 0 }, \mathcal{ W }_{ \bm{ \xi } }^{ * } ( \bm{ u }, \bm{ v } ) ).
	\end{equation*}
	The sequence $ \{ \| \bm{ w }^{ h_k } ( \bm{ \xi }, \bm{ v } ) \|_{ 2 } \}_{ k } $ is uniformly integrable by Assumption \ref{ass:recourse-uniform-integrability}, and $ \operatorname{dist}_{ 2 } ( \bm{ 0 }, \mathcal{ W }_{ \bm{ \xi } }^{ * } ( \bm{ u }, \bm{ v } ) ) $ is integrable and independent of $ k $. Hence $ \{ \operatorname{dist}_{ 2 } ( \bm{ w }^{ h_k } ( \bm{ \xi }, \bm{ v } ), \mathcal{ W }_{ \bm{ \xi } }^{ * } ( \bm{ u }, \bm{ v } ) ) \}_{ k } $ is uniformly integrable. Combining this uniform integrability with \eqref{eq:recourse-policy-as-convergence}, we apply the Lebesgue--Vitali theorem \cite[Theorem 4.5.4]{Bogachev2007} to obtain
	\begin{equation}\label{eq:vatli}
		\int_{ \Xi \times \mathcal{ H } } \operatorname{dist}_{ 2 } ( \bm{ w }^{ h_k } ( \bm{ \xi }, \bm{ v } ), \mathcal{ W }_{ \bm{ \xi } }^{ * } ( \bm{ u }, \bm{ v } ) ) \gamma ( \text{d} \bm{ \xi }, \text{d} \bm{ v } ) \to 0.
	\end{equation}

	Finally, since $ \bm{ u } \in \mathcal{ U }^{ * } ( \bm{ x }^{ 0 } ) $, the infimum in the contradiction hypothesis is no greater than its value at this fixed $ \bm{ u } $. Therefore,
	\begin{equation*}
		0 < \varepsilon_{ 0 } \leqslant \| \bm{ u }^{ h_k } - \bm{ u } \|_{ 2 } + \int_{ \Xi \times \mathcal{ H } } \operatorname{dist}_{ 2 } ( \bm{ w }^{ h_k } ( \bm{ \xi }, \bm{ v } ), \mathcal{ W }_{ \bm{ \xi } }^{ * } ( \bm{ u }, \bm{ v } ) ) \gamma ( \text{d} \bm{ \xi }, \text{d} \bm{ v } ) \to 0,
	\end{equation*}
	a contradiction.
\end{proof}

\begin{corollary}\label{cor:recourse-policy-derivative}
	Under the conditions of Theorem \ref{thm:recourse-policy}, suppose that $ \mathcal{ U }^{ * } ( \bm{ x }^{ 0 } ) = \{ \bm{ u }^{ * } \} $ and $ \mathcal{ W }_{ \bm{ \xi } }^{ * } ( \bm{ u }^{ * }, \bm{ v } ) = \{ \bm{ w }^{ * } ( \bm{ \xi }, \bm{ v } ) \} $ for $ \gamma $--a.s. $ ( \bm{ \xi }, \bm{ v } ) $. For any $ \bm{ x }^{ h } \in \mathcal{ X }_{ h }^{ * } $ and any Borel measurable selection $ \bm{ y }^{ h } ( \cdot ) $ of $ \mathcal{ Y }^{ * } ( \bm{ x }^{ h }, \cdot ) $, we have
	\begin{equation*}
		\lim_{ h \downarrow 0 } \dfrac{ \bm{ y }^{ h } ( \bm{ \xi } + h \bm{ v }^{ h } ( \bm{ \xi }, \bm{ v } ) ) - \bm{ y }^{ 0 } ( \bm{ \xi } ) }{ h } = \bm{ w }^{ * } ( \bm{ \xi }, \bm{ v } ), \quad \gamma\text{--a.s.}
	\end{equation*}
	Moreover,
	\begin{equation*}
		\lim_{ h \downarrow 0 } \dfrac{ \bm{ x }^{ h } - \bm{ x }^{ 0 } }{ h } = \bm{ u }^{ * }, \quad \lim_{ h \downarrow 0 } \int_{ \Xi \times \mathcal{ H } } \bigg\| \dfrac{ \bm{ y }^{ h } ( \bm{ \xi } + h \bm{ v }^{ h } ( \bm{ \xi }, \bm{ v } ) ) - \bm{ y }^{ 0 } ( \bm{ \xi } ) }{ h } - \bm{ w }^{ * } ( \bm{ \xi }, \bm{ v } ) \bigg\|_{ 2 } \gamma ( \text{d} \bm{ \xi }, \text{d} \bm{ v } ) = 0.
	\end{equation*}
\end{corollary}

\begin{corollary}[Asymptotically worst--case distributions]\label{cor:asymptotic-worst-case}
	Under the conditions of Theorem \ref{thm:recourse-policy}, let $ h_k \downarrow 0 $ and $ \bm{ x }^{ h_k } \in \mathcal{ X }_{ h_k }^{ * } $ satisfy $ \bm{ u }^{ h_k } \to \bm{ u } \in \mathcal{ U }^{ * } ( \bm{ x }^{ 0 } ) $. Suppose that $ \gamma $ attains the supremum in \eqref{eq:directional-objective} at $ ( \bm{ x }^{ 0 }, \bm{ u } ) $. For each $ h > 0 $, define $ \mathbb{ Q }^{ h } := [ ( \bm{ \xi }, \bm{ v } ) \mapsto \bm{ \xi } + h \bm{ v }^{ h } ( \bm{ \xi }, \bm{ v } ) ]_{ \# } \gamma $. Then $ \mathbb{ Q }^{ h } \in \mathcal{ P }_{ r } ( \Xi ) $ and
	\begin{equation*}
		\lim_{ k \to \infty } \dfrac{ I ( h_k ) Z ( \bm{ x }^{ h_k }, \cdot ) - \displaystyle \int_{ \Xi } Z ( \bm{ x }^{ h_k }, \bm{ \eta } ) \mathbb{ Q }^{ h_k } ( \text{d} \bm{ \eta } ) + \phi_{ h_k } ( d_{ r } ( \mathbb{ P }, \mathbb{ Q }^{ h_k } ) ) }{ h_k } = 0.
	\end{equation*}
\end{corollary}

\begin{proof}
	By Lemma \ref{lem:recovery} (i)--(ii), $ \mathbb{ Q }^{ h } \in \mathcal{ P }_{ r } ( \Xi ) $ and $ d_{ r } ( \mathbb{ P }, \mathbb{ Q }^{ h } ) \overset{\eqref{eq:transport-bound}}{\leqslant} h \| \bm{ v }^{ h } \|_{ L^{ r } ( \gamma ) } \leqslant h \| \bm{ v } \|_{ L^{ r } ( \gamma ) } $. By Assumption \ref{ass:penalty}, $ \phi_{ h } ( d_{ r } ( \mathbb{ P }, \mathbb{ Q }^{ h } ) ) \overset{\eqref{eq:model}}{\leqslant} h \phi ( \| \bm{ v } \|_{ L^{ r } ( \gamma ) } ) < \infty $, where the last inequality follows from the optimality of $ \gamma $ in \eqref{eq:directional-objective} and the finiteness of $ \Phi ( \bm{ x }^{ 0 }; \bm{ u } ) $.

	For each $ k $, take a Borel measurable selection $ \bm{ y }^{ h_k } ( \cdot ) $ of $ \mathcal{ Y }^{ * } ( \bm{ x }^{ h_k }, \cdot ) $ as in the proof of Theorem \ref{thm:recourse-policy}. Since $ \bm{ u }^{ h_k } \to \bm{ u } $, the argument in that proof from \eqref{eq:recourse-policy-as-convergence} to the application of the Lebesgue--Vitali theorem gives \eqref{eq:vatli}. Since $ \bm{ q }^{ \top } \bm{ w } = Z' ( \bm{ x }^{ 0 }, \bm{ \xi }; \bm{ u }, \bm{ v } ) $ for every $ \bm{ w } \in \mathcal{ W }_{ \bm{ \xi } }^{ * } ( \bm{ u }, \bm{ v } ) $ $ \gamma $--a.s. by Theorem \ref{thm:recourse-vector}, the definitions of $ \mathbb{ Q }^{ h_k } $ and $ \bm{ w }^{ h_k } $ and $ \gamma_{ 1 } = \mathbb{ P } $ yield
	\begin{equation*}
		\begin{aligned}
			& \bigg| \dfrac{ \displaystyle \int_{ \Xi } Z ( \bm{ x }^{ h_k }, \bm{ \eta } ) \mathbb{ Q }^{ h_k } ( \text{d} \bm{ \eta } ) - I ( 0 ) Z ( \bm{ x }^{ 0 }, \cdot ) }{ h_k } - \int_{ \Xi \times \mathcal{ H } } Z' ( \bm{ x }^{ 0 }, \bm{ \xi }; \bm{ u }, \bm{ v } ) \gamma ( \text{d} \bm{ \xi }, \text{d} \bm{ v } ) \bigg| \\
			& = \bigg| \int_{ \Xi \times \mathcal{ H } } [ \bm{ q }^{ \top } \bm{ w }^{ h_k } ( \bm{ \xi }, \bm{ v } ) - Z' ( \bm{ x }^{ 0 }, \bm{ \xi }; \bm{ u }, \bm{ v } ) ] \gamma ( \text{d} \bm{ \xi }, \text{d} \bm{ v } ) \bigg| \leqslant \| \bm{ q } \|_{ 2 } \int_{ \Xi \times \mathcal{ H } } \operatorname{dist}_{ 2 } ( \bm{ w }^{ h_k } ( \bm{ \xi }, \bm{ v } ), \mathcal{ W }_{ \bm{ \xi } }^{ * } ( \bm{ u }, \bm{ v } ) ) \gamma ( \text{d} \bm{ \xi }, \text{d} \bm{ v } ) \to 0.
		\end{aligned}
	\end{equation*}
	By Lemma \ref{lemma:sharp-minimum}, $ \mathcal{ X }_{ 0 }^{ * } = \{ \bm{ x }^{ 0 } \} $. Thus, Theorem \ref{thm:value} and $ \bm{ u } \in \mathcal{ U }^{ * } ( \bm{ x }^{ 0 } ) $ give
	\begin{equation*}
		\lim_{ k \to \infty } \dfrac{ I ( h_k ) Z ( \bm{ x }^{ h_k }, \cdot ) - I ( 0 ) Z ( \bm{ x }^{ 0 }, \cdot ) }{ h_k } = \Phi ( \bm{ x }^{ 0 }; \bm{ u } ).
	\end{equation*}
	Combining the preceding estimates, we obtain
	\begin{equation*}
		\begin{aligned}
			0 & \overset{\eqref{eq:model}}{\leqslant} \dfrac{ I ( h_k ) Z ( \bm{ x }^{ h_k }, \cdot ) - \displaystyle \int_{ \Xi } Z ( \bm{ x }^{ h_k }, \bm{ \eta } ) \mathbb{ Q }^{ h_k } ( \text{d} \bm{ \eta } ) + \phi_{ h_k } ( d_{ r } ( \mathbb{ P }, \mathbb{ Q }^{ h_k } ) ) }{ h_k } \\
			& \leqslant \dfrac{ I ( h_k ) Z ( \bm{ x }^{ h_k }, \cdot ) - I ( 0 ) Z ( \bm{ x }^{ 0 }, \cdot ) }{ h_k } - \int_{ \Xi \times \mathcal{ H } } \bm{ q }^{ \top } \bm{ w }^{ h_k } ( \bm{ \xi }, \bm{ v } ) \gamma ( \text{d} \bm{ \xi }, \text{d} \bm{ v } ) + \phi ( \| \bm{ v } \|_{ L^{ r } ( \gamma ) } ) \\
			& \to \Phi ( \bm{ x }^{ 0 }; \bm{ u } ) - \int_{ \Xi \times \mathcal{ H } } Z' ( \bm{ x }^{ 0 }, \bm{ \xi }; \bm{ u }, \bm{ v } ) \gamma ( \text{d} \bm{ \xi }, \text{d} \bm{ v } ) + \phi ( \| \bm{ v } \|_{ L^{ r } ( \gamma ) } ) = 0,
		\end{aligned}
	\end{equation*}
	where the last equality follows from the optimality of $ \gamma $.
\end{proof}

Theorem \ref{thm:recourse-policy} shows how the perturbation scale $ h $ affects optimal recourse policies $ \bm{ y }^{ h } ( \cdot ) $ through both the first--stage decision $ \bm{ x }^{ h } $ and the transported scenario $ \bm{ \xi } + h \bm{ v }^{ h } ( \bm{ \xi }, \bm{ v } ) $. In \eqref{eq:recourse-policy-direction}, the same direction $ \bm{ u } $ controls the first--stage error and enters the linearized recourse problems across scenarios, allowing the two errors to vanish jointly. Notably, the scenario--wise sensitivity in Theorem \ref{thm:recourse-vector} is independent of the Wasserstein order $ r $, whereas the joint sensitivity of optimal recourse policies in Theorem \ref{thm:recourse-policy} is established for $ 1 < r \leqslant \infty $, as it relies on the first--stage solution sensitivity in Theorem \ref{thm:solutions}. Corollary \ref{cor:asymptotic-worst-case} connects this policy sensitivity to asymptotically worst--case distributions along convergent first--stage difference quotients. Such subsequences exist by Theorem \ref{thm:solutions} and its proof, and the corresponding limit holds without passing to subsequences when $ \mathcal{ U }^{ * } ( \bm{ x }^{ 0 } ) $ is a singleton and $ \gamma $ attains the supremum in \eqref{eq:directional-objective} at its unique direction.

\section{Dual representation and exact reformulation}\label{sec:duality-computation}

Theorems \ref{thm:value} and \ref{thm:solutions} give sensitivity results in terms of $ \Phi ( \bm{ x }; \bm{ u } ) $ in \eqref{eq:directional-objective}, which can be difficult to evaluate when nonsmooth conic recourse couples the two perturbation directions. To state the dual representation and exact reformulation, we first introduce the notation. The dual norm of $ \| \cdot \| $ is $ \| \cdot \|_{ * } $, with induced point--to--set distance $ \operatorname{dist}_{ * } $. For $ \bm{ \xi } \in \Xi $, the normal cone is $ \mathcal{ N }_{ \Xi } ( \bm{ \xi } ) = \{ \bm{ n } \in \mathcal{ H } : \langle \bm{ n }, \bm{ v } \rangle_{ \mathcal{ H } } \leqslant 0, \ \forall \bm{ v } \in \mathcal{ T }_{ \Xi } ( \bm{ \xi } ) \} $. Let $ T^{ * } ( \bm{ x } ) $ denote the Hilbert adjoint of $ T ( \bm{ x } ) $.

\begin{theorem}\label{thm:directional-duality}
	Under Assumptions \ref{ass:base}, \ref{ass:penalty}, fix $ 1 < r < \infty $. Suppose that $ a \mapsto \phi ( a^{ 1 / r } ) $ is convex on $ [ 0, \infty ) $ and $ \phi $ is finite at some positive point. Then, for any $ \bm{ x } \in \mathcal{ X } $ and $ \bm{ u } \in \mathbb{ R }^{ n_{ x } } $,
	\begin{equation*}
		\Phi ( \bm{ x }; \bm{ u } ) = \inf_{ \lambda \geqslant 0 } \bigg\{ \sup_{ a \geqslant 0 } \{ \lambda a^{ r } - \phi ( a ) \} + \int_{ \Xi } \max_{ \bm{ \pi } \in \Pi ( \bm{ x }, \bm{ \xi } ) } \bigg\{ \bm{ \pi }^{ \top } [ R' ( \bm{ x } ) \bm{ u } + T' ( \bm{ x } ) [ \bm{ u } ] \bm{ \xi } ] + \dfrac{ r - 1 }{ r^{ r^{ * } } } \dfrac{ \operatorname{dist}_{ * }^{ r^{ * } } ( T^{ * } ( \bm{ x } ) \bm{ \pi }, \mathcal{N}_{ \Xi } ( \bm{ \xi } ) ) }{ \lambda^{ \frac{ 1 }{ r - 1 } } } \bigg\} \mathbb{ P } ( \text{d} \bm{ \xi } ) \bigg\},
	\end{equation*}
	where
	\begin{equation*}
		\bigg. \dfrac{ \operatorname{dist}_{ * }^{ r^{ * } } ( T^{ * } ( \bm{ x } ) \bm{ \pi }, \mathcal{N}_{ \Xi } ( \bm{ \xi } ) ) }{ \lambda^{ \frac{ 1 }{ r - 1 } } } \bigg|_{ \lambda = 0 }
		:= \begin{cases}
			0, & T^{ * } ( \bm{ x } ) \bm{ \pi } \in \mathcal{N}_{ \Xi } ( \bm{ \xi } ), \\
			\infty, & T^{ * } ( \bm{ x } ) \bm{ \pi } \notin \mathcal{N}_{ \Xi } ( \bm{ \xi } ).
		\end{cases}
	\end{equation*}
\end{theorem}

\begin{proof}
	Since $ \phi $ is nondecreasing, $ \Phi ( \bm{ x }; \bm{ u } ) $ in \eqref{eq:directional-objective} gives
	\begin{equation*}
		\Phi ( \bm{ x }; \bm{ u } ) = \sup_{ a \geqslant 0 } \bigg\{ \sup_{ \substack{ \gamma \in \Gamma_{ \mathcal{T}_{ \Xi } } ( \mathbb{ P } ) \\ \| \bm{ v } \|_{ L^{ r } ( \gamma ) } \leqslant a } } \int_{ \Xi \times \mathcal{ H } } Z' ( \bm{ x }, \bm{ \xi }; \bm{ u }, \bm{ v } ) \gamma ( \text{d} \bm{ \xi }, \text{d} \bm{ v } ) - \phi ( a ) \bigg\}.
	\end{equation*}
	We first prove the following strong duality identity:
	\begin{equation}\label{eq:fenchel-duality}
		\Phi ( \bm{ x }; \bm{ u } ) = \inf_{ \lambda \geqslant 0 } \bigg\{ \sup_{ a \geqslant 0 } \{ \lambda a^{ r } - \phi ( a ) \} + \sup_{ a \geqslant 0 } \bigg[ \sup_{ \substack{ \gamma \in \Gamma_{ \mathcal{T}_{ \Xi } } ( \mathbb{ P } ) \\ \| \bm{ v } \|_{ L^{ r } ( \gamma ) } \leqslant a } } \int_{ \Xi \times \mathcal{ H } } Z' ( \bm{ x }, \bm{ \xi }; \bm{ u }, \bm{ v } ) \gamma ( \text{d} \bm{ \xi }, \text{d} \bm{ v } ) - \lambda a^{ r } \bigg] \bigg\}.
	\end{equation}

	\textbf{Restriction.} For $ \lambda < 0 $, we have $ \sup_{ a \geqslant 0 } \{ \lambda a^{ r } - \phi ( a ) \} = 0 $, and the coupling with $ \bm{ v } = \bm{ 0 } $ gives
	\begin{equation*}
		\sup_{ a \geqslant 0 } \bigg[ \sup_{ \substack{ \gamma \in \Gamma_{ \mathcal{T}_{ \Xi } } ( \mathbb{ P } ) \\ \| \bm{ v } \|_{ L^{ r } ( \gamma ) } \leqslant a } } \int_{ \Xi \times \mathcal{ H } } Z' ( \bm{ x }, \bm{ \xi }; \bm{ u }, \bm{ v } ) \gamma ( \text{d} \bm{ \xi }, \text{d} \bm{ v } ) - \lambda a^{ r } \bigg] \geqslant \sup_{ a \geqslant 0 } \bigg\{ \int_{ \Xi } Z' ( \bm{ x }, \bm{ \xi }; \bm{ u }, \bm{ 0 } ) \mathbb{ P } ( \text{d} \bm{ \xi } ) - \lambda a^{ r } \bigg \} = \infty.
	\end{equation*}
	Thus the infimum in \eqref{eq:fenchel-duality} has the same value when taken over $ \lambda \in \mathbb{ R } $.

	\textbf{Strong duality.} Fenchel weak duality gives the $ \leqslant $ direction of \eqref{eq:fenchel-duality}. The function $ a \mapsto \phi ( a^{ 1 / r } ) $ is proper by Assumption \ref{ass:penalty} and convex by hypothesis. Using $ \gamma_{ 1 } = \mathbb{ P } $, $ Z' ( \bm{ x }, \bm{ \xi }; \bm{ 0 }, \bm{ 0 } ) = 0 $, and $ \mathbb{ P } \in \mathcal{ P }_{ 1 } ( \Xi ) $, we have
	\begin{equation*}
		\begin{aligned}
			& -\infty < - L \| \bm{ u } \|_{ 2 } ( 1 + \| \bm{ \xi } \|_{ L^{ 1 } ( \mathbb{ P } ) } ) \overset{\eqref{eq:joint-lipschitz}}{\leqslant} - \int_{ \Xi } | Z' ( \bm{ x }, \bm{ \xi }; \bm{ u }, \bm{ 0 } ) - Z' ( \bm{ x }, \bm{ \xi }; \bm{ 0 }, \bm{ 0 } ) | \mathbb{ P } ( \text{d} \bm{ \xi } ) \\
			= \ & - \int_{ \Xi } | Z' ( \bm{ x }, \bm{ \xi }; \bm{ u }, \bm{ 0 } ) | \mathbb{ P } ( \text{d} \bm{ \xi } ) \leqslant \int_{ \Xi } Z' ( \bm{ x }, \bm{ \xi }; \bm{ u }, \bm{ 0 } ) \mathbb{ P } ( \text{d} \bm{ \xi } ) \leqslant \boxed{ \sup_{ \substack{ \gamma \in \Gamma_{ \mathcal{T}_{ \Xi } } ( \mathbb{ P } ) \\ \| \bm{ v } \|_{ L^{ r } ( \gamma ) } \leqslant a } } \int_{ \Xi \times \mathcal{ H } } Z' ( \bm{ x }, \bm{ \xi }; \bm{ u }, \bm{ v } ) \gamma ( \text{d} \bm{ \xi }, \text{d} \bm{ v } ) } \\
			\leqslant \ & \int_{ \Xi } Z' ( \bm{ x }, \bm{ \xi }; \bm{ u }, \bm{ 0 } ) \mathbb{ P } ( \text{d} \bm{ \xi } ) + \sup_{ \substack{ \gamma \in \Gamma_{ \mathcal{T}_{ \Xi } } ( \mathbb{ P } ) \\ \| \bm{ v } \|_{ L^{ r } ( \gamma ) } \leqslant a } } \int_{ \Xi \times \mathcal{ H } } \big| Z' ( \bm{ x }, \bm{ \xi }; \bm{ u }, \bm{ v } ) - Z' ( \bm{ x }, \bm{ \xi }; \bm{ u }, \bm{ 0 } ) \big| \gamma ( \text{d} \bm{ \xi }, \text{d} \bm{ v } ) \\
			\overset{\eqref{eq:joint-lipschitz}}{\leqslant} \ & \int_{ \Xi } Z' ( \bm{ x }, \bm{ \xi }; \bm{ u }, \bm{ 0 } ) \mathbb{ P } ( \text{d} \bm{ \xi } ) + L \sup_{ \substack{ \gamma \in \Gamma_{ \mathcal{T}_{ \Xi } } ( \mathbb{ P } ) \\ \| \bm{ v } \|_{ L^{ r } ( \gamma ) } \leqslant a } } \| \bm{ v } \|_{ L^{ 1 } ( \gamma ) } \overset{\text{Lyap.}}{\leqslant} \int_{ \Xi } Z' ( \bm{ x }, \bm{ \xi }; \bm{ u }, \bm{ 0 } ) \mathbb{ P } ( \text{d} \bm{ \xi } ) + L a < \infty.
		\end{aligned}
	\end{equation*}
	The negative of the supremum over $ \gamma $ is finite by the preceding bounds and convex in $ a^{ r } $ by mixing feasible couplings, hence continuous for $ a > 0 $. Since $ \phi $ is finite at some positive point, Fenchel--Rockafellar duality proves \eqref{eq:fenchel-duality}.

	For fixed $ \gamma \in \Gamma_{ \mathcal{T}_{ \Xi } } ( \mathbb{ P } ) $, $ \sup_{ a \geqslant \| \bm{ v } \|_{ L^{ r } ( \gamma ) } } ( - \lambda a^{ r } ) = - \lambda \| \bm{ v } \|_{ L^{ r } ( \gamma ) }^{ r } $. Thus the second term inside the infimum in \eqref{eq:fenchel-duality} equals the left--hand side below.
	\begin{equation}\label{eq:pointwise-upper}
		\sup_{ \gamma \in \Gamma_{ \mathcal{T}_{ \Xi } } ( \mathbb{ P } ) } \int_{ \Xi \times \mathcal{ H } } [ Z' ( \bm{ x }, \bm{ \xi }; \bm{ u }, \bm{ v } ) - \lambda \| \bm{ v } \|^{ r } ] \gamma ( \text{d} \bm{ \xi }, \text{d} \bm{ v } ) \overset{\eqref{eq:coupling-directions}}{\leqslant} \int_{ \Xi } \sup_{ \bm{ v } \in \mathcal{T}_{ \Xi } ( \bm{ \xi } ) } \{ Z' ( \bm{ x }, \bm{ \xi }; \bm{ u }, \bm{ v } ) - \lambda \| \bm{ v } \|^{ r } \} \mathbb{ P } ( \text{d} \bm{ \xi } ).
	\end{equation}
	To prove equality in \eqref{eq:pointwise-upper}, we construct suitable couplings.

	For $ \lambda > 0 $, let $ \gamma = [ \bm{ \xi } \mapsto ( \bm{ \xi }, \tilde{ \bm{ v } } ( \bm{ \xi } ) ) ]_{ \# } \mathbb{ P } $, where $ \tilde{ \bm{ v } } ( \bm{ \xi } ) $ is chosen to attain the pointwise supremum on the right--hand side of \eqref{eq:pointwise-upper}. As in the proof of Lemma \ref{lem:directional-objective-localization}, \eqref{eq:joint-lipschitz} allows us to restrict the supremum on the right--hand side of \eqref{eq:pointwise-upper} to $ \| \bm{ v } \| \leqslant ( L / \lambda )^{ 1 / ( r - 1 ) } $. A measurable, uniformly bounded maximizer $ \tilde{ \bm{ v } } $ is readily obtained by applying Remark \ref{rem:measurable-maximum} to the maximization over the radius and direction. The resulting coupling $ \gamma $ is admissible and attains the right--hand side of \eqref{eq:pointwise-upper}.

	For $ \lambda = 0 $ and each $ M_{ \bm{ v } } > 0 $, let $ \gamma = [ \bm{ \xi } \mapsto ( \bm{ \xi }, \tilde{ \bm{ v } } ( \bm{ \xi } ) ) ]_{ \# } \mathbb{ P } $, where $ \tilde{ \bm{ v } } ( \bm{ \xi } ) $ is chosen to attain the pointwise supremum on the right--hand side of \eqref{eq:pointwise-upper} with $ \| \bm{ v } \| \leqslant M_{ \bm{ v } } $. A measurable maximizer $ \tilde{ \bm{ v } } $ is readily obtained from Remark \ref{rem:measurable-maximum}. The resulting coupling $ \gamma $ is admissible and attains the truncated value, so
	\begin{equation*}
		\sup_{ \gamma \in \Gamma_{ \mathcal{T}_{ \Xi } } ( \mathbb{ P } ) } \int_{ \Xi \times \mathcal{ H } } Z' ( \bm{ x }, \bm{ \xi }; \bm{ u }, \bm{ v } ) \gamma ( \text{d} \bm{ \xi }, \text{d} \bm{ v } ) \geqslant \int_{ \Xi } Z' ( \bm{ x }, \bm{ \xi }; \bm{ u }, \tilde{ \bm{ v } } ( \bm{ \xi } ) ) \mathbb{ P } ( \text{d} \bm{ \xi } ) = \int_{ \Xi } \sup_{ \bm{ v } \in M_{ \bm{ v } } D_{ 0 } ( \bm{ \xi } ) } Z' ( \bm{ x }, \bm{ \xi }; \bm{ u }, \bm{ v } ) \mathbb{ P } ( \text{d} \bm{ \xi } ).
	\end{equation*}
	Let $ M_{ \bm{ v } } \to \infty $. Monotone convergence gives
	\begin{equation*}
		\sup_{ \gamma \in \Gamma_{ \mathcal{T}_{ \Xi } } ( \mathbb{ P } ) } \int_{ \Xi \times \mathcal{ H } } Z' ( \bm{ x }, \bm{ \xi }; \bm{ u }, \bm{ v } ) \gamma ( \text{d} \bm{ \xi }, \text{d} \bm{ v } ) \geqslant \int_{ \Xi } \sup_{ \bm{ v } \in \mathcal{T}_{ \Xi } ( \bm{ \xi } ) } Z' ( \bm{ x }, \bm{ \xi }; \bm{ u }, \bm{ v } ) \mathbb{ P } ( \text{d} \bm{ \xi } ).
	\end{equation*}
	This gives the reverse inequality in \eqref{eq:pointwise-upper} for $ \lambda = 0 $.

	Hence, for every $ \lambda \geqslant 0 $, \eqref{eq:pointwise-upper} holds with equality, and
	\begin{equation}\label{eq:directional-duality}
		\text{RHS of } \eqref{eq:pointwise-upper} \overset{\text{Thm \ref{thm:recourse-derivative}(i)}}{=} \int_{ \Xi } \max_{ \bm{ \pi } \in \Pi ( \bm{ x }, \bm{ \xi } ) } \bigg\{ \bm{ \pi }^{ \top } [ R' ( \bm{ x } ) \bm{ u } + T' ( \bm{ x } ) [ \bm{ u } ] \bm{ \xi } ] + \sup_{ \bm{ v } \in \mathcal{T}_{ \Xi } ( \bm{ \xi } ) } \{ \bm{ \pi }^{ \top } T ( \bm{ x } ) \bm{ v } - \lambda \| \bm{ v } \|^{ r } \} \bigg\} \mathbb{ P } ( \text{d} \bm{ \xi } ).
	\end{equation}
	For any $ \bm{ \pi } \in \Pi $, we compute the inner supremum in \eqref{eq:directional-duality} in two cases.

	For $ \lambda > 0 $, we have
	\begin{equation*}
		\begin{aligned}
			\displaystyle \operatorname{dist}_{ * } ( T^{ * } ( \bm{ x } ) \bm{ \pi }, \mathcal{N}_{ \Xi } ( \bm{ \xi } ) ) & = \min_{ \bm{ n } \in \mathcal{N}_{ \Xi } ( \bm{ \xi } ) } \| T^{ * } ( \bm{ x } ) \bm{ \pi } - \bm{ n } \|_{ * } = \min_{ \bm{ n } \in \mathcal{N}_{ \Xi } ( \bm{ \xi } ) } \max_{ \| \bm{ v } \| \leqslant 1 } \langle T^{ * } ( \bm{ x } ) \bm{ \pi } - \bm{ n }, \bm{ v } \rangle_{ \mathcal{ H } } \\
			& \overset{\text{Sion}}{=} \max_{ \| \bm{ v } \| \leqslant 1 } \bigg\{ \langle T^{ * } ( \bm{ x } ) \bm{ \pi }, \bm{ v } \rangle_{ \mathcal{ H } } - \sup_{ \bm{ n } \in \mathcal{N}_{ \Xi } ( \bm{ \xi } ) } \langle \bm{ n }, \bm{ v } \rangle_{ \mathcal{ H } } \bigg\} = \max_{ \bm{ v } \in D_{ 0 } ( \bm{ \xi } ) } \langle T^{ * } ( \bm{ x } ) \bm{ \pi }, \bm{ v } \rangle_{ \mathcal{ H } }.
		\end{aligned}
	\end{equation*}
	The last equality uses $ \sup_{ \bm{ n } \in \mathcal{N}_{ \Xi } ( \bm{ \xi } ) } \langle \bm{ n }, \bm{ v } \rangle_{ \mathcal{ H } } = 0 $ for $ \bm{ v } \in \mathcal{T}_{ \Xi } ( \bm{ \xi } ) $ and $ \infty $ for $ \bm{ v } \notin \mathcal{T}_{ \Xi } ( \bm{ \xi } ) $. Thus,
	\begin{equation*}
		\sup_{ \bm{ v } \in \mathcal{T}_{ \Xi } ( \bm{ \xi } ) } \{ \bm{ \pi }^{ \top } T ( \bm{ x } ) \bm{ v } - \lambda \| \bm{ v } \|^{ r } \} = \sup_{ a \geqslant 0 } \bigg\{ \max_{ \bm{ v } \in a D_{ 0 } ( \bm{ \xi } ) } \bm{ \pi }^{ \top } T ( \bm{ x } ) \bm{ v } - \lambda a^{ r } \bigg\} = \sup_{ a \geqslant 0 } \{ a \operatorname{dist}_{ * } ( T^{ * } ( \bm{ x } ) \bm{ \pi }, \mathcal{N}_{ \Xi } ( \bm{ \xi } ) ) - \lambda a^{ r } \}.
	\end{equation*}
	Differentiation gives
	\begin{equation*}
		\begin{aligned}
			\operatorname{dist}_{ * } ( T^{ * } ( \bm{ x } ) \bm{ \pi }, \mathcal{N}_{ \Xi } ( \bm{ \xi } ) ) - r \lambda ( a^{ * } )^{ r - 1 } = 0 & \Rightarrow a^{ * } = \bigg( \dfrac{ \operatorname{dist}_{ * } ( T^{ * } ( \bm{ x } ) \bm{ \pi }, \mathcal{N}_{ \Xi } ( \bm{ \xi } ) ) }{ r \lambda } \bigg)^{ \frac{ 1 }{ r - 1 } },\\
			\sup_{ \bm{ v } \in \mathcal{T}_{ \Xi } ( \bm{ \xi } ) } \{ \bm{ \pi }^{ \top } T ( \bm{ x } ) \bm{ v } - \lambda \| \bm{ v } \|^{ r } \} & = \dfrac{ r - 1 }{ r^{ r^{ * } } } \dfrac{ \operatorname{dist}_{ * }^{ r^{ * } } ( T^{ * } ( \bm{ x } ) \bm{ \pi }, \mathcal{N}_{ \Xi } ( \bm{ \xi } ) ) }{ \lambda^{ \frac{ 1 }{ r - 1 } } }.
		\end{aligned}
	\end{equation*}

	For $ \lambda = 0 $, $ \sup_{ \bm{ v } \in \mathcal{T}_{ \Xi } ( \bm{ \xi } ) } \bm{ \pi }^{ \top } T ( \bm{ x } ) \bm{ v } = 0 $ for $ T^{ * } ( \bm{ x } ) \bm{ \pi } \in \mathcal{N}_{ \Xi } ( \bm{ \xi } ) $ and $ \infty $ for $ T^{ * } ( \bm{ x } ) \bm{ \pi } \notin \mathcal{N}_{ \Xi } ( \bm{ \xi } ) $.

	Substituting these values into \eqref{eq:directional-duality} and the resulting integral into \eqref{eq:fenchel-duality} yields the stated formula.
\end{proof}

Theorem \ref{thm:directional-duality} provides a theoretical basis for sensitivity computation with three features. (i) It uses only the dual optimal set $ \Pi ( \bm{ x }, \bm{ \xi } ) \subseteq \Pi $, reflecting the local nature of first--order sensitivity. (ii) It retains the potentially nonadditive effects of first--stage and transport directions by maximizing their contributions jointly over the same dual optimal set. (iii) It explicitly reduces the maximization over transport directions in the tangent cone to a distance to the normal cone.

\begin{corollary}[Empirical Wasserstein balls]\label{cor:finite-convex}
	Suppose Theorems \ref{thm:value} and \ref{thm:directional-duality} apply with $ 1 < r < \infty $, $ \phi = \iota_{ [ 0, 1 ] } $, $ \mathbb{ P } = 1 / N \sum_{ i = 1 }^{ N } \delta_{ \bm{ \xi }^{ i } } $ with $ \bm{ \xi }^{ i } \in \Xi $, and $ \mathcal{ X }_{ 0 }^{ * } = \{ \bm{ x }^{ 0 } \} $. If, for each $ i $, $ \Pi ( \bm{ x }^{ 0 }, \bm{ \xi }^{ i } ) $ is polyhedral with extreme points $ \bm{ \pi }^{ i, 1 }, \cdots, \bm{ \pi }^{ i, J_{ i } } $, then the optimal--value sensitivity is given by
	\begin{equation*}
		\begin{aligned}
			\inf_{ \bm{ u }, \lambda, \bm{ z } } \ & \lambda + \dfrac{ 1 }{ N } \sum_{ i = 1 }^{ N } z_{ i } \\
			\text{s.t.} \ & \bm{ u } \in \mathcal{T}_{ \mathcal{ X } } ( \bm{ x }^{ 0 } ), \ \lambda \geqslant 0, \\
			& z_{ i } \geqslant ( \bm{ \pi }^{ i, j } )^{ \top } [ R' ( \bm{ x }^{ 0 } ) \bm{ u } + T' ( \bm{ x }^{ 0 } ) [ \bm{ u } ] \bm{ \xi }^{ i } ] + \dfrac{ r - 1 }{ r^{ r^{ * } } } \dfrac{ \operatorname{dist}_{ * }^{ r^{ * } } ( T^{ * } ( \bm{ x }^{ 0 } ) \bm{ \pi }^{ i, j }, \mathcal{N}_{ \Xi } ( \bm{ \xi }^{ i } ) ) }{ \lambda^{ \frac{ 1 }{ r - 1 } } }, \ i = 1, \cdots, N, \ j = 1, \cdots, J_{ i }.
		\end{aligned}
	\end{equation*}
	The distance term at $ \lambda = 0 $ has the same convention as in Theorem \ref{thm:directional-duality}.
\end{corollary}

The reformulation requires enumerating the extreme points and computing the corresponding distances, which may be computationally expensive even when $ \Pi $ is polyhedral.

\begin{example}[Continuation of Example \ref{ex:infty-duality-gap}]
	Let $ \mathcal{ H } = \Xi = \mathbb{ R } $, $ \| \cdot \| = | \cdot | $, $ \mathcal{ X } = [ -1, 1 ] $, $ \mathbb{ P } = \delta_{ 0 } $, $ \phi = \iota_{ [ 0, 1 ] } $, and $ r = \infty $. Since $ Z' ( 0, 0; 1, v ) = ( v - 1 )_{ + } $, we have
	\begin{equation*}
		\Phi ( 0; 1 ) = \sup_{ 0 \leqslant a \leqslant 1 } \sup_{ | v | \leqslant a } ( v - 1 )_{ + } = \sup_{ 0 \leqslant a \leqslant 1 } ( a - 1 )_{ + } = 0.
	\end{equation*}
	The scalar Lagrangian dual obtained by separating the radius from the penalty has value
	\begin{equation*}
		\inf_{ \lambda \geqslant 0 } \bigg\{ \lambda + \sup_{ b \geqslant 0 } \{ ( b - 1 )_{ + } - \lambda b \} \bigg\} = \inf_{ \lambda \geqslant 1 } \lambda = 1 > \Phi ( 0; 1 ).
	\end{equation*}
	The supremum over $ b $ is $ 0 $ for $ \lambda \geqslant 1 $ and $ +\infty $ otherwise. Thus, the scalar Lagrangian dualization in the proof of Theorem \ref{thm:directional-duality} can yield a strict duality gap at $ r = \infty $, even for a Wasserstein ball.
\end{example}

\section{The exceptional case \texorpdfstring{$ r = 1 $}{r = 1}}\label{sec:r1}

In Wasserstein DRO, the cases $ r = 1 $ and $ r > 1 $ can lead to different results in the existence of worst--case distributions \cite[Example 4 and the discussion following Theorem 9]{Kuhn2019}, variation regularization \cite[Theorems 1 and 2]{GaoChenKleywegt2024}, and TSDRO worst--case distributions for $ r = 1 $ and $ r = 2 $ \cite[Propositions 3 and 4]{Byeon2025}. We therefore study first--order sensitivity for $ r = 1 $ separately.

\begin{lemma}\label{lem:r1-monotonicity}
	Under Assumptions \ref{ass:base}, \ref{ass:penalty} with $ r = 1 $, fix $ \bm{ x } \in \mathbb{ R }^{ n_x } $.
	\begin{enumerate}
		\item [\textbf{(i)}] Monotonicity. For $ 0 < h < \tilde{ h } $,
	\begin{equation*}
		\dfrac{ I ( h ) Z ( \bm{ x }, \cdot ) - I ( 0 ) Z ( \bm{ x }, \cdot ) }{ h } \geqslant \dfrac{ I ( \tilde{ h } ) Z ( \bm{ x }, \cdot ) - I ( 0 ) Z ( \bm{ x }, \cdot ) }{ \tilde{ h } }.
	\end{equation*}
		\item [\textbf{(ii)}] Monotone limit.
	\begin{equation*}
		\lim_{ h \downarrow 0 } \dfrac{ I ( h ) Z ( \bm{ x }, \cdot ) - I ( 0 ) Z ( \bm{ x }, \cdot ) }{ h } = \sup_{ \tilde{ h } > 0 } \dfrac{ I ( \tilde{ h } ) Z ( \bm{ x }, \cdot ) - I ( 0 ) Z ( \bm{ x }, \cdot ) }{ \tilde{ h } }.
	\end{equation*}
	\end{enumerate}
\end{lemma}

\begin{proof}
	For $ 0 < h < \tilde{ h } $ and $ \mathbb{ Q } \in \mathcal{ P }_{ 1 } ( \Xi ) $, let $ \mathbb{ Q }^{ h } := ( 1 - h / \tilde{ h } ) \mathbb{ P } + ( h / \tilde{ h } ) \mathbb{ Q } \in \mathcal{ P }_{ 1 } ( \Xi ) $. Since $ d_{ 1 } ( \mathbb{ P }, \cdot ) $ is convex by Definition \ref{def:wasserstein-distance}, we have
	\begin{equation*}
		d_{ 1 } ( \mathbb{ P }, \mathbb{ Q }^{ h } ) \leqslant \bigg( 1 - \dfrac{ h }{ \tilde{ h } } \bigg) d_{ 1 } ( \mathbb{ P }, \mathbb{ P } ) + \dfrac{ h }{ \tilde{ h } } d_{ 1 } ( \mathbb{ P }, \mathbb{ Q } ) = \dfrac{ h }{ \tilde{ h } } d_{ 1 } ( \mathbb{ P }, \mathbb{ Q } ).
	\end{equation*}
	Substituting $ \mathbb{ Q }^{ h } $ gives
	\begin{equation*}
		\dfrac{ \displaystyle \int_{ \Xi } Z ( \bm{ x }, \bm{ \eta } ) \mathbb{ Q }^{ h } ( \text{d} \bm{ \eta } ) - \int_{ \Xi } Z ( \bm{ x }, \bm{ \xi } ) \mathbb{ P } ( \text{d} \bm{ \xi } ) }{ h } = \dfrac{ \displaystyle \int_{ \Xi } Z ( \bm{ x }, \bm{ \eta } ) \mathbb{ Q } ( \text{d} \bm{ \eta } ) - \int_{ \Xi } Z ( \bm{ x }, \bm{ \xi } ) \mathbb{ P } ( \text{d} \bm{ \xi } ) }{ \tilde{ h } }.
	\end{equation*}
	The preceding displays and Assumption \ref{ass:penalty} give
	\begin{equation*}
		\begin{aligned}
			\dfrac{ I ( h ) Z ( \bm{ x }, \cdot ) - I ( 0 ) Z ( \bm{ x }, \cdot ) }{ h }
			& \overset{\eqref{eq:model}}{\geqslant} \dfrac{ \displaystyle \int_{ \Xi } Z ( \bm{ x }, \bm{ \eta } ) \mathbb{ Q }^{ h } ( \text{d} \bm{ \eta } ) - \int_{ \Xi } Z ( \bm{ x }, \bm{ \xi } ) \mathbb{ P } ( \text{d} \bm{ \xi } ) }{ h } - \phi \bigg( \dfrac{ d_{ 1 } ( \mathbb{ P }, \mathbb{ Q }^{ h } ) }{ h } \bigg) \\
			& \geqslant \dfrac{ \displaystyle \int_{ \Xi } Z ( \bm{ x }, \bm{ \eta } ) \mathbb{ Q } ( \text{d} \bm{ \eta } ) - \int_{ \Xi } Z ( \bm{ x }, \bm{ \xi } ) \mathbb{ P } ( \text{d} \bm{ \xi } ) }{ \tilde{ h } } - \phi \bigg( \dfrac{ d_{ 1 } ( \mathbb{ P }, \mathbb{ Q } ) }{ \tilde{ h } } \bigg).
		\end{aligned}
	\end{equation*}
	Taking the supremum over $ \mathbb{ Q } \in \mathcal{ P }_{ 1 } ( \Xi ) $ yields (i). The ratio is therefore nonincreasing in $ h $, which yields (ii).
\end{proof}

The following theorem gives the $ r = 1 $ counterpart of Theorem \ref{thm:riskbound} and reveals a distinct first--order structure.

\begin{theorem}[Fixed--decision sensitivity]\label{thm:fixed-r1}
	Under Assumptions \ref{ass:base}, \ref{ass:penalty} with $ r = 1 $, fix $ \bm{ x } \in \mathbb{ R }^{ n_x } $. Then
	\begin{equation*}
		\lim_{ h \downarrow 0 } \dfrac{ I ( h ) Z ( \bm{ x }, \cdot ) - I ( 0 ) Z ( \bm{ x }, \cdot ) }{ h } = \phi^{ * } ( \| \operatorname{Lip}_{ + } ( \bm{ x }, \cdot ) \|_{ L^{ \infty } ( \mathbb{ P } ) } ),
	\end{equation*}
	where
	\begin{equation*}
		\operatorname{Lip}_{ + } ( \bm{ x }, \bm{ \xi } ) := \begin{cases}
			\displaystyle \sup_{ \bm{ \eta } \in \Xi \setminus \{ \bm{ \xi } \} } \dfrac{ ( Z ( \bm{ x }, \bm{ \eta } ) - Z ( \bm{ x }, \bm{ \xi } ) )_{ + } }{ \| \bm{ \eta } - \bm{ \xi } \| }, & \Xi \ne \{ \bm{ \xi } \}, \\
			0, & \Xi = \{ \bm{ \xi } \}
		\end{cases}, \quad \bm{ \xi } \in \Xi .
	\end{equation*}
\end{theorem}

\begin{proof}
	Since $ Z ( \bm{ x }, \cdot ) $ is continuous, considering a countable dense subset of $ \Xi $ shows that $ \operatorname{Lip}_{ + } ( \bm{ x }, \cdot ) $ is measurable. It is nonnegative and bounded by \eqref{eq:scenario-lipschitz}.

	($ \leqslant $) For any $ \mathbb{ Q } \in \mathcal{ P }_{ 1 } ( \Xi ) $ and $ \tilde{ \gamma } \in \Gamma ( \mathbb{ P }, \mathbb{ Q } ) $, we have
	\begin{equation*}
		\begin{aligned}
			& \int_{ \Xi } Z ( \bm{ x }, \bm{ \eta } ) \mathbb{ Q } ( \text{d} \bm{ \eta } ) - \int_{ \Xi } Z ( \bm{ x }, \bm{ \xi } ) \mathbb{ P } ( \text{d} \bm{ \xi } ) = \int_{ \Xi^{ 2 } } [ Z ( \bm{ x }, \bm{ \eta } ) - Z ( \bm{ x }, \bm{ \xi } ) ] \tilde{ \gamma } ( \text{d} \bm{ \xi }, \text{d} \bm{ \eta } ) \\
			\leqslant \ & \int_{ \Xi^{ 2 } } ( Z ( \bm{ x }, \bm{ \eta } ) - Z ( \bm{ x }, \bm{ \xi } ) )_{ + } \tilde{ \gamma } ( \text{d} \bm{ \xi }, \text{d} \bm{ \eta } ) \leqslant \| \operatorname{Lip}_{ + } ( \bm{ x }, \cdot ) \|_{ L^{ \infty } ( \mathbb{ P } ) } \int_{ \Xi^{ 2 } } \| \bm{ \eta } - \bm{ \xi } \| \tilde{ \gamma } ( \text{d} \bm{ \xi }, \text{d} \bm{ \eta } ).
		\end{aligned}
	\end{equation*}
	Taking the infimum over $ \tilde{ \gamma } \in \Gamma ( \mathbb{ P }, \mathbb{ Q } ) $ gives
	\begin{equation*}
		\begin{aligned}
			0 & \overset{\text{Prop \ref{prop:risk-functional-stability}(i)}}{\leqslant} I ( h ) Z ( \bm{ x }, \cdot ) - I ( 0 ) Z ( \bm{ x }, \cdot ) \overset{\eqref{eq:model}}{=} \sup_{ \mathbb{ Q } \in \mathcal{ P }_{ 1 } ( \Xi ) } \bigg\{ \int_{ \Xi } Z ( \bm{ x }, \bm{ \eta } ) \mathbb{ Q } ( \text{d} \bm{ \eta } ) - \int_{ \Xi } Z ( \bm{ x }, \bm{ \xi } ) \mathbb{ P } ( \text{d} \bm{ \xi } ) - h \phi \bigg( \dfrac{ d_{ 1 } ( \mathbb{ P }, \mathbb{ Q } ) }{ h } \bigg) \bigg\} \\
			& \leqslant \sup_{ \mathbb{ Q } \in \mathcal{ P }_{ 1 } ( \Xi ) } \bigg\{ \| \operatorname{Lip}_{ + } ( \bm{ x }, \cdot ) \|_{ L^{ \infty } ( \mathbb{ P } ) } d_{ 1 } ( \mathbb{ P }, \mathbb{ Q } ) - h \phi \bigg( \dfrac{ d_{ 1 } ( \mathbb{ P }, \mathbb{ Q } ) }{ h } \bigg) \bigg\} \leqslant h \sup_{ a \geqslant 0 } \bigg\{ a \| \operatorname{Lip}_{ + } ( \bm{ x }, \cdot ) \|_{ L^{ \infty } ( \mathbb{ P } ) } - \phi ( a ) \bigg\} = h \phi^{ * } ( \| \operatorname{Lip}_{ + } ( \bm{ x }, \cdot ) \|_{ L^{ \infty } ( \mathbb{ P } ) } ).
		\end{aligned}
	\end{equation*}
	Dividing by $ h > 0 $ and letting $ h \downarrow 0 $ proves ($ \leqslant $).

	($ \geqslant $) If $ \| \operatorname{Lip}_{ + } ( \bm{ x }, \cdot ) \|_{ L^{ \infty } ( \mathbb{ P } ) } = 0 $, the claimed equality follows immediately from the upper bound proved above. Otherwise, fix $ 0 < b < \| \operatorname{Lip}_{ + } ( \bm{ x }, \cdot ) \|_{ L^{ \infty } ( \mathbb{ P } ) } $.
	Since $ \Xi $ is separable and $ Z ( \bm{ x }, \cdot ) $ is continuous, there exists $ \bm{ \eta } \in \Xi $ such that $ \mathbb{ P } ( \Xi_{ b } ) > 0 $, where $ \Xi_{ b } = \{ \bm{ \xi } \in \Xi : \bm{ \xi } \ne \bm{ \eta }, \ Z ( \bm{ x }, \bm{ \eta } ) - Z ( \bm{ x }, \bm{ \xi } ) > b \| \bm{ \eta } - \bm{ \xi } \| \} $. Since $ \mathbb{ P } \in \mathcal{ P }_{ 1 } ( \Xi ) $, $ 0 < \int_{ \Xi_{ b } } \| \bm{ \eta } - \bm{ \xi } \| \mathbb{ P } ( \text{d} \bm{ \xi } ) \leqslant \| \bm{ \eta } \| \mathbb{ P } ( \Xi_{ b } ) + \int_{ \Xi_{ b } } \| \bm{ \xi } \| \mathbb{ P } ( \text{d} \bm{ \xi } ) \leqslant \| \bm{ \eta } \| + \int_{ \Xi } \| \bm{ \xi } \| \mathbb{ P } ( \text{d} \bm{ \xi } ) < \infty $. Let $ \mathbb{ Q } := \mathbb{ P } - \mathbb{ P } |_{ \Xi_{ b } } + \mathbb{ P } ( \Xi_{ b } ) \delta_{ \bm{ \eta } } \in \mathcal{ P }_{ 1 } ( \Xi ) $, where $ \mathbb{ P } |_{ \Xi_{ b } } $ denotes the restriction of $ \mathbb{ P } $ to $ \Xi_{ b } $. Then $ d_{ 1 } ( \mathbb{ P }, \mathbb{ Q } ) \leqslant \int_{ \Xi_{ b } } \| \bm{ \eta } - \bm{ \xi } \| \mathbb{ P } ( \text{d} \bm{ \xi } ) $.

	For any $ a > 0 $ with $ \phi ( a ) < \infty $, choose $ \tilde{ h } = ( 1 / a ) \int_{ \Xi_{ b } } \| \bm{ \eta } - \bm{ \xi } \| \mathbb{ P } ( \text{d} \bm{ \xi } ) > 0 $. By Assumption \ref{ass:penalty},
	\begin{equation*}
		\begin{aligned}
			I ( \tilde{ h } ) Z ( \bm{ x }, \cdot ) - I ( 0 ) Z ( \bm{ x }, \cdot )
			& \overset{\eqref{eq:model}}{\geqslant} \int_{ \Xi } Z ( \bm{ x }, \bm{ \xi } ) \mathbb{ Q } ( \text{d} \bm{ \xi } ) - \int_{ \Xi } Z ( \bm{ x }, \bm{ \xi } ) \mathbb{ P } ( \text{d} \bm{ \xi } ) - \tilde{ h } \phi \bigg( \dfrac{ d_{ 1 } ( \mathbb{ P }, \mathbb{ Q } ) }{ \tilde{ h } } \bigg) \\
			& = \int_{ \Xi } Z ( \bm{ x }, \bm{ \xi } ) \mathbb{ P } ( \text{d} \bm{ \xi } ) - \int_{ \Xi_{ b } } Z ( \bm{ x }, \bm{ \xi } ) \mathbb{ P } ( \text{d} \bm{ \xi } ) + \mathbb{ P } ( \Xi_{ b } ) Z ( \bm{ x }, \bm{ \eta } ) - \int_{ \Xi } Z ( \bm{ x }, \bm{ \xi } ) \mathbb{ P } ( \text{d} \bm{ \xi } ) - \tilde{ h } \phi \bigg( \dfrac{ d_{ 1 } ( \mathbb{ P }, \mathbb{ Q } ) }{ \tilde{ h } } \bigg) \\
			& = \int_{ \Xi_{ b } } [ Z ( \bm{ x }, \bm{ \eta } ) - Z ( \bm{ x }, \bm{ \xi } ) ] \mathbb{ P } ( \text{d} \bm{ \xi } ) - \tilde{ h } \phi \bigg( \dfrac{ d_{ 1 } ( \mathbb{ P }, \mathbb{ Q } ) }{ \tilde{ h } } \bigg) > b \int_{ \Xi_{ b } } \| \bm{ \eta } - \bm{ \xi } \| \mathbb{ P } ( \text{d} \bm{ \xi } ) - \tilde{ h } \phi ( a ) = \tilde{ h } \{ a b - \phi ( a ) \}.
		\end{aligned}
	\end{equation*}
	Dividing by $ \tilde{ h } > 0 $ and taking the supremum over $ a > 0 $ with $ \phi ( a ) < \infty $, together with the bound for $ a = 0 $ obtained by taking $ \mathbb{ Q } = \mathbb{ P } $, gives
	\begin{equation*}
		\lim_{ h \downarrow 0 } \dfrac{ I ( h ) Z ( \bm{ x }, \cdot ) - I ( 0 ) Z ( \bm{ x }, \cdot ) }{ h } \overset{\text{Lem \ref{lem:r1-monotonicity}(ii)}}{=} \sup_{ \tilde{ h } > 0 } \dfrac{ I ( \tilde{ h } ) Z ( \bm{ x }, \cdot ) - I ( 0 ) Z ( \bm{ x }, \cdot ) }{ \tilde{ h } } \geqslant \phi^{ * } ( b ).
	\end{equation*}
	Since $ \phi^{ * } $ is continuous, letting $ b $ increase to $ \| \operatorname{Lip}_{ + } ( \bm{ x }, \cdot ) \|_{ L^{ \infty } ( \mathbb{ P } ) } $ and using the upper bound proved above proves the result.
\end{proof}

\begin{theorem}[Optimal value sensitivity]\label{thm:value-r1}
	Under Assumptions \ref{ass:base}--\ref{ass:nominal-solution} with $ r = 1 $,
	\begin{equation*}
		\lim_{ h \downarrow 0 } \dfrac{ \displaystyle \min_{ \bm{ x } \in \mathcal{ X } } I ( h ) Z ( \bm{ x }, \cdot ) - \min_{ \bm{ x } \in \mathcal{ X } } I ( 0 ) Z ( \bm{ x }, \cdot ) }{ h } = \inf_{ \bm{ x } \in \mathcal{ X }_{ 0 }^{ * } } \phi^{ * } ( \| \operatorname{Lip}_{ + } ( \bm{ x }, \cdot ) \|_{ L^{ \infty } ( \mathbb{ P } ) } ).
	\end{equation*}
\end{theorem}

\begin{proof}
	Proposition \ref{prop:value-existence} (i) applies with $ r = 1 $. For any $ \bm{ x }^{ 0 } \in \mathcal{ X }_{ 0 }^{ * } \subseteq \mathcal{ X } $, we have
	\begin{equation*}
		0 \overset{\text{Prop \ref{prop:risk-functional-stability}(i)}}{\leqslant} \dfrac{ \displaystyle \min_{ \bm{ x } \in \mathcal{ X } } I ( h ) Z ( \bm{ x }, \cdot ) - \min_{ \bm{ x } \in \mathcal{ X } } I ( 0 ) Z ( \bm{ x }, \cdot ) }{ h } \leqslant \dfrac{ I ( h ) Z ( \bm{ x }^{ 0 }, \cdot ) - I ( 0 ) Z ( \bm{ x }^{ 0 }, \cdot ) }{ h }.
	\end{equation*}
	Taking the limit superior and then the infimum gives
	\begin{equation*}
		\limsup_{ h \downarrow 0 } \dfrac{ \displaystyle \min_{ \bm{ x } \in \mathcal{ X } } I ( h ) Z ( \bm{ x }, \cdot ) - \min_{ \bm{ x } \in \mathcal{ X } } I ( 0 ) Z ( \bm{ x }, \cdot ) }{ h } \overset{\text{Thm \ref{thm:fixed-r1}}}{\leqslant} \inf_{ \bm{ x } \in \mathcal{ X }_{ 0 }^{ * } } \phi^{ * } ( \| \operatorname{Lip}_{ + } ( \bm{ x }, \cdot ) \|_{ L^{ \infty } ( \mathbb{ P } ) } ).
	\end{equation*}

	Choose $ h_k \downarrow 0 $ such that
	\begin{equation*}
		\liminf_{ h \downarrow 0 } \dfrac{ \displaystyle \min_{ \bm{ x } \in \mathcal{ X } } I ( h ) Z ( \bm{ x }, \cdot ) - \min_{ \bm{ x } \in \mathcal{ X } } I ( 0 ) Z ( \bm{ x }, \cdot ) }{ h } = \lim_{ k \to \infty } \dfrac{ \displaystyle \min_{ \bm{ x } \in \mathcal{ X } } I ( h_k ) Z ( \bm{ x }, \cdot ) - \min_{ \bm{ x } \in \mathcal{ X } } I ( 0 ) Z ( \bm{ x }, \cdot ) }{ h_k }.
	\end{equation*}
	For each $ k $, choose $ \bm{ x }^{ h_k } \in \mathcal{ X }_{ h_k }^{ * } $. Along a subsequence, $ \bm{ x }^{ h_k } \to \bar{ \bm{ x } } \in \mathcal{ X }_{ 0 }^{ * } $ by the Bolzano--Weierstrass theorem and Proposition \ref{prop:value-existence} (ii)--(iii). Fix any $ \tilde{ h } > 0 $. For all sufficiently large $ k $, $ h_k < \tilde{ h } $, and we have
	\begin{equation*}
		\begin{aligned}
			\dfrac{ \displaystyle \min_{ \bm{ x } \in \mathcal{ X } } I ( h_k ) Z ( \bm{ x }, \cdot ) - \min_{ \bm{ x } \in \mathcal{ X } } I ( 0 ) Z ( \bm{ x }, \cdot ) }{ h_k } & = \dfrac{ I ( h_k ) Z ( \bm{ x }^{ h_k }, \cdot ) - I ( 0 ) Z ( \bar{ \bm{ x } }, \cdot ) }{ h_k } \geqslant \dfrac{ I ( h_k ) Z ( \bm{ x }^{ h_k }, \cdot ) - I ( 0 ) Z ( \bm{ x }^{ h_k }, \cdot ) }{ h_k } \\
			& \overset{\text{Lem \ref{lem:r1-monotonicity}(i)}}{\geqslant} \dfrac{ I ( \tilde{ h } ) Z ( \bm{ x }^{ h_k }, \cdot ) - I ( 0 ) Z ( \bm{ x }^{ h_k }, \cdot ) }{ \tilde{ h } } \xrightarrow{\text{Prop \ref{prop:risk-functional-stability}(iii)}} \dfrac{ I ( \tilde{ h } ) Z ( \bar{ \bm{ x } }, \cdot ) - I ( 0 ) Z ( \bar{ \bm{ x } }, \cdot ) }{ \tilde{ h } }.
		\end{aligned}
	\end{equation*}
	Letting $ k \to \infty $ and then $ \tilde{ h } \downarrow 0 $, we obtain
	\begin{equation*}
		\liminf_{ h \downarrow 0 } \dfrac{ \displaystyle \min_{ \bm{ x } \in \mathcal{ X } } I ( h ) Z ( \bm{ x }, \cdot ) - \min_{ \bm{ x } \in \mathcal{ X } } I ( 0 ) Z ( \bm{ x }, \cdot ) }{ h } \geqslant \lim_{ \tilde{ h } \downarrow 0 } \dfrac{ I ( \tilde{ h } ) Z ( \bar{ \bm{ x } }, \cdot ) - I ( 0 ) Z ( \bar{ \bm{ x } }, \cdot ) }{ \tilde{ h } } \overset{\text{Thm \ref{thm:fixed-r1}}}{\geqslant} \inf_{ \bm{ x } \in \mathcal{ X }_{ 0 }^{ * } } \phi^{ * } ( \| \operatorname{Lip}_{ + } ( \bm{ x }, \cdot ) \|_{ L^{ \infty } ( \mathbb{ P } ) } ).
	\end{equation*}
	This proves the result.
\end{proof}

\begin{remark}\label{rem:r1-rgreater1}
	Theorems \ref{thm:value} and \ref{thm:value-r1} have essentially different first--order structures. For $ r \in ( 1, \infty ] $, Theorem \ref{thm:riskbound} shows that the fixed--decision sensitivity is determined by the directional derivative $ Z' ( \bm{ x }, \bm{ \xi }; \bm{ 0 }, \bm{ v } ) $ over $ \bm{ v } \in \mathcal{ T }_{ \Xi } ( \bm{ \xi } ) $. For $ r = 1 $, Theorem \ref{thm:fixed-r1} instead involves a Lipschitz modulus of the recourse function. This distinction stems from the $ r $--th power of distance in the transport cost for finite $ r $ and the essential supremum of distance for $ r = \infty $. When $ r = 1 $, transporting an $ O ( h ) $ amount of mass over a fixed positive distance may still produce an $ O ( h ) $ change \cite[Example 5]{Kuhn2019}, whereas this contribution is $ o ( h ) $ for $ 1 < r < \infty $ and vanishes for sufficiently small $ h $ when $ r = \infty $. This explains why Theorems \ref{thm:fixed-r1} and \ref{thm:value-r1} depend on this modulus rather than only on the directional expansion used in Theorem \ref{thm:value}.
\end{remark}

For $ r = 1 $, Theorem \ref{thm:value-r1} already provides an exact formula in terms of this modulus. For standard tractable reformulations of worst--case expectations, see \cite[Corollaries 5.1(i) and 5.4(ii)]{EsfahaniKuhn2018}. We therefore do not pursue a separate reformulation for this case.

The following propositions give the $ r = 1 $ counterparts of Proposition \ref{prop:joint} (uniform convergence) and Proposition \ref{prop:solution-localize} (cluster points).

\begin{proposition}[Uniform convergence of difference quotients]\label{prop:r1-joint-uniform}
	Under Assumptions \ref{ass:base}, \ref{ass:penalty} with $ r = 1 $, fix $ \bm{ x }^{ 0 } \in \mathbb{ R }^{ n_{ x } } $ and $ 0 \leqslant M_{ \bm{ u } } < \infty $. Then
	\begin{equation*}
		\lim_{ h \downarrow 0 } \sup_{ \| \bm{ u } \|_{ 2 } \leqslant M_{ \bm{ u } } } \bigg| \dfrac{ I ( h ) Z ( \bm{ x }^{ 0 } + h \bm{ u }, \cdot ) - I ( 0 ) Z ( \bm{ x }^{ 0 }, \cdot ) }{ h } - \int_{ \Xi } Z' ( \bm{ x }^{ 0 }, \bm{ \xi }; \bm{ u }, \bm{ 0 } ) \mathbb{ P } ( \text{d} \bm{ \xi } ) - \phi^{ * } ( \| \operatorname{Lip}_{ + } ( \bm{ x }^{ 0 }, \cdot ) \|_{ L^{ \infty } ( \mathbb{ P } ) } ) \bigg| = 0.
	\end{equation*}
\end{proposition}

\begin{proof}
	By \eqref{eq:decision-lipschitz} and $ \mathbb{ P } \in \mathcal{ P }_{ 1 } ( \Xi ) $, for every $ \bm{ u } \in \mathbb{ R }^{ n_x } $, the difference quotient is dominated by the $ \mathbb{ P } $--integrable function $ L ( 1 + \| \bm{ \xi } \| ) \| \bm{ u } \|_{ 2 } $. Hence, dominated convergence and Theorem \ref{thm:recourse-derivative} (i) yield
	\begin{equation}\label{eq:r1-nominal-derivative}
		\lim_{ h \downarrow 0 } \dfrac{ I ( 0 ) Z ( \bm{ x }^{ 0 } + h \bm{ u }, \cdot ) - I ( 0 ) Z ( \bm{ x }^{ 0 }, \cdot ) }{ h } \overset{\eqref{eq:model}}{=} \lim_{ h \downarrow 0 } \int_{ \Xi } \dfrac{ Z ( \bm{ x }^{ 0 } + h \bm{ u }, \bm{ \xi } ) - Z ( \bm{ x }^{ 0 }, \bm{ \xi } ) }{ h } \mathbb{ P } ( \text{d} \bm{ \xi } ) = \int_{ \Xi } Z' ( \bm{ x }^{ 0 }, \bm{ \xi }; \bm{ u }, \bm{ 0 } ) \mathbb{ P } ( \text{d} \bm{ \xi } ).
	\end{equation}

	Fix $ \bm{ u } \in \mathbb{ R }^{ n_x } $ and $ \tilde{ h } > 0 $. For $ 0 < h < \tilde{ h } $, substituting $ \bm{ x }^{ 0 } + h \bm{ u } $ for $ \bm{ x } $ and adding $ [ I ( 0 ) Z ( \bm{ x }^{ 0 } + h \bm{ u }, \cdot ) - I ( 0 ) Z ( \bm{ x }^{ 0 }, \cdot ) ] / h $ to both sides gives
	\begin{equation*}
		\dfrac{ I ( h ) Z ( \bm{ x }^{ 0 } + h \bm{ u }, \cdot ) - I ( 0 ) Z ( \bm{ x }^{ 0 }, \cdot ) }{ h } \overset{\text{Lem \ref{lem:r1-monotonicity}(i)}}{\geqslant} \dfrac{ I ( 0 ) Z ( \bm{ x }^{ 0 } + h \bm{ u }, \cdot ) - I ( 0 ) Z ( \bm{ x }^{ 0 }, \cdot ) }{ h } + \dfrac{ I ( \tilde{ h } ) Z ( \bm{ x }^{ 0 } + h \bm{ u }, \cdot ) - I ( 0 ) Z ( \bm{ x }^{ 0 } + h \bm{ u }, \cdot ) }{ \tilde{ h } }.
	\end{equation*}
	Since the function in Proposition \ref{prop:risk-functional-stability} (iii) is continuous, by \eqref{eq:r1-nominal-derivative}, first letting $ h \downarrow 0 $ with $ \tilde{ h } $ fixed and then letting $ \tilde{ h } \downarrow 0 $ by Theorem \ref{thm:fixed-r1} yields
	\begin{equation*}
		\liminf_{ h \downarrow 0 } \dfrac{ I ( h ) Z ( \bm{ x }^{ 0 } + h \bm{ u }, \cdot ) - I ( 0 ) Z ( \bm{ x }^{ 0 }, \cdot ) }{ h } \geqslant \int_{ \Xi } Z' ( \bm{ x }^{ 0 }, \bm{ \xi }; \bm{ u }, \bm{ 0 } ) \mathbb{ P } ( \text{d} \bm{ \xi } ) + \phi^{ * } ( \| \operatorname{Lip}_{ + } ( \bm{ x }^{ 0 }, \cdot ) \|_{ L^{ \infty } ( \mathbb{ P } ) } ).
	\end{equation*}

	For the reverse bound, fix $ \tilde{ h } > 0 $ and $ 0 < h < \tilde{ h } $. Since $ \bm{ x }^{ 0 } + h \bm{ u } = ( 1 - h / \tilde{ h } ) \bm{ x }^{ 0 } + ( h / \tilde{ h } ) ( \bm{ x }^{ 0 } + \tilde{ h } \bm{ u } ) $, we have
	\begin{equation*}
		\dfrac{ I ( h ) Z ( \bm{ x }^{ 0 } + h \bm{ u }, \cdot ) - I ( 0 ) Z ( \bm{ x }^{ 0 }, \cdot ) }{ h } \overset{\text{Prop \ref{prop:risk-functional-stability}(iii)}}{\leqslant} \dfrac{ I ( h ) Z ( \bm{ x }^{ 0 }, \cdot ) - I ( 0 ) Z ( \bm{ x }^{ 0 }, \cdot ) }{ h } + \dfrac{ I ( h ) Z ( \bm{ x }^{ 0 } + \tilde{ h } \bm{ u }, \cdot ) - I ( h ) Z ( \bm{ x }^{ 0 }, \cdot ) }{ \tilde{ h } }.
	\end{equation*}
	By Theorem \ref{thm:fixed-r1} and Proposition \ref{prop:risk-functional-stability} (ii), first letting $ h \downarrow 0 $ with $ \tilde{ h } $ fixed and then letting $ \tilde{ h } \downarrow 0 $ by \eqref{eq:r1-nominal-derivative} yields
	\begin{equation*}
		\limsup_{ h \downarrow 0 } \dfrac{ I ( h ) Z ( \bm{ x }^{ 0 } + h \bm{ u }, \cdot ) - I ( 0 ) Z ( \bm{ x }^{ 0 }, \cdot ) }{ h } \leqslant \phi^{ * } ( \| \operatorname{Lip}_{ + } ( \bm{ x }^{ 0 }, \cdot ) \|_{ L^{ \infty } ( \mathbb{ P } ) } ) + \int_{ \Xi } Z' ( \bm{ x }^{ 0 }, \bm{ \xi }; \bm{ u }, \bm{ 0 } ) \mathbb{ P } ( \text{d} \bm{ \xi } ).
	\end{equation*}

	Combining the two bounds yields pointwise convergence. By Proposition \ref{prop:risk-functional-stability} (iii), the difference quotients are finite and convex in $ \bm{ u } $. By \cite[Theorem 10.8]{rockafellar1970convex}, the convergence is uniform on the compact ball $ \{ \bm{ u } \in \mathbb{ R }^{ n_x } : \| \bm{ u } \|_{ 2 } \leqslant M_{ \bm{ u } } \} $.
\end{proof}

\begin{proposition}\label{prop:r1-solution-selection}
	Under Assumptions \ref{ass:base}--\ref{ass:nominal-solution} with $ r = 1 $, let $ h_k \downarrow 0 $ and $ \bm{ x }^{ h_k } \in \mathcal{ X }_{ h_k }^{ * } $. Suppose $ \bm{ x }^{ h_k } \to \bar{ \bm{ x } } $ and set $ \bm{ u }^{ h_k } := ( \bm{ x }^{ h_k } - \bar{ \bm{ x } } ) / h_k $. Then $ \bar{ \bm{ x } } \in \mathcal{ X }_{ 0 }^{ * } $, and the following statements hold.
	\begin{enumerate}
		\item [\textbf{(i)}] Cluster--point selection.
		\begin{equation*}
			\phi^{ * } ( \| \operatorname{Lip}_{ + } ( \bar{ \bm{ x } }, \cdot ) \|_{ L^{ \infty } ( \mathbb{ P } ) } ) = \inf_{ \bm{ x } \in \mathcal{ X }_{ 0 }^{ * } } \phi^{ * } ( \| \operatorname{Lip}_{ + } ( \bm{ x }, \cdot ) \|_{ L^{ \infty } ( \mathbb{ P } ) } ).
		\end{equation*}

		\item [\textbf{(ii)}] Asymptotic optimality of difference quotients.
		\begin{equation*}
			\lim_{ k \to \infty } \int_{ \Xi } Z' ( \bar{ \bm{ x } }, \bm{ \xi }; \bm{ u }^{ h_k }, \bm{ 0 } ) \mathbb{ P } ( \text{d} \bm{ \xi } ) = 0.
		\end{equation*}
	\end{enumerate}
\end{proposition}

\begin{proof}
	Proposition \ref{prop:value-existence} (iii) gives $ \bar{ \bm{ x } } \in \mathcal{ X }_{ 0 }^{ * } $. Fix any $ \bm{ x } \in \mathcal{ X }_{ 0 }^{ * } $ with $ I ( 0 ) Z ( \bm{ x }, \cdot ) = I ( 0 ) Z ( \bar{ \bm{ x } }, \cdot ) $. Fix $ \tilde{ h } > 0 $. For all sufficiently large $ k $, $ h_k < \tilde{ h } $. By optimality of $ \bm{ x }^{ h_k } $, we obtain
	\begin{equation*}
		\begin{aligned}
			0 & \leqslant \dfrac{ I ( 0 ) Z ( \bm{ x }^{ h_k }, \cdot ) - I ( 0 ) Z ( \bar{ \bm{ x } }, \cdot ) }{ h_k } = \dfrac{ I ( h_k ) Z ( \bm{ x }^{ h_k }, \cdot ) - I ( 0 ) Z ( \bm{ x }, \cdot ) }{ h_k } - \dfrac{ I ( h_k ) Z ( \bm{ x }^{ h_k }, \cdot ) - I ( 0 ) Z ( \bm{ x }^{ h_k }, \cdot ) }{ h_k } \\
			& \overset{\text{Lem \ref{lem:r1-monotonicity}(i)}}{\leqslant} \dfrac{ I ( h_k ) Z ( \bm{ x }, \cdot ) - I ( 0 ) Z ( \bm{ x }, \cdot ) }{ h_k } - \dfrac{ I ( \tilde{ h } ) Z ( \bm{ x }^{ h_k }, \cdot ) - I ( 0 ) Z ( \bm{ x }^{ h_k }, \cdot ) }{ \tilde{ h } }.
		\end{aligned}
	\end{equation*}
	Thus
	\begin{equation*}
		\begin{aligned}
			0 & \leqslant \limsup_{ k \to \infty } \dfrac{ I ( 0 ) Z ( \bm{ x }^{ h_k }, \cdot ) - I ( 0 ) Z ( \bar{ \bm{ x } }, \cdot ) }{ h_k } \leqslant \inf_{ \bm{ x } \in \mathcal{ X }_{ 0 }^{ * } } \inf_{ \tilde{ h } > 0 } \lim_{ k \to \infty } \bigg[ \dfrac{ I ( h_k ) Z ( \bm{ x }, \cdot ) - I ( 0 ) Z ( \bm{ x }, \cdot ) }{ h_k } - \dfrac{ I ( \tilde{ h } ) Z ( \bm{ x }^{ h_k }, \cdot ) - I ( 0 ) Z ( \bm{ x }^{ h_k }, \cdot ) }{ \tilde{ h } } \bigg] \\
			& = \inf_{ \bm{ x } \in \mathcal{ X }_{ 0 }^{ * } } \lim_{ h \downarrow 0 } \dfrac{ I ( h ) Z ( \bm{ x }, \cdot ) - I ( 0 ) Z ( \bm{ x }, \cdot ) }{ h } - \sup_{ \tilde{ h } > 0 } \dfrac{ I ( \tilde{ h } ) Z ( \bar{ \bm{ x } }, \cdot ) - I ( 0 ) Z ( \bar{ \bm{ x } }, \cdot ) }{ \tilde{ h } } \\
			& \overset{\text{Lem \ref{lem:r1-monotonicity}(ii)}}{=} \inf_{ \bm{ x } \in \mathcal{ X }_{ 0 }^{ * } } \lim_{ h \downarrow 0 } \dfrac{ I ( h ) Z ( \bm{ x }, \cdot ) - I ( 0 ) Z ( \bm{ x }, \cdot ) }{ h } - \lim_{ \tilde{ h } \downarrow 0 } \dfrac{ I ( \tilde{ h } ) Z ( \bar{ \bm{ x } }, \cdot ) - I ( 0 ) Z ( \bar{ \bm{ x } }, \cdot ) }{ \tilde{ h } } \\
			& \overset{\text{Thm \ref{thm:fixed-r1}}}{=} \inf_{ \bm{ x } \in \mathcal{ X }_{ 0 }^{ * } } \phi^{ * } ( \| \operatorname{Lip}_{ + } ( \bm{ x }, \cdot ) \|_{ L^{ \infty } ( \mathbb{ P } ) } ) - \phi^{ * } ( \| \operatorname{Lip}_{ + } ( \bar{ \bm{ x } }, \cdot ) \|_{ L^{ \infty } ( \mathbb{ P } ) } ) \leqslant 0.
		\end{aligned}
	\end{equation*}

	To prove (ii), fix $ k $. For $ 0 < t \leqslant h_k $, since $ \mathcal{ X } $ is convex, $ \bar{ \bm{ x } } + t \bm{ u }^{ h_k } = ( 1 - t / h_k ) \bar{ \bm{ x } } + ( t / h_k ) \bm{ x }^{ h_k } \in \mathcal{ X } $. Since $ \bar{ \bm{ x } } \in \mathcal{ X }_{ 0 }^{ * } $, we have
	\begin{equation*}
		\begin{aligned}
			& I ( 0 ) Z ( \bar{ \bm{ x } } + t \bm{ u }^{ h_k }, \cdot ) \overset{\text{Prop \ref{prop:risk-functional-stability}(iii)}}{\leqslant} \bigg( 1 - \dfrac{ t }{ h_k } \bigg) I ( 0 ) Z ( \bar{ \bm{ x } }, \cdot ) + \dfrac{ t }{ h_k } I ( 0 ) Z ( \bm{ x }^{ h_k }, \cdot ), \\
			\Rightarrow 0 & \leqslant \dfrac{ I ( 0 ) Z ( \bar{ \bm{ x } } + t \bm{ u }^{ h_k }, \cdot ) - I ( 0 ) Z ( \bar{ \bm{ x } }, \cdot ) }{ t } \leqslant \dfrac{ I ( 0 ) Z ( \bm{ x }^{ h_k }, \cdot ) - I ( 0 ) Z ( \bar{ \bm{ x } }, \cdot ) }{ h_k } \\
			\Rightarrow 0 & \overset{\eqref{eq:r1-nominal-derivative}}{\leqslant} \int_{ \Xi } Z' ( \bar{ \bm{ x } }, \bm{ \xi }; \bm{ u }^{ h_k }, \bm{ 0 } ) \mathbb{ P } ( \text{d} \bm{ \xi } ) \leqslant \dfrac{ I ( 0 ) Z ( \bm{ x }^{ h_k }, \cdot ) - I ( 0 ) Z ( \bar{ \bm{ x } }, \cdot ) }{ h_k } \to 0,
		\end{aligned}
	\end{equation*}
	which proves (ii).
\end{proof}

However, under Assumptions \ref{ass:base}--\ref{ass:nominal-solution}, the $ r = 1 $ first--order analysis does not generally yield a counterpart of Theorem \ref{thm:solutions}. Indeed, by Proposition \ref{prop:r1-joint-uniform}, the corresponding first--order optimal--direction set at $ \bm{ x }^{ 0 } \in \mathcal{ X }_{ 0 }^{ * } $ is $ \{ \bm{ u } \in \mathcal{ T }_{ \mathcal{ X } } ( \bm{ x }^{ 0 } ) : \int_{ \Xi } Z' ( \bm{ x }^{ 0 }, \bm{ \xi }; \bm{ u }, \bm{ 0 } ) \mathbb{ P } ( \text{d} \bm{ \xi } ) = 0 \} $, which is a cone by \eqref{eq:recourse-homogeneity} and can be bounded only when it reduces to $ \{ \bm{ 0 } \} $. Thus, characterizing nonzero limits of first--stage difference quotients requires an argument beyond the boundedness condition in Theorem \ref{thm:solutions}. The sensitivity of second--stage optimal solutions in Theorem \ref{thm:recourse-vector} also applies to $ r = 1 $, since that theorem is independent of the Wasserstein order $ r $.

\section{Conclusion and future work}\label{sec:conclusion}

We developed a joint first--order sensitivity framework for Wasserstein--penalized TSDRO, allowing nonsmooth conic recourse and positive boundary mass. The first--order effects of first--stage decision and scenario perturbations on the recourse value need not be additive. We traced their joint effects through the risk functional to the optimal value and first--stage solutions, and characterized the sensitivity of second--stage optimal solutions and, for $ r > 1 $, optimal recourse policies. Optimal value sensitivity depends on joint directional derivatives over tangent cones for $ r > 1 $ and on a Lipschitz modulus of the recourse function for $ r = 1 $. For computation, we derived a dual representation for $ 1 < r < \infty $ and an exact convex reformulation for empirical Wasserstein balls, both under additional conditions. Future research may relax some regularity conditions, for example by allowing the relevant first--order optimal--direction sets to be unbounded, or extend the sensitivity analysis to decision--dependent distributional uncertainty.

\end{document}